\documentclass[11pt,a4paper]{article}
\usepackage[T1]{fontenc}
\usepackage{lmodern,microtype}
\usepackage{amsmath,amsthm,amssymb,mathtools}
\usepackage[margin=28mm,top=25mm,bottom=25mm,headheight=15pt]{geometry}
\usepackage{enumitem,fancyhdr,xcolor}
\usepackage[hidelinks,linktoc=all,
 pdftitle={A proof of Graver's maximality conjecture}]{hyperref}
\usepackage{bookmark}
\newtheorem{theorem}{Theorem}[section]
\newtheorem{proposition}[theorem]{Proposition}
\newtheorem{lemma}[theorem]{Lemma}
\newtheorem{setuplemma}[theorem]{Lemma}
\newtheorem{corollary}[theorem]{Corollary}
\newtheorem{claim}[theorem]{Claim}
\theoremstyle{definition}
\newtheorem{definition}[theorem]{Definition}
\theoremstyle{plain}
\newenvironment{claimproof}[1]{%
  \begin{proof}[Proof of Claim~\ref{#1}]%
}{\end{proof}}
\DeclareMathOperator{\rank}{rank}
\DeclareMathOperator{\cl}{cl}
\newcommand{\R}{\mathbb R}
\newcommand{\Q}{\mathbb Q}
\newcommand{\cS}{\mathcal S}

\numberwithin{equation}{section}
\setlist[enumerate]{topsep=4pt,itemsep=2pt,leftmargin=*}
\setlist[itemize]{topsep=4pt,itemsep=2pt,leftmargin=*}
\fancypagestyle{plain}{\fancyhf{}\fancyfoot[C]{\thepage}}
\allowdisplaybreaks[2]
\title{A proof of Graver's maximality conjecture}
\author{
  Bill Jackson\thanks{Queen Mary University of London, London, E1 4NS, UK.
  e-mail: \texttt{b.jackson@qmul.ac.uk}}
  \and
  Shin-ichi Tanigawa\thanks{Department of Business Economics, School of Management,
  Tokyo University of Science, Japan. e-mail: \texttt{tanigawa@rs.tus.ac.jp}}
}
\date{\today}

\begin{document}
\maketitle

\begin{abstract}
We prove that on the edge set of every finite complete graph, the
generic three-dimensional rigidity matroid is the unique maximal
abstract 3-rigidity matroid under
the weak order. This verifies Graver's maximality
conjecture for abstract \(3\)-rigidity matroids and, together with the
combinatorial rank formula for the maximal 
abstract 3-rigidity matroid given in \cite{CJT2}, yields a
good characterization of independence in the generic three-dimensional
rigidity matroid.
\end{abstract}

\section{Introduction}\label{sec:introduction}

Let 
$K(V)$ be the edge set of a complete graph on a finite vertex set $V$. A placement \(p=(p_v)_{v\in V}\in(\R^d)^V\) of $V$ in $\R^d$ 
is called {\em generic} if its coordinates are algebraically
independent over \(\Q\). 
For a generic \(p=(p_v)_{v\in V}\in(\R^d)^V\), we consider the
homogeneous linear system in \(q=(q_v)_{v\in V}\in(\R^d)^V\) given by
\begin{equation}\label{eq:rigidity-system}
       (p_u-p_v)^\top(q_u-q_v)=0\qquad(uv\in K(V)).
\end{equation}
The coefficient matrix of this linear system is known as the {\em rigidity matrix}.
Since the rows of the rigidity matrix are indexed by \(K(V)\),
the row matroid of the rigidity matrix defines
a matroid on $K(V)$.
This matroid is independent of the choice of generic $p$,
and it is called the {\em generic $d$-dimensional rigidity matroid}
\(\mathcal R_d(V)\) on \(K(V)\).

 The {\em weak order} on a set of matroids with the same ground set is defined by putting
 \(M_1\preceq M_2\) whenever every independent set of \(M_1\) is
 independent in \(M_2\). 

A \(K_{t}\)-matroid on \(K(V)\) is a matroid in which \(K(S)\) is a
circuit for each $t$-element subset \(S\) of \(V\). 
We will prove the following.

\begin{theorem}\label{thm:main}
For every finite vertex set \(V\), \(\mathcal R_3(V)\) is the unique
maximal \(K_5\)-matroid on \(K(V)\) in the weak order.
\end{theorem}

Graver~\cite{Graver} introduced \emph{abstract \(d\)-rigidity matroids}
on \(K(V)\) to capture fundamental properties of generic
\(d\)-dimensional rigidity matroids.
For \(|V|\ge d+2\), it is known that
the abstract \(d\)-rigidity matroids on \(K(V)\) are precisely the
\(K_{d+2}\)-matroids of rank \(d|V|-{d+1\choose 2}\)~\cite{GraverServatiusServatius1993,Nguyen2010}.
In 1991, Graver~\cite{Graver} proved that 
\(\mathcal R_2(V)\) is the unique maximal
abstract \(2\)-rigidity matroid on \(K(V)\) 
and then conjectured that 
\(\mathcal R_d(V)\) is the unique maximal
abstract \(d\)-rigidity matroid on \(K(V)\) for all $d$.
The conjecture was disproved for \(d\ge4\) by Thurston (see~\cite{GraverServatiusServatius1993}),
but remained open for \(d=3\).
Theorem~\ref{thm:main} places every abstract \(3\)-rigidity matroid
on \(K(V)\) below \(\mathcal R_3(V)\) in the weak order on the set of $K_5$-matroids on $K(V)$. Since \(\mathcal R_3(V)\) is
itself an abstract \(3\)-rigidity matroid \cite{Graver}, Theorem~\ref{thm:main}
proves Graver's maximality conjecture in dimension three.

Combining Theorem~\ref{thm:main} with the rank formula for the unique
maximal \(K_5\)-matroid given in \cite[Theorem~5.7(a)]{CJT2}, we obtain the
following combinatorial characterization of dependence in \(\mathcal R_3(V)\).

\begin{theorem}\label{thm:dependence}
Let \(V\) be a finite vertex set and let \(F\subseteq K(V)\).
Then \(F\) is dependent in \(\mathcal R_3(V)\) if and only if there
exists a sequence \(S_1,\ldots,S_t\) of five-element subsets of \(V\),
with \(t\ge1\), such that
\[
  K(S_i)\not\subseteq\bigcup_{j<i}K(S_j)\mbox{ for all $1\le i\le t$ and }
  \left|\left(\bigcup_{i=1}^t K(S_i)\right)\setminus F\right|<t .
\]
\end{theorem}

Theorem~\ref{thm:dependence} gives a \(\mathrm{coNP}\)-type
characterization of independence in \(\mathcal R_3(V)\). Together with 
the \(\mathrm{NP}\)
certificates for rank lower bounds from the Schwartz--Zippel lemma, it  implies
that both independence testing and the problem of determining generic \(3\)-dimensional rigidity  lie
in \(\mathrm{NP}\cap\mathrm{coNP}\).

Finding a combinatorial characterization of generic rigidity has a long
history, going back to the work of
Pollaczek-Geiringer~\cite{PollaczekGeiringer1927} in 1927. In dimension
two, the Pollaczek-Geiringer--Laman theorem~\cite{PollaczekGeiringer1927,Laman1970} characterizes
generic independence by Maxwell's counting condition~\cite{Maxwell1864}.
The analogous counting
condition is necessary but not sufficient for generic independence in
dimension three. 
Theorem~\ref{thm:dependence} gives a 3-dimensional counterpart 
in the sense that it provides a polynomial-size certificate for
dependence. 
The problem of developing a deterministic polynomial-time algorithm to test for generic 3-dimensional  rigidity is still open.

Our work brings together two classical approaches in combinatorial
rigidity theory: the inductive constructions developed by Tay and
Whiteley~\cite{TayWhiteley} and the theory of abstract rigidity developed
by Graver, Servatius, and Servatius~\cite{GraverServatiusServatius1993}.
We can view the proof of Theorem  \ref{thm:main} as a completion of Graver's program for
characterizing generic 3-dimensional rigidity using the inductive constructions
of Tay and Whiteley. An alternative characterisation of dependence in the maximal $K_5$-matroid on $K(V)$ using `2-thin covers' is given in \cite{CJT2}, which is closer to the work of Dress \cite{Dress} and Jackson and
Jord\'an~\cite{JacksonJordan2005Dress,JacksonJordan2006}. We refer the reader to 
\cite{CJT2} for more details.


Other classical approaches in combinatorial rigidity theory use tree decompositions or bracket algebra.
Crapo's 3tree2-partitions provide an approach to generic 2-dimensional
rigidity based on
trees~\cite{Tay1993}. Krivelevich, Lew, and
Michaeli~\cite{KrivelevichLewMichaeli2025,KrivelevichLewMichaeli2026Random}
recently developed related partition criteria that give sufficient conditions
for rigidity in higher dimensions.
For the second approach, 
White and Whiteley~\cite{WhiteWhiteley1983} described
how to analyze terms in the expansions of minors
of the rigidity matrix using bracket algebra. 
More recently, Heaton~\cite{Heaton2026} used the bracket algebra 
to obtain a combinatorial interpretation of the expansions 
in the case of three-dimensional generic rigidity. Relating these
approaches to Theorem~\ref{thm:dependence} would be an interesting direction for
future research.

Combinatorial characterizations are also known for restricted classes of
graphs and for framework models other than bar-joint frameworks. In many of
these settings, the characterizations are considerably simpler than the one
given by  Theorem~\ref{thm:dependence}. Understanding how these simpler
characterizations relate to Theorem~\ref{thm:dependence} would be another
direction for future work.

\paragraph{Proof overview.}
We prove Theorem~\ref{thm:main} by adapting the inductive proof used by Clinch, Jackson and Tanigawa~\cite{CJT1}  to show that the
generic \(C^1_2\)-cofactor matroid is the unique maximal \(K_5\)-matroid.
Their proof deduces maximality from the results that
independence is preserved by the  \(0\)-extension, \(1\)-extension,
X-replacement, and double V-replacement operations. Whiteley~\cite{Whiteley1996} had already
proved preservation of cofactor independence under \(0\)-extension,
\(1\)-extension, vertex splitting, and X-replacement. By a local analysis, Clinch, Jackson and
Tanigawa showed that a failure of double V-replacement would give
a certain \emph{bad motion} of a generic framework with one degree of freedom.
They ruled out such motions 
by an argument using vertex deletions at several degree-five vertices (see
\cite[Sections~4--6]{CJT1}).

The problems of deciding whether X-replacement and double
V-replacement preserve independence were still open for generic 3-dimensional rigidity. Cruickshank
studied local obstructions to X-replacement and double
V-replacement preserving this independence in \cite{Cruickshank}. When either replacement produces a
dependent graph \(G\) with a new vertex \(v\), he gives an analysis of
the infinitesimal motions of a generic realisation of \(G-v\), restricted
to the five neighbours of \(v\) and taken modulo infinitesimal isometries.
The resulting space contains a two-dimensional subspace of one of two types.
Either every motion in the subspace is affine on the five neighbours, or the
subspace is represented by tuples \((z_1c,\ldots,z_5c)\), where the
\(z_i\) are fixed scalars and \(c\) ranges over a two-dimensional
subspace of \(\R^3\) \cite[Theorem~15]{Cruickshank}.

Motivated by Cruickshank's classification, we define two spaces of bad
motions on five vertices (Definition~\ref{def:bad}). We prove that
neither space occurs as the restriction of the infinitesimal motion
space of a generic framework (Theorem~\ref{thm:local}). Excluding these
spaces shows that both X-replacement and double V-replacement
preserve independence in the generic 3-dimensional rigidity matroid. We work 
in the spherical model
for three-dimensional rigidity since it
substantially
simplifies our analysis, but we expect that a proof in Euclidean
coordinates is also possible.

In the cofactor proof from~\cite{CJT1},
the final reduction  deletes a degree-five vertex
from a minimal counterexample and adds edges among its neighbours to
obtain a smaller counterexample. 
In the rigidity case, the analysis of a degree-five vertex $v$ leads to three
configurations on its neighbour set, at least one of which must occur in a minimal
counterexample (Proposition~\ref{prop:count}). To exclude two of them,
we must also delete neighbours of $v$ of degree six or seven 
(Sections~\ref{sec:two} and~\ref{sec:seven}).
The technically challenging case analysis was carried out automatically by
\mbox{ChatGPT-6.2} Astra (OpenAI). See the AI disclosure at the end of the paper for more details.

\paragraph{Roadmap of reduction.}
The proof proceeds through the following reductions.
\[
  \text{Theorem~\ref{thm:main}}
  \rightarrow
  \text{Theorem~\ref{thm:greatest}}
  \rightarrow
  \text{Theorem~\ref{cor:replacement-conclusion}}
  \rightarrow
  \text{Theorem~\ref{thm:local}}.
\]
Subsection~\ref{subsec:spherical-reduction} reduces Theorem~\ref{thm:main}
to the spherical version, Theorem~\ref{thm:greatest}.
Subsection~\ref{sec:conclusion} proves Theorem~\ref{thm:greatest} using
Theorem~\ref{cor:replacement-conclusion}, which states that X-replacement
and double V-replacement preserve independence.
Section~\ref{sec:bad} deduces Theorem~\ref{cor:replacement-conclusion}
from Theorem~\ref{thm:local}, which rules out generic frameworks whose
motion spaces are bad on a set of five vertices.

Section~\ref{sec:one} analyzes vertices of degree five in minimal
counterexamples to Theorem~\ref{thm:local} and shows that at least one
of the three configurations in Proposition~\ref{prop:count} must occur.
Sections~\ref{sec:representative}, \ref{sec:two}, and~\ref{sec:seven}
rule out each of these three configurations.

\paragraph{Notation.}
All graphs are finite and simple. We write \(uv\) for 
an edge
\(\{u,v\}\), and \(V(G)\) and \(E(G)\) for the vertex and edge sets
of a graph \(G\). When \(G\) is fixed, we put  \(n=|V(G)|\). For
\(v\in V(G)\), write \(N_G(v)\) for its neighbourhood and
\(\deg_G(v)=|N_G(v)|\) for its degree. For \(S\subseteq V(G)\), let
\(G-S\) be the graph obtained by deleting \(S\) and all its incident
edges. For \(F\subseteq K(V(G))\), let \(G+F=(V(G),E(G)\cup F)\).
Write \(G-v\) for \(G-\{v\}\) and \(G+e\) for \(G+\{e\}\).

For a matroid \(M\) on a ground set \(E\) and \(F\subseteq E\), write
\(r_M(F)\) for the rank of \(F\) and
\(\cl_M(F)=\{e\in E:r_M(F\cup\{e\})=r_M(F)\}\) for its closure.
The restriction of \(M\) to a set \(X\subseteq E\) is denoted by \(M|_X\). A graph is said to be 
independent in a matroid $M$ which contains its edge set 
if its edge set is
independent in $M$.

For vectors $v_1,\ldots,v_j$ in a vector space
\(V\) over a field \(k\), we write \(\langle v_1,\ldots,v_j\rangle\) for their linear span and put \(V^*=\operatorname{Hom}_k(V,k)\). If
\(U\subseteq V\) is a subspace and \(f\in V^*\), denote the
restriction of \(f\) to \(U\) by \(f|_U\). We use the same notation
for the restriction of other linear maps. 

Throughout the paper, we will frequently consider tuples of vectors
indexed by a finite set \(V\). For example, in the spherical model
introduced in Section~\ref*{sec:setup}, both the placement \(p\) and an
infinitesimal motion \(q\) of a framework on \(V\) belong to \((\R^4)^V\).

For \(p=(p_v)_{v\in V}\in(\R^4)^V\), we denote by \(\Q(p)\) the
subfield of \(\R\) generated over \(\Q\) by all the coordinates of the
vectors \(p_v\), \(v\in V\). For \(y\in\R^4\), we denote by \(\Q(p,y)\)
the field obtained by adjoining the coordinates of \(y\) to \(\Q(p)\).

For \(S\subseteq V\), we write \(p|_S=(p_v)_{v\in S}\) for the
restriction of \(p\) to \(S\). For a linear subspace \(U\subseteq(\R^4)^V\),
we define the restriction of \(U\) to \(S\) by
\[
 U|_S=\{q|_S:q\in U\}\subseteq(\R^4)^S.
\]
For any graph \(H\) with \(V(H)\subseteq V\), we also write \(p|_H\),
\(q|_H\) and \(U|_H\) for \(p|_{V(H)}\), \(q|_{V(H)}\) and
\(U|_{V(H)}\), respectively.

\section{A spherical model for rigidity}\label{sec:setup}

\subsection{Spherical rigidity matroids}

A \emph{framework} \((G,p)\) consists of a graph \(G=(V,E)\) and a
placement \(p=(p_v)_{v\in V}\in(\R^4)^V\) with \(p_v\ne0\) for every
\(v\in V\). As in the introduction, a placement is \emph{generic} if its
coordinates are algebraically independent over \(\Q\). We assume
placements are generic unless specified otherwise.

For each \(e=uv\in K(V)\) and $q\in (\R^4)^V$, we define the linear form
\[
\sigma_e(q)=\sigma_{uv}(q)=p_u^\top q_v+p_v^\top q_u
\] 
and consider the homogeneous linear system in \(q\)
given by
\begin{equation}\label{eq:spherical-rows}
 \begin{aligned}
    p_v^\top q_v&=0 &&(v\in V),\\
    \sigma_e(q)&=0 &&(e\in E).
 \end{aligned}
\end{equation}
We call the first group of equations the \emph{vertex constraints} and
the second group the \emph{edge constraints}. Write \(M(G,p)\) for the
real solution space of \eqref{eq:spherical-rows} and call its elements
\emph{infinitesimal motions} of \((G,p)\). We can view \(M(G,p)\) as the space of infinitesimal motions of the framework $(G,p)$ in which the vertices are constrained to lie on the surface of concentric spheres centred at the origin. In this context, the subspace of trivial infinitesimal motions is the 6-dimensional space of infinitesimal rotations of $\R^4$ (in contrast to the six-dimensional space of infinitesimal translations and rotations of a bar-joint framework in $\R^3$).


For \(S\subseteq V\), the real solution space of the vertex
constraints on \(S\) is
\[
 \mathcal V(S,p|_S):=\bigoplus_{v\in S}p_v^\perp,
\]
where $p_v^\perp$ denotes the orthogonal complement of $\langle p_v\rangle$ in $\R^4$.

Fix a generic placement \(p\) of \(V\). The \emph{spherical rigidity
matroid} \(\mathcal S_4(V)\) is the matroid on \(K(V)\) in which a set
\(F\subseteq K(V)\) is independent if and only if the linear forms
\(\sigma_e|_{\mathcal V(V,p)}\), \(e\in F\), are linearly independent
over \(\R\).

The following equality is well known (see, e.g.,~\cite{SaliolaWhiteley2007}).

\begin{proposition}\label{prop:euclidean}
For every finite vertex set \(V\), \(\mathcal S_4(V)=\mathcal R_3(V)\).
\end{proposition}

We will work with the spherical
rigidity matroid in the remainder of the paper and will simplify our notation by writing 
\(r(F)=r_{\mathcal S_4(V)}(F)\) and \(\cl(F)=\cl_{\mathcal S_4(V)}(F)\) whenever  the matroid $\mathcal S_4(V)$ is clear from the
context.

Put \(n=|V|\) and let \(F\subseteq K(V)\). The solution space of
\eqref{eq:spherical-rows} with \(E=F\) is the common kernel of the
forms \(\sigma_e|_{\mathcal V(V,p)}\) for \(e\in F\). The common kernel
has codimension \(r(F)\) in \(\mathcal V(V,p)\), and \(\mathcal V(V,p)\)
has codimension \(n\) in \((\R^4)^V\). Hence the coefficient matrix of
\eqref{eq:spherical-rows} with \(E=F\) has rank \(n+r(F)\).

The minors of the coefficient matrix of \eqref{eq:spherical-rows}
with \(E=F\) are polynomials in the coordinates of \(p\) with
coefficients in \(\Q\). Hence the rank is the same for all generic
placements, and \(\mathcal S_4(V)\) depends only on \(V\).
A graph $G=(V,E)$ is said to be \emph{independent} 
if $E$ is independent in $\mathcal{S}_4(V)$.


The following is a fundamental property of the spherical rigidity
matroid.

\begin{setuplemma}\label{lem:kfive-circuit}
Let \(V\) be a finite vertex set and \(S\subseteq V\).
Then the edge set \(K(S)\) is independent in \(\mathcal S_4(V)\) when
\(|S|\le4\) and is a circuit in \(\mathcal S_4(V)\) when \(|S|=5\).
\end{setuplemma}

For an ordered subset $X=(v_1,\ldots,v_m)$ of $V$ and tuples \(p\) and \(q\) of vectors in \(\R^4\) indexed by sets
containing \(X\), let
\begin{equation}\label{eq:Qmatrix}
 P_X=[\,p_{v_1}\ \cdots\ p_{v_m}\,] \mbox{ and }
 Q_X=[\,q_{v_1}\ \cdots\ q_{v_m}\,]
\end{equation}
be the $4\times m$ matrices with columns given by $p|_X$ and $q|_X$, respectively.




\subsection{Trivial motions and restrictions}\label{sec:local-motion}

For \(S\subseteq V\) and a generic $p:S\to \R^4$, the space of \emph{trivial motions} on \((S,p)\) is
\[
 T(S,p)=\{(\Omega p_v)_{v\in S}:\Omega\in\R^{4\times4},\ \Omega^\top=-\Omega\}.
\]
 Skew-symmetry gives \(T(S,p)\subseteq\mathcal V(S,p)\)
and \(\sigma_e|_{T(S,p)}=0\) for every \(e\in K(S)\).
For a framework \((G,p)\), we write \(T(G,p)=T(V(G),p)\).
It follows that
\(T(G,p)\subseteq M(G,p)\). An infinitesimal motion in \(M(G,p)\setminus T(G,p)\)
is said to be \emph{nontrivial}. 
When \(|S|\ge3\),
the map \(\Omega\mapsto(\Omega p_v)_{v\in S}\) is injective on the
six-dimensional space of skew-symmetric \(4\times4\) matrices, so
\(\dim T(S,p)=6\).

A graph \(G\) is \emph{rigid} if \(M(G,p)=T(G,p)\) for any generic
placement \(p\).

The rank function and closure operator of the spherical rigidity matroid satisfy
\[
 \begin{gathered}
  \dim M(G,p)=3n-r(E),\\
  \dim\bigl(M(G,p)/T(G,p)\bigr)=3n-6-r(E)\quad(n\ge3),\\
  e\in\cl(E) \quad\Leftrightarrow\quad \sigma_e|_{M(G,p)}=0.
 \end{gathered}
\]
Hence, $G$ is rigid if and only if $\dim\bigl(M(G,p)/T(G,p)\bigr)=0$.
The \emph{number of degrees of freedom} of \((G,p)\) is
\(\dim\bigl(M(G,p)/T(G,p)\bigr)\).

For a set \(S\) of at least three vertices, \(K(S)\) has rank \(3|S|-6\)
in \(\mathcal R_3(S)\). By Proposition~\ref{prop:euclidean},
\(K(S)\) has rank \(3|S|-6\) in \(\mathcal S_4(S)\), so the complete graph
on \(S\) is rigid.

For a framework \((G,p)\) and \(S\subseteq V(G)\), we have
\[
 T(S,p|_S)=T(G,p)|_S\subseteq M(G,p)|_S.
\]

\begin{setuplemma}\label{lem:restriction-kernel}
Let $(G,p)$ be a generic framework and \(S\subseteq V(G)\) be a set of at least three vertices. Then
\begin{equation}\label{eq:restrkernel}
 M(G+K(S),p)=\{q\in M(G,p):q|_S\in T(S,p|_S)\}.
\end{equation}
\end{setuplemma}
\begin{proof}
For \(q\in M(G,p)\), the condition \(q\in M(G+K(S),p)\) is equivalent to
\(q|_S\) being a motion of the complete graph on \(S\).
Since the complete graph on \(S\) is rigid, its motion space is \(T(S,p|_S)\).
\end{proof}

A set \(\Delta\subseteq V\) of three vertices is a triangle in \(\cl(E)\)
if \(K(\Delta)\subseteq\cl(E)\). Equivalently, the three edge forms on
\(\Delta\) vanish on \(M(G,p)\).

\begin{setuplemma}\label{lem:rotation-on-triangle}
Let 
\(\Delta\subseteq V\) be a set of three vertices and let \(p\) be a generic placement of \(V\).
If \(q\in\mathcal V(\Delta,p|_\Delta)\)
satisfies \(\sigma_e(q)=0\) for every \(e\in K(\Delta)\), then there is a unique
skew-symmetric matrix \(\Omega\in\R^{4\times4}\) such that
\(\Omega\,p_v=q_v\) for every \(v\in \Delta\).
\end{setuplemma}
\begin{proof}
The tuple \(q\) is a motion of the rigid triangle induced by $\Delta$,
so \(q\in T(\Delta,p|_\Delta)\). The injectivity of the map
\(\Omega\mapsto(\Omega p_v)_{v\in\Delta}\) on skew-symmetric matrices
gives uniqueness.
\end{proof}

A tuple \(q\) on a vertex set containing \(\Delta\) is \emph{pinned on \(\Delta\)}
if \(q|_\Delta=0\). If \(q|_\Delta\in\mathcal V(\Delta,p|_\Delta)\) and all three edge
constraints on \(\Delta\) vanish on \(q\), Lemma~\ref{lem:rotation-on-triangle}
gives the unique trivial motion $q_{\rm triv}$ 
with $q|_\Delta=q_{\rm triv}|_\Delta$.  
Hence, \(q-q_{\rm triv}\) is pinned on \(\Delta\).
In particular, if \(\Delta\) is a triangle in \(\cl(E)\), each motion of
\(G=(V,E)\) can be pinned on \(\Delta\) by subtracting a unique trivial motion.

\subsection{Reduction of Theorem~\texorpdfstring{\ref{thm:main}}{1.1} to the spherical setting}
\label{subsec:spherical-reduction}
We will reduce Theorem~\ref{thm:main} to the following spherical version.
\begin{theorem}\label{thm:greatest}
For every finite set \(V\) and every \(K_5\)-matroid \(M\) on \(K(V)\),
$M\preceq\mathcal S_4(V)$.
\end{theorem}

\begin{proof}[Deduction of Theorem~\ref{thm:main} from Theorem~\ref{thm:greatest}]
By Lemma~\ref{lem:kfive-circuit}, \(\mathcal S_4(V)\) is a \(K_5\)-matroid.
Theorem~\ref{thm:greatest} places every \(K_5\)-matroid on \(K(V)\)
below \(\mathcal S_4(V)\), making \(\mathcal S_4(V)\) the unique maximal
\(K_5\)-matroid in the weak order. The conclusion follows from
Proposition~\ref{prop:euclidean}, which identifies \(\mathcal S_4(V)\)
with \(\mathcal R_3(V)\).
\end{proof}

\subsection{Inductive construction}
\label{sec:conclusion}


The following extension operations on a graph were introduced by  Henneberg \cite{H} and have become fundamental tools in combinatorial rigidity  theory.
The \(0\)-extension operation adds a new vertex with three neighbours.
The \(1\)-extension operation deletes an edge \(ab\) and adds a new vertex with
four neighbours, including \(a\) and \(b\).  It is well known that both operations preserve independence in the spherical rigidity matroid (see, for example, \cite{Whiteley1996}).


\begin{lemma}\label{lem:low-degree}
Let \(H=(V,E)\) be a graph  and let \(G\) be obtained from \(H\) by
adding a vertex \(u\) with neighbourhood \(S\subseteq V\). If \(|S|\le3\) and $H$ is independent in $\cS_4(V)$, then
\(G\) is independent in $\cS_4(V+u)$. If \(|S|=4\) and \(H+ab\) is independent in $\cS_4(V)$ for
some \(ab\in K(S)\setminus E(H)\), then \(G\) is independent in $\cS_4(V+u)$.
\end{lemma}

The following theorem is one of our main results.
It implies that X-replacement and double
V-replacement preserve 3-rigidity
and solves a conjecture of Tay and Whiteley~\cite{TayWhiteley}.

\begin{theorem}[X-replacement and double V-replacement]
\label{cor:replacement-conclusion}
Let \(H=(V,E)\) be a graph and \(S\subseteq V\) be a set of five vertices.
Let \(G\) be obtained from \(H\) by adding a vertex \(u\notin V\) with
neighbourhood \(S\subseteq V(H)\).
Then \(G\) is independent in \(\mathcal S_4(V+u)\) if either
\begin{enumerate}[label=\textup{(\roman*)},ref=\textup{(\roman*)}]
\item\label{item:replacement-x} there are two disjoint edges
\(e,f\in K(S)\setminus E\) such that \(H+\{e,f\}\) is independent in \(\mathcal S_4(V)\), or
\item\label{item:replacement-double-v} there are two sets
\(F,F'\subseteq K(S)\setminus E\), each consisting of two edges with a
common endpoint, the common endpoints of \(F\) and \(F'\) are distinct,
and \(H+F\) and \(H+F'\) are both independent in \(\mathcal S_4(V)\).
\end{enumerate}
\end{theorem}

Theorem~\ref{thm:greatest} follows from Lemma \ref{lem:low-degree} and
Theorem~\ref{cor:replacement-conclusion} using the proof technique of \cite[Theorem~3.6]{CJT1},
which is the counterpart of
Theorem~\ref{thm:greatest} for the generic \(C^1_2\)-cofactor matroid. More precisely, the proof of \cite[Theorem~3.6]{CJT1} verifies the following general statement.

\begin{proposition}
Let \(V\) be a finite set with \(|V|\geq 5\) and let $M$ be a $K_5$-matroid on $K(V)$ such that
the $0$-extension, $1$-extension, X-replacement and double V-replacement operations all preserve independence in $M$. Then $M$ is the unique maximal $K_5$-matroid on $K(V)$.   
\end{proposition}

\begin{proof}[Proof of Theorem~\ref{thm:greatest} assuming Theorem~\ref{cor:replacement-conclusion}]
The statement is trivial if \(|V|\leq 4\), since \(K_4\) is independent in the
spherical rigidity matroid by Lemma~\ref{lem:kfive-circuit}.
Hence we may assume that \(|V|\geq 5\).
Lemma \ref{lem:low-degree} and
Theorem~\ref{cor:replacement-conclusion} tell us that $\cS_4(V)$ satisfies the hypotheses of this proposition, so we can conclude that it is the unique maximal $K_5$-matroid on $K(V)$.
\end{proof}



\section{Extending infinitesimal motions}\label{sec:vertex-proof}
This section develops the tools we will use to analyse obstacles that could prevent
X-replacement and double V-replacement from preserving independence in the spherical rigidity matroid.
Each of the extension operations
introduced in the preceding subsection involves adding a vertex with
three, four, or five incident edges to a framework that may have
nontrivial infinitesimal motions. We ask which motions of the original
framework extend to satisfy the vertex constraint at the new vertex
and the edge constraints for the new edges. When the new vertex has
four or five neighbours, Lemma~\ref{lem:extend-vertex} gives the
conditions for a motion to extend in terms of a quadratic form and a linear form.

We will assume throughout this section that $V$ is a finite set of vertices and $p$ is a generic placement of $V$ in $\R^4$.

\subsection{Affine motions}

We will see in Section~\ref{sec:bad} that a motion which is nontrivial and
affine on a set of five vertices can be a major obstacle to proving that the
 X-replacement and double V-replacement operations preserve independence in $\cS_4(V)$. We will derive some basic properties of such motions in this subsection.

Let 
$S\subseteq V$.
A tuple \(q\in(\R^4)^S\) is said to be \emph{affine on \((S,p|_S)\)} if there
is a matrix \(A\in\R^{4\times4}\) with \(q_v=Ap_v\) for every
\(v\in S\). For a tuple on a superset of $S$, affineness on \((S,p|_S)\) means
affineness of its restriction. Affineness on \((S,p|_S)\) is unchanged by adding
a trivial motion \((\Omega p_v)_{v\in S}\), since \(A+\Omega\) gives the
affine expression for the sum.
A linear space \(U\subseteq (\R^4)^V\) is said to be \emph{affine on
\((S,p|_S)\)} if \(q|_{S}\) is affine on \((S,p|_S)\) for every $q\in U$.

Suppose \(S\) is a set of five vertices. 
Since $p$ is generic, 
the system of equations \[
 \sum_{v\in S}\lambda_vp_v={\bf 0},\qquad \sum_{v\in S}\lambda_v=1
\]
has a unique solution \(\lambda=(\lambda_v)_{v\in S}\),
which we will refer to as the \emph{linear dependence of \(p|_S\)}. By Cramer's rule, the coefficients
\(\lambda_v\) are rational functions over \(\Q\) of the coordinates of
\(p|_S\) and hence lie in \(\Q(p|_S)\). 
Since $p$ is generic,  \(\lambda_v\neq 0\) for all $v\in S$.

We can use the linear dependence $\lambda$ of $p|_S$ to define the \emph{affineness map} \(\alpha_S:(\R^4)^S\to\R^4\) by putting
\begin{equation}\label{eq:five-defect}
 \alpha_S(q)=\sum_{v\in S}\lambda_vq_v
 \mbox{ for each } q=(q_v)_{v\in S}\in(\R^4)^S.
\end{equation}
The following lemma shows that $\alpha_S(q)$ measures how far $q$ is from being affine on \((S,p|_S)\).
Recall the convention given in (\ref{eq:Qmatrix}) for the definition of $P_Y$ and $Q_Y$. 

\begin{setuplemma}\label{lem:allaff}
Let \(S\subseteq V\) be a set of five vertices and write
\(S=Y\sqcup\{v\}\) with \(|Y|=4\). Let \(\lambda\) be the linear
dependence of \(p|_S\) and let \(q\in\mathcal V(S,p|_S)\). Then
\[
 \alpha_S(q)=\lambda_v(q_v-Q_YP_Y^{-1}p_v).
\]
In particular, \(q\) is affine on \((S,p|_S)\) if and only if \(\alpha_S(q)={\bf 0}\).
\end{setuplemma}
\begin{proof}
Since $p$ is generic and $|Y|=4$, 
$\{p_u: u\in Y\}$ forms a basis of $\R^4$, and
\(Q_YP_Y^{-1}p_u=q_u\) for every \(u\in Y\). Subtracting the equation
\({\bf 0}=Q_YP_Y^{-1}\sum_{u\in S}\lambda_up_u\) from the equation
\(\alpha_S(q)=\sum_{u\in S}\lambda_uq_u\) gives the identity in the statement.
Since \(\lambda_v\ne0\), \(\alpha_S(q)={\bf 0}\) exactly when
\(Q_YP_Y^{-1}p_v=q_v\).
\end{proof}

When $q$ is indexed by $V$ and $S\subseteq V$, we simply write \(\alpha_S(q)\) for \(\alpha_S(q|_S)\).

\subsection{Vertex constraint and quadratic form}\label{subsec:vertex-quadratic}
Let 
$S\subseteq V$
and  $Y\subseteq S$ with $|Y|=4$.
Suppose that $q\in {\cal V}(S,p|_S)$ is affine on $(S,p|_S)$.
Then, $q_v=Q_YP_Y^{-1}p_v$ for each $v\in S$.
Since $q\in {\cal V}(S,p|_S)$, the vertex constraint at each $v\in S$ gives
\begin{equation}\label{eq:vertex-constraint}
p_v^{\top}Q_YP_Y^{-1}p_v=p_v^{\top} q_v=0\qquad (v\in S).
\end{equation}
In the subsequent analysis, it will be convenient not only to consider (\ref{eq:vertex-constraint})
as a linear system in $q$ but also to associate it with 
a quadratic system with the representation matrix $Q_YP_Y^{-1}$.
Hence, we introduce
\[
\phi_Y:\R^4\times (\R^4)^Y\rightarrow\R,\qquad \phi_Y(y,q)=y^\top Q_YP_Y^{-1}y.
\]
When \(q\) is defined on a vertex set containing \(Y\), we write
\(\phi_Y(y,q)\) for \(\phi_Y(y,q|_Y)\).
Let \(x=(x_1,\ldots,x_4)\) be a vector of indeterminates. For fixed
\(q\in\mathcal V(S,p|_S)\), substituting \(x\) for \(y\) in the defining formula of $\phi_Y$
gives a homogeneous quadratic form \(\phi_Y(x,q)\). 
We regard this  as an element of $\mathcal Q_4\subset \R(x)$,
where \(\mathcal Q_4\) denotes the space of homogeneous
quadratic forms in four indeterminates and $\R(x)$ denotes the rational function field over $\R$.

Since \(\mathcal Q_4\) has dimension \(10\) over \(\R\) and $p$ is generic, 
(\ref{eq:vertex-constraint}) implies
\begin{equation}\label{eq:generic-evaluations}
\dim \{\phi_Y(x,q): q\in {\cal V}(S,p|_S), \text{$q$ is affine on \((S,p|_S)\)}\}=\max \{10-|S|,0\}.
\end{equation}
Moreover, for fixed \(q\),
\begin{align}
 \phi_Y(x,q)=0 \text{ as a quadratic form in $x$}
 &\quad\Leftrightarrow\quad Q_YP_Y^{-1}\text{ is skew-symmetric}.
 \label{eq:phi-zero}
\end{align}


\subsection{Extension of motions}\label{subsec:extension-forms}

Let \(S\subseteq V\) be a set of five vertices.
We define
\[
 g_S:\R^4\times (\R^4)^S\rightarrow\R,\qquad
                         g_S(y,q)=y^\top \alpha_S(q).
\]
If \(q\) is defined on a vertex set containing \(S\), we sometimes write \(g_S(y,q)\) for \(g_S(y,q|_S)\).

For fixed \(q\in (\R^4)^S\), 
\(g_S(x,q)\)  is a linear form in the indeterminates $x$. 
Thus
\begin{equation}\label{eq:g-zero}
 g_S(x,q)=0 \text{ as a linear form in $x$} \quad\Leftrightarrow\quad \alpha_S(q)=0.
\end{equation}


The following lemma characterizes which infinitesimal motions of a generic framework extend
when a vertex with four or five neighbours is added. The extension
conditions for a vertex with five neighbours are central to our subsequent analysis.

\begin{lemma}\label{lem:extend-vertex}
Let \((H,p)\) be a generic framework, and let \(S\subseteq V(H)\) be a
set of four or five vertices. Let \(G\) be obtained from \(H\) by adding a vertex
\(u\) with neighbourhood \(S\). For \(y\in\R^4\setminus\{0\}\), let
\(p^+\) be the placement of \(G\) given by \(p^+|_H=p\) and
\(p^+_u=y\). Then a motion \(q\in M(H,p)\) extends to a motion of \((G,p^+)\)
if and only if 
\begin{equation}\label{eq:tworows}
 \phi_Y(y,q)=0\quad\text{and, when }|S|=5,\quad g_S(y,q)=0
\end{equation}
for some (or equivalently, every) four-element subset
\(Y\subseteq S\).
In addition, if \(q\) does extend, then its extension \(q^+\) is unique and
\(q^+_u=-(Q_YP_Y^{-1})^\top y\) for every four-element subset \(Y\subseteq S\).
\end{lemma}
\begin{proof}
Fix a four-element subset \(Y\subseteq S\). Let \(q^+\in(\R^4)^{V(G)}\)
satisfy \(q^+|_H=q\). For each $a\in Y$, we may use the identity \(q_a=Q_YP_Y^{-1}p_a\) to write the
edge constraint for \(ua\)
as
\begin{equation}\label{eq:four-extension-constraints}
 0=\sigma_{ua}(q^+)
 =p_a^\top\bigl(q^+_u+(Q_YP_Y^{-1})^\top y\bigr).
\end{equation}
Since the vectors \(p_a\), \(a\in Y\), form a basis of \(\R^4\), the four
edge constraints given by \eqref{eq:four-extension-constraints} determine
\(q^+_u=-(Q_YP_Y^{-1})^\top y\) uniquely.
With this value of \(q^+_u\), the vertex constraint at \(u\) is equivalent
to \(\phi_Y(y,q)=0\), since \(y^\top q^+_u=-y^\top(Q_YP_Y^{-1})^\top y=-\phi_Y(y,q)\).

When \(|S|=5\), we can write \(S=Y\sqcup\{v\}\) and let \(\lambda\) be the
linear dependence of \(p|_S\). By Lemma~\ref{lem:allaff} and the definition
of \(g_S\),
\[
 \sigma_{uv}(q^+)
 =y^\top(q_v-Q_YP_Y^{-1}p_v)
 =\frac{g_S(y,q)}{\lambda_v}.
\]
Since \(\lambda_v\ne0\), the edge constraint for \(uv\) is equivalent to
\(g_S(y,q)=0\).
\end{proof}

For \(y\in\R^4\setminus\{0\}\) and a four-element subset \(Y\subseteq S\),
the common kernel of the forms in \eqref{eq:tworows} on \(M(H,p)\) is the space of
motions that extend to \((G,p^+)\). Hence this kernel is independent of
\(Y\).

\section{Bad motions on five vertices}\label{sec:bad}
In this section, we consider a generic framework $(G,p)$ and ask
when a space of infinitesimal motions of $(G,p)$ 
extends to the new framework obtained by adding a new vertex of degree five at a generic position.
We begin by defining two types of such motions.


\begin{definition}\label{def:bad}
Let \(S\) be a set of five vertices with a generic placement $p$, and
 \(U\) be a linear space with  \(T(S,p)\subseteq U\subseteq\mathcal V(S,p)\).
\begin{description}
\item[(A)] A tuple \(q\in U\) is \emph{type A bad on \(S\)} if \(q\notin T(S,p)\),
\(q\) is affine on \((S,p)\), and \(\sigma_e(q)=0\) for some \(e\in K(S)\).
The space \(U\) is \emph{type A bad on \(S\)} if \(U\ne T(S,p)\),
\(U\) is affine on \((S,p)\) and, for some \(e\in K(S)\), we have \(\sigma_e(q)=0\) for all \(q\in U\).
\item[(B)] Fix distinct vertices \(a,b\in S\), put \(\Delta=S\setminus\{a,b\}\), and
assume that \(\sigma_e|_U=0\) for every \(e\in K(\Delta)\). For \(q\in U\),
write \(q'=q-q_{\mathrm{triv}}\), where \(q_{\mathrm{triv}}\in T(S,p)\) is the
unique trivial motion that agrees with \(q\) on \(\Delta\) (given by
Lemma~\ref{lem:rotation-on-triangle}). 
Then, $q'$ is pinned on $\Delta$. 
A tuple \(q\) is
\emph{type B bad with respect to \((\Delta,a,b)\)} if \(q'_a\ne0\) and
\(q'_b=\eta q'_a\) for some
\(\eta\in\R\setminus\{0\}\). The scalar \(\eta\) is unique since
\(q'_a\ne0\), and we call it the \emph{ratio} of \(q\) with respect
to \((\Delta,a,b)\). 

The space \(U\) is \emph{type B bad with respect to \((\Delta,a,b)\)}
if there exists a common \(\eta\in\R\setminus\{0\}\) which satisfies \(q_b=\eta q_a\)
for every \(q\in U\) pinned on \(\Delta\), and \(q_a\ne0\) for at least
one such \(q\). The latter condition makes \(\eta\) unique. We call
\(\eta\) the ratio of \(U\) with respect to \((\Delta,a,b)\).
A tuple or space is \emph{type B bad on \(S\)} if it is type B bad with
respect to some \((\Delta,a,b)\) with $S=\Delta\sqcup\{a,b\}$.
\end{description}

For a generic framework \((G,p)\) and a five-element set \(S\subseteq V(G)\),
we apply these definitions to \((S,p|_S)\).
A motion \(q\in M(G,p)\)
is type A or type B bad on \(S\) if $q|_S$ is bad of the corresponding type. 
We say that \(M(G,p)\) is type A or type B
bad on \(S\) if \(M(G,p)|_S\) has the corresponding property.
A motion or motion space is said to be \emph{bad on \(S\)} if it is either type A bad on \(S\) or
type B bad on \(S\).
\end{definition}


\paragraph{Comments on type A bad motions.}
There is a subtle difference between affineness and type A badness:
\begin{equation}\label{eq:affine-typeA}
\begin{split}
&\text{If \(M(G,p)\) is affine on \(S\) and \(\dim((M(G,p)|_S)/T(S,p|_S))\geq 2\),} \\
&\text{then \(M(G+e,p)\) is type A bad on $S$ for all $e\in K(S)$}.
\end{split}
\end{equation}
This follows since  the affineness of a motion on $S$ is preserved by edge addition.
Taking the contrapositive of (\ref{eq:affine-typeA}), we may deduce that if $M(G+e,p)$ is not type A bad on $S$ for some $e\in K(S)$ (which will follow from Theorem~\ref{thm:local} below), then either $M(G,p)$ is not  affine on $S$ or \(\dim((M(G,p)|_S)/T(S,p|_S))\leq 1\).


As an example consider a generic placement \(p\) of \(K_{4,5}\) and take \(S\) to be the part of the bipartition of size five. Then the motion space \(M(K_{4,5},p)|_S\)
is nontrivial and affine on \(S\). But it is not type A bad on $S$ since we do not have \(\sigma_e(q)=0\) for some \(e\in K(S)\) and all $q\in M(K_{4,5},p)|_S$.
\paragraph{Comments on type B bad motions.}
Let \(S\) be a set of five vertices with a generic placement
\(p=(p_v)_{v\in S}\). Let \(\lambda\) be the linear dependence of \(p\).
Fix distinct \(a,b\in S\) and put
\(\Delta=S\setminus\{a,b\}\). 
Suppose \(q\) is type B bad with respect to \((\Delta,a,b)\) with ratio
\(\eta\) and is pinned on \(\Delta\). Then \(q_b=\eta q_a\).
From the vertex constraints
at \(a,b\) we know  
\(q_a\perp p_a\) and \(q_b\perp p_b\). 
Hence, by the definition of type B,
\begin{equation}\label{eq:B1}
q|_\Delta=0 \quad \text{and} \quad q_a, q_b\in\langle p_a,p_b\rangle^\perp.
\end{equation}
Hence, if $U$ is a type B bad space on $S$, then $\dim(U/T(S,p))\leq 2$.

Since \(q|_\Delta=0\), we also have
\(\alpha_S(q)=(\lambda_a+\eta\lambda_b)q_a\) by the definition of $\alpha_S$.
Adding a trivial motion does not change whether a tuple is affine on \((S,p)\).
Hence, by Lemma~\ref{lem:allaff},
\begin{equation}\label{eq:B2}
\begin{split}
\text{a type B bad motion of ratio \(\eta\) with respect to}\\ 
\text{ $(\Delta,a,b)$
is affine on \(S\) if and only if $\eta=-\lambda_a/\lambda_b$.}
\end{split}
\end{equation} 
The same equivalence
holds for a type B bad space of ratio \(\eta\) with respect to
$(\Delta,a,b)$, since all its tuples
pinned on \(\Delta\) satisfy \(q_b=\eta q_a\) and at least one has \(q_a\ne0\).


\vspace{2em}

Cruickshank~\cite[Theorem~15]{Cruickshank} studied two-dimensional spaces
of infinitesimal motions on five vertices in \(\R^3\) with the following
two properties. The space contains no nonzero trivial motion, and for
almost every \(x\in\R^3\) some nonzero motion in the space extends to
a motion of the framework obtained by placing a new vertex at \(x\)
and joining it to all five vertices.
The following lemma gives an analogous result for the
spherical rigidity model.

We use the notations \(\phi_Y\) and \(g_S\) defined in Subsections~\ref{subsec:vertex-quadratic}
and~\ref{subsec:extension-forms}, respectively, and also \(V^*=\operatorname{Hom}_k(V,k)\) defined in the Introduction.

\begin{lemma}\label{lem:five}
Let \(S\) be a set of five vertices with a generic placement \(p\) in
\(\R^4\). Let \(T(S,p)\subseteq U\subseteq\mathcal V(S,p)\) be a subspace
with \(\dim (U/T(S,p))\ge2\). 
Fix a four-element subset \(Y\subset S\).
Suppose that the linear forms \(\phi_Y(y,\cdot)\) and \(g_S(y,\cdot)\)
are linearly dependent in \(U^*\) for every \(y\in\R^4\).
Then one of the
following holds.
\begin{enumerate}[label=\textup{(\roman*)},ref=\textup{(\roman*)}]
\item\label{item:rank-one-affine} \(U\) is affine on \(S\).
\item\label{item:rank-one-type-b} \(U\) is type B bad on \(S\).
\item\label{item:rank-one-four-trivial} There is a four-element subset
\(X\subset S\) such that \(q|_X\in T(X,p|_X)\) for all \(q\in U\).
\end{enumerate}
\end{lemma}

\begin{proof}
Let \(x\) be a vector of four indeterminates.
For \(q\in U\), write 
\[
\phi_q(x):=\phi_Y(x,q)=x^{\top} Q_YP_Y^{-1} x 
\quad \text{ and } \quad  g_q(x):=g_S(x,q)=x^{\top} \alpha_S(q)
\]
for simplicity of notation.
Since the two forms are linearly dependent at every point $y$ of \(\R^4\)
and $\phi_q(x)$ and $g_q(x)$ are polynomials in $x$,
we have the polynomial identity
\begin{equation}\label{eq:five-common-factor0}
                     \phi_qg_r=\phi_rg_q\qquad(q,r\in U).
\end{equation}
If \(g_q=0\) for every \(q\in U\), then \(\alpha_S\) vanishes on \(U\) by
\eqref{eq:g-zero}, so \(U\) is affine on \(S\) by Lemma~\ref{lem:allaff},
implying (i).
Suppose therefore that \(g_r\ne0\) for some \(r\in U\).
We show (ii) or (iii) holds.

We first claim that
\begin{equation}\label{eq:five-common-factor1}
 \{q\in U: \alpha_S(q)=0\}=T(S,p).
\end{equation}
Indeed, one inclusion always holds since 
$T(S,p)\subseteq U$ and every trivial motion is affine on \(S\). 
To verify equality, choose any $q\in U$ with \(\alpha_S(q)=0\). 
Then \(g_q=0\). 
By (\ref{eq:five-common-factor0}) and  \(g_r\ne0\),
we have \(\phi_q=0\), so \(Q_YP_Y^{-1}\) is
skew-symmetric by \eqref{eq:phi-zero}. 
By Lemma~\ref{lem:allaff},
\(\alpha_S(q)=0\) gives \(q_w=Q_YP_Y^{-1}p_w\) for every \(w\in S\). Since $Q_YP_Y^{-1}$ is skew-symmetric, this implies that
\(q\) is a trivial motion on \(S\), and hence
(\ref{eq:five-common-factor1}) holds.

\begin{claim}\label{claim:five-common-factor}
There is a vector \(d\in\R^4\)
such that
\begin{equation}\label{eq:five-common-factor2}
                     \phi_q(x)=(d^\top x)g_q(x)\qquad(q\in U).
\end{equation}
\end{claim}
\begin{claimproof}{claim:five-common-factor}
By \eqref{eq:five-common-factor1} and a hypothesis of the lemma, \(\dim \alpha_S(U)=\dim(U/T(S,p))\ge2\).
Hence, we can choose  \(q_1,q_2\in U\) such that \(\alpha_S(q_1)\) and \(\alpha_S(q_2)\) are
linearly independent. This implies that
the linear forms \(g_{q_1}\) and \(g_{q_2}\) are linearly independent
in \((\R^4)^*\), so they
are relatively prime in \(\R[x]\). In addition, \eqref{eq:five-common-factor0} gives
\[
 \phi_{q_1}g_{q_2}=\phi_{q_2}g_{q_1}.
\]
Since \(g_{q_1}\) and \(g_{q_2}\) are relatively prime, \(g_{q_1}\)
divides \(\phi_{q_1}\). The homogeneity of those forms now gives
\(\phi_{q_1}=(d^\top x)g_{q_1}\) for some \(d\in\R^4\).

For arbitrary \(q\in U\), we can substitute the factorization \(\phi_{q_1}=(d^\top x)g_{q_1}\) 
into
\(\phi_qg_{q_1}=\phi_{q_1}g_q\) and cancel \(g_{q_1}\) to
obtain
\eqref{eq:five-common-factor2}.
\end{claimproof}

Write \(S=Y\sqcup\{v\}\), and let \(\lambda\) be the linear dependence
of \(p\). Fix \(d\) satisfying \eqref{eq:five-common-factor2}. For
\(q\in U\), put \(A_q=Q_YP_Y^{-1}\) and \(c_q=\alpha_S(q)\).
Since \(\phi_q(x)=x^\top A_qx\) and \(g_q(x)=x^\top c_q\),
\eqref{eq:five-common-factor2} gives \(x^\top(A_q-c_qd^\top)x=0\).
Thus \(A_q-c_qd^\top\) is skew-symmetric.

Put \(q'_w=q_w-(A_q-c_qd^\top)p_w\) for \(w\in S\).
The skew-symmetry of \(A_q-c_qd^\top\) gives \(q'-q\in T(S,p)\), and hence \(q'\in U\).
When \(w\in Y\), we have \(q_w=A_qp_w\) by the definition of $A_q$, and Lemma~\ref{lem:allaff} now gives
\(q_v=A_qp_v+c_q/\lambda_v\). Hence
\[
 \begin{aligned}
 q'_w &= A_qp_w-(A_q-c_qd^\top)p_w=(d^\top p_w)c_q
                        && (w\in Y),\\
 q'_v &= A_qp_v+c_q/\lambda_v-(A_q-c_qd^\top)p_v
                      =(d^\top p_v+1/\lambda_v)c_q.
 \end{aligned}
\]
Let \(\mu_w=d^\top p_w\) for \(w\in Y\) and put
\(\mu_v=d^\top p_v+1/\lambda_v\). These coefficients are independent
of \(q\), and we have
\begin{equation}\label{eq:scaling}
 q'_z=\mu_z c_q \mbox{ for all }z\in S.
\end{equation}

Let \(C=\{z\in S:\mu_z=0\}\). For \(z\in S\setminus C\), the vertex
constraint on \(q'\) at \(z\) and \eqref{eq:scaling} give
\(p_z^\top c_q=0\). As \(q\) ranges over \(U\), \(c_q\) ranges over
\(\alpha_S(U)\), so \(p_z\in \alpha_S(U)^\perp\) for all \(z\in S\setminus C\).
Together with \eqref{eq:five-common-factor1} and a hypothesis of the lemma, this gives
\[
 \dim {\rm span}\{p_z: z\in S\setminus C\}\leq \dim \alpha_S(U)^\perp=4-\dim \alpha_S(U)=4-\dim(U/T(S,p))\le2.
\]
The genericity of $p$ now implies that \(|S\setminus C|\le2\).
Since $|S|=5$, we obtain \(|C|\ge3\).

On the other hand, for each $w\in C$, (\ref{eq:scaling}) gives $q'_w=0$.
Since $q$ is chosen arbitrarily, 
this implies that $q|_C$ is trivial for all $q\in U$.
In particular, if $|C|\geq 4$, then (iii) holds.

It remains to consider the case when $|C|=3$.
Write \(S\setminus C=\{a,b\}\). 
Then $q|_C$ is trivial and $q'$ is pinned on $C$.
Also, for $a,b$, (\ref{eq:scaling}) gives 
\(q'_b=(\mu_b/\mu_a)q'_a\), with \(q'_a\ne0\) for any nontrivial  \(q\in U\). 
Hence \(U\) is type B bad with respect to $(C,a,b)$ with ratio \(\mu_b/\mu_a\).
\end{proof}

Lemma 4.2 has the  following consequence for a proof of 
Theorem~\ref{cor:replacement-conclusion}. Suppose that $H$ satisfies the hypotheses of Theorem~\ref{cor:replacement-conclusion}.
Then either $H+\{e,f\}$ or $H+F$ is independent,
so $\dim ((M(H,p)|_S)/T(S,p|_S))\geq 2$ for any generic placement $p$ of $H$.
We will show below that, if $G$ is not independent, then the hypotheses of Lemma \ref{lem:five} hold with $U=M(H,p)|_S$  for some 4-element subset $Y\subset S$.  This will imply that   
Lemma \ref{lem:five} (i), (ii) or (iii)  holds for $M(H,p)|_S$. 
Lemma \ref{lem:five}(iii) is excluded since,
for every four-element subset \(X\subseteq S\),  
hypotheses (i) and (ii) of Theorem~\ref{cor:replacement-conclusion} give an edge \(e\in K(X)\) such that \(\sigma_e\) is nonzero on
\(M(H,p)|_S\). In Lemma \ref{lem:five}(ii), $M(H,p)$ is bad of type B.
In  Lemma \ref{lem:five}(i),  $M(H+e,p)$ is bad of type A for all $e\in K(S)$ by (4.1).
Thus, either $M(H,p)$ or $M(H+e,p)$ is bad.
The following theorem, which is the main technical contribution of this paper, rules out the latter two cases.
\begin{theorem}\label{thm:local}
Let \((G,p)\) be a generic framework, and let \(S\subseteq V(G)\) be a
set of five vertices. Then \(M(G,p)\) is not bad on \(S\).
\end{theorem}
The remaining sections of this paper will be  devoted to proving Theorem~\ref{thm:local}.
Before moving on to this proof, we formalise the sketch proof in the previous paragraph to  confirm that Theorem~\ref{thm:local} implies 
Theorem~\ref{cor:replacement-conclusion}, and hence also Theorem~\ref{thm:main}. 

We adopt the following convention for the rest of the paper.
Let \(p\) be a placement of \(G\) and let \(S\subseteq V(H)\subseteq V(G)\).
We write \(p\) for \(p|_H\) in \(M(H,p)\) and \(T(H,p)\),
and for \(p|_S\) in \(T(S,p)\) and \(\mathcal V(S,p)\).

\begin{proof}[Proof of Theorem~\ref{cor:replacement-conclusion} assuming Theorem~\ref{thm:local}]
Let \(H\), \(S\), 
\(G\) and 
\(u\) be as in the hypotheses of Theorem~\ref{cor:replacement-conclusion}
and $p$ be a generic placement of \(G\). 

Hypotheses (i) and (ii) of Theorem~\ref{cor:replacement-conclusion} both imply that we may
choose a two-element set
\(F\subseteq K(S)\setminus E\) such that \(H+F\) is independent.
Then \(r(E\cup F)=r(E)+2\), so the dimension formula gives
$$\dim (M(H+F,p)/T(H,p))=\dim (M(H,p)/T(H,p))-2.$$ 
If $\dim((M(H,p)|_S)/T(S,p))\leq 1$,
then we would have 
$$\dim(M(H+F,p)/T(H,p))\geq \dim(M(H+K(S),p)/T(H,p))\geq \dim(M(H,p)/T(H,p))-1,$$
contradicting the previous equality.
Hence, 
\begin{equation}\label{eq:44-27-2}
   \dim((M(H,p)|_S)/T(S,p))\geq 2.
\end{equation}


Suppose, for a contradiction, that \(G\) is dependent, and fix a four-element subset \(Y\subseteq S\).
Since \(G\) has \(|E(H)|+5\) edges, \(r(E(G))\le|E(H)|+4\).
The dimension formula and independence of \(H\) now give
\(\dim M(G,p)\ge\dim M(H,p)-1\). 


Lemma~\ref{lem:extend-vertex} implies that
 a motion \(q\in M(H,p)\) extends to a motion in
 \(M(G,p)\) if and only if
\begin{equation}\label{eq:44-27}
\phi_Y(p_u,q|_S)=0 \quad\text{and}\quad g_S(p_u,q|_S)=0.
\end{equation}
Since the extension of $q$ is unique, again by Lemma~\ref{lem:extend-vertex}, and \(\dim M(G,p)\ge \dim M(H,p)-1\), the space
of extendable motions has codimension at most one in \(M(H,p)\). Hence at
least one of the two conditions in \eqref{eq:44-27} is redundant on
\(M(H,p)\). Since both conditions depend only on \(q|_S\),
\(\phi_Y(p_u,\cdot)\) and \(g_S(p_u,\cdot)\) are linearly dependent in
\((M(H,p)|_S)^*\).

The linear dependence of \(\phi_Y(y,\cdot)\) and \(g_S(y,\cdot)\) in
\((M(H,p)|_S)^*\) is given by a system of polynomial equations in \(y\). Since these equations
hold at the generic point \(p_u\), they hold at every \(y\in\R^4\).
Together with (\ref{eq:44-27-2}), this tells us that $(S,p|_S)$ satisfies the hypotheses of Lemma~\ref{lem:five} with \(U=M(H,p)|_S\). Hence $U=M(H,p)|_S$ satisfies Lemma~\ref{lem:five} (i), (ii) or (iii).
\par

Suppose Lemma~\ref{lem:five}(iii) holds for  $U=M(H,p)|_S$,
and let $X\subseteq S$ be a four-element subset 
such that $q|_X\in T(X,p)$ for all $q\in M(H,p)|_S$. 
Let $v$ be the vertex with $S=X\cup \{v\}$.
In an X-replacement,
at least one of the two disjoint edges avoids \(v\). In a double
V-replacement, one of the two common endpoints differs from \(v\), and
at least one of the two edges at this common endpoint also avoids \(v\).
The hypothesis~\ref{item:replacement-x} or~\ref{item:replacement-double-v}
of Theorem~\ref{cor:replacement-conclusion} now implies that,
in both cases, \(H+e\) is independent for some edge \(e\in K(X)\setminus E\).
This contradicts the fact that \(q|_X\in T(X,p)\) for all \(q\in M(H,p)|_S\).

If Lemma~\ref{lem:five}\ref{item:rank-one-affine} holds, then
\(M(H+e,p)\) is type A bad on \(S\) for all $e\in K(S)$ by \eqref{eq:affine-typeA}.
And if Lemma~\ref{lem:five}~\ref{item:rank-one-type-b} holds, then \(M(H,p)\) is
type B bad on \(S\).
Both alternatives contradict Theorem~\ref{thm:local}. 
This completes the proof of Theorem~\ref{cor:replacement-conclusion}.
\end{proof}

\section{Minimal counterexamples to Theorem \ref{thm:local}}\label{sec:one}

\begin{definition}\label{def:smallest-counterexample}
Let \((G,p)\) be a generic framework and  \(S\subseteq V(G)\) be a set
of five vertices. We say that \((G,p)\) is a \emph{counterexample (to Theorem \ref{thm:local}) with respect to \(S\)}
if \(M(G,p)\) is bad on \(S\).
Put \(D_S(G)=\sum_{v\in S}\deg_G(v)\). A \emph{minimal counterexample}
is a counterexample \((G,p)\) with respect to some \(S\) for which
\[
 \bigl(|V(G)|,\ \dim(M(G,p)/T(G,p)),\ |E(G)|,\ -D_S(G)\bigr)
\]
is lexicographically minimum over all counterexamples and their
respective five-element sets.
\end{definition}

\subsection{Properties of a minimal counterexample}\label{subsec:one-normalize}
We say that a graph $G$ {\em has $t$ degrees of freedom}, or more concisely that $G$ {\em is $t$-dof}, if $\dim(M(G,p)/T(G,p))=t$ for some, or equivalently every, generic $p$.

Basic properties of a minimal counterexample are summarized in the following lemma.
\begin{lemma}\label{lem:one-normalize}
Let \((G,p)\) be a minimal counterexample  with specified set \(S\)
and $G=(V,E)$ with \(n=|V|\). Then:
\begin{enumerate}[label=\textup{(\roman*)},ref=\textup{(\roman*)}]
\item\label{item:normalize-motion} \(\dim(M(G,p)/T(G,p))=1\) and 
       \(q|_S\notin T(S,p)\) for all \(q\in M(G,p)\setminus T(G,p)\);
\item\label{item:normalize-edges} $E$ is independent in \(\mathcal S_4(V)\)
      and $|E|= 3n-7$;
\item\label{item:normalize-closure} \(K(S)\cap\cl(E)=K(S)\cap E\);
\item\label{item:normalize-bad-edgesA}
       \(K(S)\cap E\ne\varnothing\) when \(M(G,p)\) is type A bad on \(S\);
       \item\label{item:normalize-bad-edgesB}
       \(K(\Delta)\cup\{ab\}\subseteq E\)
      when \(S=\Delta\sqcup\{a,b\}\) and \(M(G,p)\) is type B bad with respect
      to \((\Delta,a,b)\).
\end{enumerate}
\end{lemma}

\begin{proof}
Since \(M(G,p)\) is bad on \(S\), \(M(G,p)|_S\ne T(S,p)\) by the definition of badness.
Hence, there exists an edge \(e\in K(S)\setminus\cl(E)\).
Choose any base \(B\) of \(E\) in $\cS_4(V)$. Then \(B+e\) is independent, and we can
extend \(B+e\) to a base \(B'\) of $\cS_4(V)$.
Let \(H=(V,B'-e)\).
We claim that
\begin{equation}\label{eq:52}
\text{$H$ is a 1-dof independent counterexample.}
\end{equation}
Indeed, since \(E(H)=B'-e\) and \(B'\) is a base, \(H\) is 1-dof and independent.
Also, \(B\subseteq E(H)\) implies
\(E\subseteq\cl(B)\subseteq\cl(E(H))\). Hence, \(M(H,p)\subseteq M(G,p)\).
Moreover, since \(e\notin\cl(E(H))\) and \(e\in K(S)\), \(M(H,p)|_S\ne T(S,p)\).
The badness of \(M(G,p)\) now implies the badness of \(M(H,p)\), so
\eqref{eq:52} holds.

By \(|V(G)|=|V(H)|\) and \eqref{eq:52}, the minimality of \((G,p)\) gives
\(\dim(M(G,p)/T(G,p))=1\) and \(|E|\le |E(H)|\). Since both
frameworks have one degree of freedom and \(H\) is independent, the
dimension formula gives
\(r(E)=|E(H)|=3n-7\). Hence
\(B=E=E(H)\), \(G=H\) and
\(M(G,p)|_S=M(H,p)|_S\ne T(S,p)\). Since \(\dim(M(G,p)/T(G,p))=1\),
every nontrivial motion of \(G\) restricts to a nontrivial motion on \(S\).
This proves~\ref{item:normalize-motion} and~\ref{item:normalize-edges}.

For~\ref{item:normalize-closure}, suppose, for a contradiction, that there exists an edge
\(e\in(K(S)\cap\cl(E))\setminus E\). Then \(E+e\) contains a unique
circuit \(C\). Since \(K(S)\) is the only circuit on \(S\) and
\(K(S)\not\subseteq\cl(E(G))\) by~\ref{item:normalize-motion}, we can choose an edge
\(e'\in C\setminus K(S)\).
Then \(\cl(E+e-e')=\cl(E)\), and hence \((G+e-e',p)\) is a counterexample
with \(D_S(G+e-e')>D_S(G)\). This contradicts the minimality of \((G,p)\).

For~\ref{item:normalize-bad-edgesA}, if \(M(G,p)\) is type A bad on \(S\), then
there exists an edge \(e\in K(S)\) with \(\sigma_e|_{M(G,p)}=0\). Then
\(e\in\cl(E)\), and~\ref{item:normalize-closure} gives \(e\in E\).

For~\ref{item:normalize-bad-edgesB}, we suppose that
 \(M(G,p)\) is type B bad with respect to \((\Delta,a,b)\) with ratio
\(\eta\). Then \(K(\Delta)\subseteq\cl(E)\). For every motion \(q\in M(G,p)\) which is pinned
on \(\Delta\), the relation \(q_b=\eta q_a\) with \(\eta\ne0\) and the vertex
constraints at \(a,b\) give \(q_a\perp \langle p_a,p_b\rangle \), so \(\sigma_{ab}(q)=0\).
Since \(\sigma_{ab}\) vanishes on \(T(G,p)\) and every motion in $M(G,p)|_S$ differs from a motion pinned on \(\Delta\) by a trivial motion, this implies that \(ab\in\cl(E)\).
We can now use~\ref{item:normalize-closure} to obtain \(K(\Delta)\cup\{ab\}\subseteq E\).
\end{proof}

Given a framework $(G,p)$ and a vertex
\(u\in V(G)\), we will often compare \(M(G,p)\) with \(M(G-u,p)\). The following lemma gives some useful properties for these comparisons.

\begin{lemma}\label{lem:one-vertex-deletion}
Let \((G,p)\) be a minimal counterexample with respect to \(S\) with $G=(V,E)$.
\begin{enumerate}[label=\textup{(\roman*)},ref=\textup{(\roman*)}]
\item\label{item:vertex-deletion-dimension}
      For every \(u\in V(G)\), we have
      \(\dim(M(G-u,p)/T(G-u,p))=\deg_G(u)-2\).
\item\label{item:vertex-deletion-neighbourhood}
      For every \(u\in V\setminus S\), if \(q\in M(G-u,p)\) satisfies
      \(q|_{N_G(u)}\in T(N_G(u),p)\), then \(q\in T(G-u,p)\).
\item\label{item:vertex-deletion-field}
      For every \(u\in V\setminus S\), if \(q\in M(G,p)\) and all entries of $q|_{G-u}$
      lie in \(\Q(p|_{G-u})\), then $q$  is trivial.
\end{enumerate}
\end{lemma}

\begin{proof}
For~\ref{item:vertex-deletion-dimension}, write \(n=|V|\) and fix
\(u\in V(G)\). By Lemma~\ref{lem:one-normalize}\ref{item:normalize-edges},
\(G\) is independent and has \(3n-7\) edges.  
Hence \(G-u\) is also independent and has \(3n-7-\deg_G(u)\) edges.
Since $G-u$ has at least four vertices, $\dim T(G-u,p)=6$. Therefore
\[
 \dim(M(G-u,p)/T(G-u,p))=3(n-1)-(3n-7-\deg_G(u))-6=\deg_G(u)-2
\]
and (i) holds.

It remains to prove
\ref{item:vertex-deletion-neighbourhood} and~\ref{item:vertex-deletion-field}.
Choose \(u\in V\setminus S\) and let \(H=G-u\) and \(Y=N_G(u)\).
Restriction sends \(T(G,p)\) onto \(T(H,p)\).
By Lemma~\ref{lem:one-normalize}\ref{item:normalize-motion},
\(\dim(M(G,p)/T(G,p))=1\), and every nontrivial motion of \((G,p)\) restricts
to a nontrivial motion on \(S\). Since \(S\subseteq V(H)\), every
nontrivial motion of \((G,p)\) also restricts to a nontrivial motion of \((H,p|_H)\).
Hence
\(\dim((M(G,p)|_H)/T(H,p))=1\).
If \(M(H,p)=
M(G,p)|_H\),
then \(M(H,p)|_S=M(G,p)|_S\) and \((H,p|_H)\) is a
counterexample with respect to \(S\) on fewer vertices than \((G,p)\).
Thus \(M(H,p)\) properly contains 
$M(G,p)|_H$
and hence
\(\dim(M(H,p)/T(H,p))\ge2\). We can now use~\ref{item:vertex-deletion-dimension} to deduce that
\(\deg_G(u)\ge4\).

For~\ref{item:vertex-deletion-neighbourhood}, choose \(q\in M(H+K(Y),p)\).
By \eqref{eq:restrkernel}, \(q|_Y\in T(Y,p)\), so there is a
skew-symmetric matrix \(\Omega\) with \(q_v=\Omega\, p_v\) for all \(v\in Y\).
Extend \(q\) to a tuple \(q^+\) on \(V(G)\) by putting
\(q^+_u=\Omega\, p_u\). Since \(q^+|_{Y\cup\{u\}}\in T(Y\cup\{u\},p)\),
\(q^+\) satisfies the vertex constraint at \(u\) and all incident
edge constraints. Thus \(q^+\in M(G,p)\). Since $q$ is an arbitrary motion in $M(H+K(Y),p)$, this gives 
\[
 T(H,p)\subseteq M(H+K(Y),p)\subseteq M(G,p)|_H.
\]
If \(M(H+K(Y),p)\) contained a nontrivial motion, then the second
inclusion would hold with equality (because 
\(\dim((M(G,p)|_H)/T(H,p))=1\)).
This would give \(M(H+K(Y),p)|_S=M(G,p)|_S\) and imply that $(H+K(Y),p|_H)$ is a smaller counterexample than \((G,p)\).
Thus \(M(H+K(Y),p)=T(H,p)\), which proves
\ref{item:vertex-deletion-neighbourhood} by \eqref{eq:restrkernel}.

For~\ref{item:vertex-deletion-field}, choose \(q\in M(G,p)\) and suppose that all
entries of \(q|_H\) lie in \(\Q(p|_H)\). Choose a four-element subset
\(Y_0\subseteq Y\). By genericity, \((p_v)_{v\in Y_0}\) is a basis of
\(\R^4\), so \(A_q=Q_{Y_0}P_{Y_0}^{-1}\) is defined and has entries in $\Q(p|_H)$.
The edge constraints for \(uv\), \(v\in Y_0\), give
\[
 p_v^\top q_u+p_u^\top q_v
 =p_v^\top(q_u+A_q^\top p_u)=0\qquad(v\in Y_0).
\]
Since \((p_v)_{v\in Y_0}\) is a basis of \(\R^4\), we have
\(q_u=-A_q^\top p_u\).

The vertex constraint at \(u\) gives
\(0=p_u^\top q_u=-\phi_{Y_0}(p_u,q)\). Let \(x\) be a vector of four
indeterminates. Then the quadratic form \(\phi_{Y_0}(x,q)=x^\top A_qx\) has
coefficients in $\Q(p|_H)$. Since the coordinates of \(p_u\) are algebraically
independent over $\Q(p|_H)$ and  \(\phi_{Y_0}(p_u,q)=0$,  we have \(\phi_{Y_0}(x,q)=0\). We can now apply  \eqref{eq:phi-zero} to deduce that \(A_q\) is skew-symmetric. In particular, \(q_u=A_qp_u\).

For \(v\in Y\setminus Y_0\), the edge constraint for \(uv\) now gives
\(p_u^\top(q_v-A_qp_v)=0\). Since \(q_v-A_qp_v\) has entries in $\Q(p|_H)$,
algebraic independence gives \(q_v=A_qp_v\). We also have \(q_v=A_qp_v\)
for \(v\in Y_0\) by the definition of \(A_q\). Since \(A_q\) is
skew-symmetric, \(q|_Y\in T(Y,p)\). By~\ref{item:vertex-deletion-neighbourhood},
\(q|_H\in T(H,p)\). In particular \(q|_S\in T(S,p)\), so
Lemma~\ref{lem:one-normalize}\ref{item:normalize-motion} gives \(q\in T(G,p)\).
\end{proof}

\subsection{Tools for analyzing motions of a minimal counterexample}
In the subsequent analysis of a minimal counterexample $(G,p)$, we will often delete a vertex \(u\) outside
\(S\) from  \(G\) to obtain \(H=G-u\).
Our goal in this subsection is to establish a local linear condition
on \(S\) that distinguishes \(M(G,p)|_S\) from \(M(H,p)|_S\)
(Lemma~\ref{lem:linear-condition-on-S}). This will enable us to restrict
the analysis of extendable motions to a codimension-one subspace of
\(M(H,p)\) defined independently of \(p_u\).

\begin{lemma}\label{lem:one-ratio}
Let \((G,p)\) be a generic framework with $G=(V,E)$,  \(\Delta\) be a triangle in
\(\cl(E)\), and  \(a,b\) be distinct vertices in \(V\setminus \Delta\).
Put \(S=\Delta\sqcup\{a,b\}\).
Let \(\mathcal Y\) be a (possibly empty) family of five-element subsets of
\(V\), and let
\[
 W=\{q\in M(G,p):\text{$q$ is affine on every }Y\in\mathcal Y\}.
\]
Suppose that  \(p_b^\top q_a=0\) for every \(q\in W\) which is pinned on \(\Delta\), and that
there exists a tuple \(\widetilde q\in W\) which is type B bad with respect
to \((\Delta,a,b)\). Then \(W|_S\) is type B bad with respect to \((\Delta,a,b)\).
\end{lemma}

\begin{proof}
The motions of \((G,p)\) that are affine on every \(Y\in\mathcal Y\)
form a linear space containing \(T(G,p)\). Thus \(W|_S\) is a linear space
containing \(T(S,p)\). Since \(\Delta\) is a triangle in \(\cl(E)\), every 
\(q\in W\) satisfies the edge constraints on \(\Delta\).

For \(Y\in\mathcal Y\), the vectors \(\binom{p_v}{1}\), \(v\in Y\),
form a basis of \(\R^5\) by genericity. Hence we may choose an $\epsilon>0$ such that, for every placement \(x=(x_v)_{v\in V}\) with $\|x-p\|<\epsilon$,
the coefficients \(\lambda_v(x|_Y)\) of the linear
dependence of \(x|_Y\), normalised by \(\sum_{v\in Y}\lambda_v(x|_Y)=1\),
are defined and are rational functions  of the coordinates
of \(x|_Y\) over \(\Q\). Let \(A(x)\) be the coefficient matrix of the 
linear system of equations with variables \(z=(z_v)_{v\in V}\in(\R^4)^V\) given by

\[
\begin{split}
 &x_v^\top z_v=0\quad(v\in V),\qquad
 x_v^\top z_w+x_w^\top z_v=0\quad(vw\in E),\\
 &z_v=0\quad(v\in\Delta),\qquad
 \sum_{v\in Y}\lambda_v(x|_Y)z_v=0\quad(Y\in\mathcal Y).
\end{split}
\]
By Lemma~\ref{lem:allaff}, \(\ker A(p)\) 
consists of the motions in $W$ which are
 pinned on \(\Delta\), 
and hence the restrictions  of the motions in \(\ker A(p)\) to \(S\) are exactly
the tuples in \(W|_S\) which are pinned on \(\Delta\).

By Lemma~\ref{lem:rotation-on-triangle} and the fact that  \(T(G,p)\subseteq W\), we may
assume that the given motion \(\widetilde q\) is pinned on \(\Delta\). 
Since \(\widetilde q\) is type B bad with respect
to \((\Delta,a,b)\), we have \(\widetilde q_a\ne0\) and
\(\widetilde q_b=\eta \widetilde q_a\), where \(\eta\ne0\) is the ratio of \(\widetilde q\).
Fix \(q\in\ker A(p)\), \(d\in\R^4\), and \(t\in \R\) 
and put
\[
 x_v(t)=p_v+t(d^\top \widetilde q_v)d,\qquad
 y_v(t)=p_v+t(d^\top q_v)d\qquad(v\in V).
\]
\begin{claim}\label{claim:one-constraint-values}
Suppose \(t\) is  chosen to be sufficiently close to zero so that both $\|x(t)-p\|<\epsilon$ and $\|y(t)-p\|<\epsilon$. Then there exists a vector \(s\), independent of \(t\), such that
\(A(x(t))q=A(y(t))\widetilde q=t s\) for all such $t$.
\end{claim}
\begin{claimproof}{claim:one-constraint-values}
The hypothesis on $t$ ensures that $A(x(t)), A(y(t))$ are well defined and their entries are rational functions of $p,t$.

Since \(\widetilde q,q\in\ker A(p)\), the entry of \(A(x(t))\, q\) for the vertex
constraint at \(v\) is \(t(d^\top \widetilde q_v)(d^\top q_v)\), and the entry for
the edge constraint at \(vw\) is
\[
 t\bigl((d^\top \widetilde q_v)(d^\top q_w)+(d^\top \widetilde q_w)(d^\top q_v)\bigr).
\]
These are also the entries of \(A(y(t))\,\widetilde q\) for the same constraints.
In addition, the entries for the pinning conditions are zero in both products.

It remains to consider the affine constraints for these products. Choose \(Y\in\mathcal Y\), and let \(\lambda\) be the linear dependence of
\(p|_Y\). Since \( \widetilde q,q\in\ker A(p)\),
\[
 \sum_{v\in Y}\lambda_v  \widetilde q_v=\sum_{v\in Y}\lambda_v q_v=0.
\]
Hence \(\sum_{v\in Y}\lambda_v x_v(t)=\sum_{v\in Y}\lambda_v y_v(t)=0\).
Since \(\sum_{v\in Y}\lambda_v=1\), the coefficients \(\lambda_v\)
also give the linear dependencies of \(x(t)|_Y\) and \(y(t)|_Y\).
Thus the entries for the affine condition on \(Y\) are zero in both
products. This implies that \(A(x(t))q=A(y(t)) \widetilde q=t s\) for some vector \(s\)
independent of \(t\).
\end{claimproof}

Let \(\ell(x)\in(\R^4)^V\) be the row vector with $x_b^\top$ in the entries indexed by the vertex $a$ and zeros elsewhere. 
By hypothesis, we have $p_b^\top q_a=0$ for every $q\in W$ which is pinned on $\Delta$. This implies that $\ell(p)q=0$ for each $q\in \ker A(p)$ 
and hence $\ell(p)$ lies in the row space of \(A(p)\). Choose a set of linearly independent rows
which span this row space and then choose a nonsingular minor of these rows. Solving for
the coefficients using this minor and replacing \(p\) by \(x\) gives a
row \(h(x)\) of rational functions over \(\Q\), defined at \(p\), with
\(\ell(p)=h(p)A(p)\). Since \(p\) is generic, the rational functions
in \(\ell(x)-h(x)A(x)\) vanish identically. Thus
\(\ell(x)=h(x)A(x)\) for all \(x\) sufficiently close to \(p\).

Claim~\ref{claim:one-constraint-values} implies that \(h(x(t))A(x(t))q
=t h(x(t))s\) for all $t$ sufficiently close to zero. Substituting \(h(x(t))A(x(t))=\ell(x(t))\) and $x_b(t)=p_b+t(d^\top \widetilde q_b)d$, and using the fact that $p_b^\top q_a=0$ since 
$q\in \ker A(p)$ now gives
\[
 t(d^\top  \widetilde q_b)(d^\top q_a)=t\,h(x(t))\,s.
\]
A similar argument applied to the equation \(h(y(t))A(y(t))\widetilde q
=t h(y(t))s\) 
gives 
\[
 t(d^\top q_b)(d^\top  \widetilde  q_a)=t\,h(y(t))\,s.
\]
We can divide both displayed equations by \(t\ne0\) and then let \(t\to0\). Since \(h\)
is continuous at \(p\), we have $\lim_{t\to 0} h(x(t)) =h(p)=\lim_{t\to 0} h(y(t))$. This gives
\begin{equation}\label{eq:one-ratio-bilinear}
 (d^\top  \widetilde q_b)(d^\top q_a)=(d^\top q_b)(d^\top  \widetilde  q_a).
\end{equation}
Substituting \( \widetilde q_b=\eta  \widetilde q_a\) gives
\((d^\top  \widetilde q_a)d^\top(q_b-\eta q_a)=0\) for all \(d\in\R^4\).
Since \( \widetilde q_a\ne0\), the first factor is a nonzero polynomial in $d$, and hence
\(q_b=\eta q_a\). This holds for all \(q\in\ker A(p)\) since $q$ was chosen arbitrarily. Since $\widetilde q\in \ker A(p)$ and 
\( \widetilde q_a\ne0\), this implies that  \(W|_S\) is type B bad with respect to \((\Delta,a,b)\)
with ratio \(\eta\).
\end{proof}


\begin{lemma}\label{lem:one-deleted-motions}
Let \((G,p)\) be a minimal counterexample with respect to some \(S\subseteq V(G)\).
Let \(H\) be a graph with \(S\subseteq V(H)\subsetneq V(G)\). 
Suppose that \(M(G,p)|_S\subseteq M(H,p)|_S\) and
\(K(S)\cap E(H)\ne\varnothing\). Then 
\(M(H,p)\)
is neither
affine nor type B bad on \(S\).
\end{lemma}

\begin{proof}
Since \(M(G,p)|_S\subseteq M(H,p)|_S\) and \(M(G,p)|_S\ne T(S,p)\),
we have \(M(H,p)|_S\ne T(S,p)\).
Choose \(e\in K(S)\cap E(H)\). Then \(\sigma_e|_{M(H,p)}=0\).
Thus, if \(M(H,p)\) is affine on \(S\), then \(M(H,p)\) is type A bad on \(S\).

Consequently, if \(M(H,p)\) is affine or type B bad on \(S\),
\((H,p|_H)\) is a counterexample with respect to \(S\).
Since \(|V(H)|<|V(G)|\), both possibilities contradict
the minimality of \((G,p)\).
\end{proof}

Recall that in Subsection~\ref{subsec:extension-forms} we introduced
\(g_S(y,q)=y^\top\alpha_S(q)\) to study which motions of a framework $(H,p)$ extend when we add a new
vertex with neighbourhood \(S\) at a point \(y\in \R^4\). In what follows, we use the
linear form \(\ell=g_S(p_c,\cdot)\) obtained by fixing \(y=p_c\) for a
suitable vertex \(c\in S\).

\begin{lemma}\label{lem:linear-condition-on-S}
Let \((G,p)\) be a minimal counterexample with respect to some \(S\subseteq V(G)\), and let
\(H\) be obtained from \(G\) by deleting a nonempty set of vertices
outside \(S\). Then there exists a vertex \(c\in S\) such that the linear
form \(\ell:(\R^4)^S\to\R\) given by \(\ell(q)=p_c^\top\alpha_S(q)\)
 satisfies
\[
 \ell|_{M(G,p)|_S}=0
 \qquad\text{and}\qquad
 \ell|_{M(H,p)|_S}\ne0.
\]
If \(M(G,p)\) is nonaffine on \(S\), we always take
\(c=b\), where \(S=\Delta\sqcup\{a,b\}\) and \(M(G,p)\) is type B bad
with respect to \((\Delta,a,b)\).
\end{lemma}

\begin{proof}
For each \(c\in S\), the linear form \(q\mapsto p_c^\top\alpha_S(q)\)
has coefficients in \(\Q(p|_S)\) by \eqref{eq:five-defect}.
Since \(H\) is obtained by deleting vertices outside \(S\), we have
\(M(G,p)|_S\subseteq M(H,p)|_S\), and $G[S]=H[S]$.
Since $(G,p)$ is a counterexample with respect to $S$,
Lemma~\ref{lem:one-normalize}\ref{item:normalize-bad-edgesA} and~\ref{item:normalize-bad-edgesB} give
\(K(S)\cap E(H)\ne\varnothing\). Thus
Lemma~\ref{lem:one-deleted-motions} implies that \(M(H,p)\) is neither
affine nor type B bad on \(S\).

Suppose first that \(M(G,p)\) is affine on \(S\). By
Lemma~\ref{lem:allaff}, \(\alpha_S\) vanishes on \(M(G,p)|_S\) and does not vanish
on \(M(H,p)|_S\). Since the vectors \(p_c\), \(c\in S\), span \(\R^4\), we
can choose \(c\in S\) such that the map $\ell$ given by \(\ell(q)= p_c^\top\alpha_S(q)\) does not vanish on
\(M(H,p)|_S\). Then   $\ell|_{M(G,p)|_S}=0$ and $\ell|_{M(H,p)|_S}\ne0$.

It remains to consider the case when \(M(G,p)\) is not affine on \(S\). Fix a partition
\(S=\Delta\sqcup\{a,b\}\) for which \(M(G,p)\) is type B bad with respect
to \((\Delta,a,b)\). Then \(K(\Delta)\subseteq E(H)\)  by
Lemma~\ref{lem:one-normalize}\ref{item:normalize-bad-edgesB} and the fact that $G[S]=H[S]$. Set
\(\ell(q)=p_b^\top\alpha_S(q)\), and let \(\lambda\) be the linear
dependence of \(p|_S\). For every \(q\in M(H,p)|_S\) pinned on \(\Delta\),
the definition of \(\alpha_S\) and the vertex constraint at \(b\) give
\begin{equation}\label{eq:ell-pinned}
 \ell(q)=p_b^{\top} \left(\sum_{v\in S}\lambda_v q_v \right)=\lambda_a p_b^\top q_a.
\end{equation}
By Lemma~\ref{lem:rotation-on-triangle}, each  \(q\in M(H,p)|_S\) can be
pinned on \(\Delta\) by subtracting a trivial motion. In addition, subtracting a
trivial motion from $q$ will leave  \(\ell(q)\) unchanged since \(\alpha_S\)
vanishes on \(T(S,p)\). Equations~\eqref{eq:ell-pinned} and \eqref{eq:B1}
therefore give \(\ell|_{M(G,p)|_S}=0\).

Suppose, for a contradiction, that  \(\ell\) vanishes on \(M(H,p)|_S\). Then \eqref{eq:ell-pinned} and
\(\lambda_a\ne0\) would give \(p_b^\top q_a=0\) for every \(q\in M(H,p)|_S\) which is
pinned on \(\Delta\). The space \(M(H,p)|_S\) also contains a type B bad
motion with respect to \((\Delta,a,b)\), since it contains \(M(G,p)|_S\).
Lemma~\ref{lem:one-ratio}, applied to \(H\) with
\(\mathcal Y=\varnothing\), now implies that \(M(H,p)\) is type B bad
on \(S\). This contradicts  Lemma~\ref{lem:one-deleted-motions}.
\end{proof}


\subsection{Degree bounds}
\label{subsec:one-degree}

\begin{lemma}\label{lem:one-degree-outside}
Let \((G,p)\) be a minimal counterexample with respect to some \(S\subseteq V(G)\).
Then every vertex in  \(V(G)\setminus S\) has degree at least five in $G$.
\end{lemma}

\begin{proof}
Fix \(u\in V(G)\setminus S\) and let \(H=G-u\).
Let \(\ell\) be a linear form given in Lemma~\ref{lem:linear-condition-on-S}, and put
\[
 U=\{q\in M(H,p):\ell(q|_S)=0\}.
\]
Since \(\ell\) is nonzero on \(M(H,p)|_S\) and vanishes on \(M(G,p)|_S\),
\(U\) is a codimension-one subspace of \(M(H,p)\) that contains
$M(G,p)|_H$.
Restriction sends \(T(G,p)\) onto \(T(H,p)\), and by
Lemma~\ref{lem:one-normalize}\ref{item:normalize-motion},
$M(G,p)|_H$
contains a nontrivial motion of \((H,p|_H)\) (since
\(S\subseteq V(H)\)). Hence \(\dim((M(G,p)|_H)/T(H,p))=1\). By
Lemma~\ref{lem:one-vertex-deletion}\ref{item:vertex-deletion-dimension}, $$\dim(U/T(H,p))= \dim(M(H,p)/T(H,p))-1=\deg_G(u)-3.$$ Therefore \(\deg_G(u)= \dim(U/T(H,p))+3\ge 4\).

Suppose \(\deg_G(u)=4\). Then \(T(H,p)\) is a codimension-one subspace of both
\(U\) and \(M(G,p)|_H\), so the inclusion \(M(G,p)|_H\subseteq U\)
is an equality. The equations defining \(U\) have
coefficients in \(\Q(p|_H)\), so there exists a \(q\in U\setminus T(H,p)\) 
with entries in $\Q(p|_H)$.
Since \(q\in U=M(G,p)|_H\), $q$ extends to a nontrivial motion of \((G,p)\)
whose entries on \(V(H)\) lie in $\Q(p|_H)$. This contradicts
Lemma~\ref{lem:one-vertex-deletion}\ref{item:vertex-deletion-field}.
Hence \(\deg_G(u)\ge5\).
\end{proof}

\begin{lemma}\label{lem:one-degree-on-S}
Let \((G,p)\) be a minimal counterexample with respect to some \(S\subseteq V(G)\).
Then every vertex of \(S\) has degree at least four in $G$ and
\(|V(G)|>5\).
\end{lemma}

\begin{proof}
Fix \(v\in S\) and let \(H=G-v\) and \(Y=S\setminus\{v\}\).
We first show that 
\begin{equation}\label{eq:deg3}
  \deg_G(v)\ge3.  
\end{equation}

Suppose, for a contradiction, that \(\deg_G(v)\le2\).
Then we can define a motion $q\in M(G,p)$ by choosing \(q_v\) to be a nonzero vector orthogonal to \(p_v\) and to \(p_w\)
for every \(w\in N_G(v)\), and putting \(q_w=0\) for all \(w\ne v\).
 Since \((p_w)_{w\in Y}\) is a basis of \(\R^4\),
every affine motion on \(S\) that vanishes on \(Y\) must also vanish at \(v\).
This implies that \(q\) is not affine on \(S\), and hence $M(G,p)$ is not type A bad on $S$.
It follows that \(M(G,p)\) is type B bad with respect to some
\((\Delta,a,b)\) with ratio \(\eta\). If \(v\in\{a,b\}\), then \(q\)
is pinned on \(\Delta\) and exactly one of \(q_a,q_b\) is zero,
contrary to \(q_b=\eta q_a\).
Thus \(v\in\Delta\). 

Write \(\Delta=\{v_1,v_2,v_3\}\) with \(v=v_1\).
Subtract a trivial motion from \(q\) to obtain a motion \(q'\) pinned
on \(\Delta\). Since \(q|_S\notin T(S,p)\), we have \(q'_b=\eta q'_a\ne0\).
For \(i=2,3\), subtracting a trivial motion preserves the value of
\(\sigma_{av_i}\), so
\[
 p_{v_i}^\top q'_a=\sigma_{av_i}(q')=\sigma_{av_i}(q)=0.
\]
By \eqref{eq:B1}, \(q'_a\) is also orthogonal to \(p_a\) and \(p_b\).
Since \(p_{v_2},p_{v_3},p_a,p_b\) form a basis of \(\R^4\), we obtain
\(q'_a=0\), a contradiction.
This completes the proof of (\ref{eq:deg3}).
\smallskip

To see that \(\deg_G(v)\geq 4\), we assume, for a contradiction, that \(\deg_G(v)=3\). 
By
Lemma~\ref{lem:one-vertex-deletion}\ref{item:vertex-deletion-dimension},
\(\dim(M(H,p)/T(H,p))=1\). 
Since \(\deg_G(v)=3\), each motion in $M(H,p)$ has a unique extension to a motion in $M(G,p)$ (determined by 
the vertex constraint and the three  edge constraints at \(v\)).

Suppose first that \(M(G,p)\) is type A bad on \(S\). Since the vertex
and edge constraints of \(H\) have coefficients in \(\Q(p|_H)\), we can choose a motion
\(q\in M(H,p)\setminus T(H,p)\) with entries in \(\Q(p|_H)\). Let \(q^+\) be the
extension of \(q\) to a motion of \((G,p)\). Since \(M(G,p)\) is type A bad on \(S\), \(q^+\) is affine on \(S\) and hence
\(q^+_v=Q_YP_Y^{-1}p_v\). The vertex constraint at \(v\) now gives
\[
 0=p_v^\top q^+_v=p_v^\top Q_YP_Y^{-1}p_v=\phi_Y(p_v,q).
\]
Since \(\phi_Y(x,q)\) has coefficients in \(\Q(p|_H)\) and \(p_v\) is generic
over \(\Q(p|_H)\), we have \(\phi_Y(x,q)\equiv 0\). By \eqref{eq:phi-zero},
\(Q_YP_Y^{-1}\) is skew-symmetric. This implies that \(q^+|_S\in T(S,p)\), contradicting
Lemma~\ref{lem:one-normalize}\ref{item:normalize-motion}.

Hence \(M(G,p)\) is type B bad with respect to
\((\Delta,a,b)\) with ratio \(\eta\), where \(\Delta=\{v_1,v_2,v_3\}\).
By Lemma~\ref{lem:one-normalize}\ref{item:normalize-bad-edgesB},
\(K(\Delta)\cup \{ab\}\subseteq E(G)\). Choose a motion \(q'\in M(G,p)\) pinned on \(\Delta\)
with \(q'_b=\eta q'_a\ne0\). Since the unique extension of a trivial
motion of \((H,p|_H)\) is trivial, 
$q'$ is nontrivial on $(H,p|_H)$. Since \((H,p|_H)\) has
one degree of freedom, this gives
\begin{equation}\label{eq:59}
 M(H,p)=T(H,p)\oplus\langle q'|_H\rangle.
\end{equation}

Suppose first that \(v\in\{a,b\}\), and let \(w\) be the other vertex
of \(\{a,b\}\). Since \(\Delta\subseteq V(H)\), we can choose a
nontrivial motion \(q\) of \((H,p|_H)\) pinned on \(\Delta\) with entries in
\(\Q(p|_H)\). This follows since the system of equations that defines the motions of \((H,p|_H)\) that are pinned on
\(\Delta\) has coefficients in \(\Q(p|_H)\), and has at least one nontrivial
solution given by \(q'|_H\). Let \(q^+\) be the extension of \(q\) to a motion of \(G\). Since \(q^+\)
is nontrivial and pinned on \(\Delta\),
Lemma~\ref{lem:one-normalize}\ref{item:normalize-motion} and the type B
badness of $(G,p)$ imply that 
\(q_w\ne {\bf 0}\ne q^+_v\) and \(q^+_v\) is a scalar multiple of \(q_w\).
The vertex constraint at \(v\) now gives \(p_v^\top q_w=0\),
contradicting  the genericity of \(p_v\) over \(\Q(p|_H)\). Hence $v\in \Delta$.

We may assume that
\(\Delta=\{v_1,v_2,v_3\}\)  and
\(v=v_1\). Since \(K(\Delta)\subseteq E(G)\) and \(\deg_G(v_1)=3\),
we have \(N_G(v_1)=\{v_2,v_3,w\}\) for some vertex \(w\).
We next show that 
\begin{equation}\label{eq:wpinned}
 q'_w=0.   
\end{equation}

Since \(q'_{v_1}=0\), the edge constraint for \(v_1w\) gives
\(p_{v_1}^\top q'_w=0\). We will use this to deduce that \(q'_w=0\)  by first showing that we can scale \(q'\) so that all
entries of \(q'|_H\) lie in \(\Q(p|_H)\), and then applying
the genericity of
\(p_{v_1}\) over \(\Q(p|_H)\).

Let
\[
 U=\{q\in M(H,p):q_{v_2}=q_{v_3}=0 \mbox{ and }\ p_b^\top q_a=0\}.
\]
Then \(q'|_H\in U\) and (\ref{eq:59}) gives
$M(H,p)=T(H,p)+U$.
To see that \(U\cap T(H,p)=\{0\}\), choose  \(q\in U\cap T(H,p)\). Since $q\in T(H,p)$ we have 
 \(q_u=\Omega p_u\) for each \(u\in V(H)\),
for some skew-symmetric matrix $\Omega$.
The defining equations of \(U\) now give
\[
 \Omega p_{v_2}=\Omega p_{v_3}=0
 \qquad\text{and}\qquad p_b^\top\Omega p_a=0.
\]
Since \(p\) is generic, no nonzero skew-symmetric matrix \(\Omega\)
satisfies these equations. (It suffices to observe that the same
holds when \(p_{v_2}=e_1\), \(p_{v_3}=e_2\), \(p_a=e_3\) and \(p_b=e_4\),
where \(e_1,\ldots,e_4\) are the standard basis vectors of \(\R^4\).)
Thus, $\Omega$ is the zero matrix, $q=0$ and \(U\cap T(H,p)=\{0\}\).
Since 
\(\dim(M(H,p)/T(H,p))=1\) and
\(q'|_H\in U\setminus\{0\}\), this gives \(U=\langle q'|_H\rangle\).
The fact that the equations defining \(U\) have coefficients in \(\Q(p|_H)\)
now allows us to assume that all entries of \(q'\) belong to \(\Q(p|_H)\). 
As noted above, the equation  \(p_{v_1}^\top q'_w=0\) and the genericity of
\(p_{v_1}\) over \(\Q(p|_H)\) now give \(q'_w=0\). This completes the proof of
(\ref{eq:wpinned}).
\smallskip

Since \(q'_a,q'_b\ne0\), we have \(w\notin S\).
Let \(\Delta'=\{v_2,v_3,w\}\). Then \(q'\) is pinned on
\(\Delta'\) by (\ref{eq:wpinned}).
Since we also have \(q'_b=\eta q'_a\ne0\)
from the definition of $q'$, 
(\ref{eq:59}) implies that \(M(H,p)\) is type B bad with respect to
\((\Delta',a,b)\) with ratio \(\eta\). 
Thus \((H,p|_H)\) is a counterexample
with respect to \(\Delta'\sqcup\{a,b\}\). Since $H$ has  fewer vertices than \(G\),
this contradicts the  minimality of $(G,p)$ and completes the proof that $\deg_G(v)\geq 4$.

To see that $|V(G)|>5$, we assume, for a contradiction, that $|V(G)|=5$. Then $V(G)=S$ and the fact that each vertex of $S$ has degree at least four  gives $G\cong K_5$. This contradicts  
Lemma~\ref{lem:one-normalize}\ref{item:normalize-edges}.
\end{proof}

\subsection{Three configurations from the degree count}
\label{sec:count}

For a minimal counterexample \((G,p)\) with specified set \(S\),
let \(Z(G,S)\) be the set of vertices \(u\in V(G)\setminus S\) of degree five in $G$,
excluding the vertices $u$ with \(N_G(u)=S\) when \(M(G,p)\) is affine on \(S\).
Our next result uses a degree-counting argument to give three alternatives for the vertices in \(Z(G,S)\). We will complete the proof of Theorem \ref{thm:local} in the following three sections by showing that none of these alternatives can occur.

\begin{proposition}\label{prop:count}
Let \((G,p)\) be a minimal counterexample with specified set \(S\).
Then at least one of the following alternatives holds for \(Z(G,S)\).
\begin{enumerate}[label=\textup{Case~\arabic*.},ref=\arabic*]
\item\label{case:adjacent-five} Two vertices of \(Z(G,S)\) are adjacent in \(G\).
\item\label{case:two-sixes} Some vertex of \(Z(G,S)\) has at least two
      neighbours of degree six in \(V(G)\setminus S\).
\item\label{case:common-seven} Some vertex of degree seven in
      \(V(G)\setminus S\) has at least five neighbours in \(Z(G,S)\).
\end{enumerate}
\end{proposition}

\begin{proof}
Suppose, for a contradiction, that none of Cases 1, 2 and 3 occur. Let \(Z=Z(G,S)\),
\(d_v=\deg_G(v)\), $D_S=\sum_{v\in S}d_v$ and \(s=|E(G)\cap K(S)|\). Let \(V_i\) and \(V_{\ge i}\)
be the sets of vertices in \(V(G)\setminus S\) which have, respectively, degree \(i\) and degree at
least \(i\) in $G$.

By Lemma~\ref{lem:one-normalize}\ref{item:normalize-edges},
\(\sum_{v\in V(G)}(d_v-6)=2|E(G)|-6|V(G)|=-14\).
Since the vertices in \(S\) contribute \(D_S(G)-30\) to this sum and
all vertices outside \(S\) have degree at least five by
Lemma~\ref{lem:one-degree-outside}, we obtain
\begin{equation}\label{eq:count-degree-sum}
 D_S(G)-16=|V_5|-\sum_{v\in V_{\ge7}}(d_v-6).
\end{equation}

Let $e(V_5,S\cup V_{\ge7})$ be the number of  edges of $G$ between \(V_5\) and \(S\cup V_{\ge7}\). 
Since Cases~\ref{case:adjacent-five} and~\ref{case:two-sixes} do not occur,
each vertex of \(Z\) has no neighbour in \(V_5\) and at most one in
\(V_6\). In addition, each vertex of \(V_5\setminus Z\) has neighbourhood \(S\). This implies that every vertex in \(V_5\) has at least four neighbours in
\(S\cup V_{\ge7}\) and hence 
$$e(V_5,S\cup V_{\ge7})\geq 4|V_5|.$$ 
For each $u\in V_7$, every neighbour of $u$ which belongs to \(V_5\)
must belong to \(Z\), and hence $u$ has at most four such neighbours by the absence
of Case~\ref{case:common-seven}. In addition, a vertex \(v\in V_{\ge8}\) has at
most \(d_v\le 4(d_v-6)\) neighbours in \(V_5\), and 
there are precisely \(D_S(G)-2s\) edges from \(S\) to \(V(G)\setminus S\).
This gives 
$$e(S\cup V_{\ge7},V_5)\leq D_S(G)-2s+4\sum_{v\in V_{\ge7}}(d_v-6).$$
We may combine the previous two displayed inequalities to obtain
\[
 4|V_5|\le D_S(G)-2s+4\sum_{v\in V_{\ge7}}(d_v-6),
\]
and then apply
\eqref{eq:count-degree-sum} to obtain
\begin{equation}\label{eq:count-degree-bound}
 3D_S(G)+2s\le64.
\end{equation}

Lemma~\ref{lem:one-degree-on-S} gives \(D_S(G)\ge20\), so \(s\le2\).
Since type B badness on \(S\) would imply that \(s\ge4\) by Lemma~\ref{lem:one-normalize}\ref{item:normalize-bad-edgesB},  \(M(G,p)\) is type A
bad on \(S\) and Lemma~\ref{lem:one-normalize}\ref{item:normalize-bad-edgesA} gives \(s\ge1\). Now
\eqref{eq:count-degree-bound} forces \(D_S(G)=20\), so every vertex
of \(S\) has degree four in \(G\).

Consider the subgraph \(G[S]\) of $G$ induced by $S$.
Since \(1\le s\le2\) and \(|S|=5\), we can choose an edge \(uv\)
and an isolated vertex \(w\) in \(G[S]\). Let \(H=G-u\) and
\(Y=S\setminus\{u\}\). 
Since $|Y|=4$ and $p$ is generic, 
\begin{equation}\label{eq:prop5101}
 p_u=\sum_{y\in Y}t_y^\ast p_y
\end{equation}
for some $t_y^\ast\in \R \ (y\in Y)$.
This equation can be equivalently written as $p_u=P_Y t^{\ast}$,
where $t^{\ast}=(t_y^{\ast})_{y\in Y}\in \mathbb{R}^Y$.
Since \(P_Y\) is invertible over \(\Q(p|_H)\) and \(p_u\) is generic over \(\Q(p|_H)\),
the entries of \(t^\ast=P_Y^{-1}p_u\) are algebraically independent over \(\Q(p|_H)\).

Since $w$ is isolated in $G[S]$, Lemma~\ref{lem:one-normalize}\ref{item:normalize-closure} implies that $vw\notin \cl(E(G))$,
and hence we can choose $q^\ast\in M(G,p)$ such that $\sigma_{vw}(q^\ast)\neq 0$.
Since \(M(G,p)\) is type A bad on \(S\), \(q^\ast\) is affine on \(S\).
Thus \eqref{eq:prop5101} gives
\begin{equation}\label{eq:prop5102}
  q_u^\ast=\sum_{y\in Y}t_y^\ast q_y^\ast.
\end{equation}

Substituting (\ref{eq:prop5101}) and (\ref{eq:prop5102}) into 
the edge constraint for the edge \(uv\) of $G$ and
the vertex constraint at \(u\), and using the fact that \(p_y^\top q_y^\ast=0\) for each \(y\in Y\),
we obtain
\begin{equation}\label{eq:count-two-constraints}
\begin{aligned}
 0&=\sigma_{uv}(q^\ast)=p_v^\top q_u^\ast+p_u^\top q_v^\ast
   =\sum_{y\in Y\setminus\{v\}}t_y^\ast\,\sigma_{vy}(q^\ast),\\
 0&=p_u^\top q_u^\ast
   =\sum_{\{a,b\}\in K(Y)}t_a^\ast t_b^\ast\,\sigma_{ab}(q^\ast).
\end{aligned}
\end{equation}

For each \(t=(t_y)_{y\in Y}\in\R^Y\), define two linear forms in \(M(H,p)^*\) by
\[
 A(t)=\sum_{y\in Y\setminus\{v\}}t_y\,\sigma_{vy}|_{M(H,p)},\qquad
 B(t)=\sum_{\{a,b\}\in K(Y)}t_at_b\,\sigma_{ab}|_{M(H,p)}.
\]
By \eqref{eq:count-two-constraints}, both \(A(t^\ast)\) and \(B(t^\ast)\)
vanish at \(q^\ast|_H\). They also vanish on \(T(H,p)\) since every edge
form vanishes on trivial motions.
Since \(\sigma_{vw}(q^\ast)\ne0\), we have \(q^\ast|_H\notin T(H,p)\).
Since \(\deg_G(u)=4\), Lemma~\ref{lem:one-vertex-deletion}\ref{item:vertex-deletion-dimension}
gives \(\dim(M(H,p)/T(H,p))=2\). Thus \(T(H,p)+\langle q^\ast|_H\rangle\)
is a codimension-one subspace of \(M(H,p)\). This implies that \(A(t^\ast)\) and
\(B(t^\ast)\) are linearly dependent in $M(H,p)^*$.

Since \(M(H,p)\) and the linear forms \(\sigma_e\) for \(e\in K(Y)\) are
defined over \(\Q(p|_H)\), the linear dependence of \(A(t)\) and \(B(t)\) is
expressed by polynomial equations in \(t\) with coefficients in \(\Q(p|_H)\).
The genericity of \(t^\ast\) over \(\Q(p|_H)\) now gives
\begin{equation}\label{eq:count02}
 \text{\(A(t)\) and \(B(t)\) are linearly dependent in \(M(H,p)^*\) for every \(t\in\R^Y\).}
\end{equation}

The coefficient of \(t_w\) in \(A(t)\) is \(\sigma_{vw}|_{M(H,p)}\ne0\).
Thus \(A(t^\ast)\ne0\) by the genericity of \(t^\ast\) over \(\Q(p|_H)\).
Since \(A(t^\ast)\) vanishes at \(q^\ast|_H\) and \(\sigma_{vw}(q^\ast)\ne0\),
\(A(t^\ast)\) and \(\sigma_{vw}|_{M(H,p)}\) are linearly independent.
Hence, by the definition of \(A(t^\ast)\), there is a vertex
\(z\in Y\setminus\{v,w\}\) such that \(\sigma_{vw}|_{M(H,p)}\) and
\(\sigma_{vz}|_{M(H,p)}\) are linearly independent.

Choose $t\in \R^Y$ such that \(t_w=1\), \(t_z=\pm1\), and \(t_y=0\) for \(y\in Y\setminus\{w,z\}\).
For this choice of $t$, we have
\begin{align}
 B(t)&=\pm\sigma_{wz}|_{M(H,p)},\label{eq:count03}\\
 A(t)&=\sigma_{vw}|_{M(H,p)}\pm\sigma_{vz}|_{M(H,p)}.\label{eq:count04}
\end{align}
Since \(wz\notin\cl(E(G))\), we have \(\sigma_{wz}|_{M(H,p)}\ne0\).
By \eqref{eq:count03}, the linear dependence in \eqref{eq:count02} implies that the forms
\(\sigma_{vw}|_{M(H,p)}\pm\sigma_{vz}|_{M(H,p)}\) are multiples of \(\sigma_{wz}|_{M(H,p)}\).
Hence \(\sigma_{vw}|_{M(H,p)}\) and \(\sigma_{vz}|_{M(H,p)}\) are both multiples of
\(\sigma_{wz}|_{M(H,p)}\). This contradicts the choice of \(z\).
\end{proof}

\section{Common tools and Case 1}\label{sec:representative}

By Proposition~\ref{prop:count}, every minimal counterexample falls into
at least one of three cases. In the remaining three sections, we rule out
these cases in turn, completing the proof of the main theorem.

In Subsection~\ref{subsec:degree-five-tools}, we develop the tools needed
in all three cases. We then use these tools to rule out
Case~\ref{case:adjacent-five} in Subsection~\ref{subsec:exclude-case-one}.

\subsection{The motion space after deleting a degree-five vertex}
\label{subsec:degree-five-tools}

We consider a minimal counterexample \((G,p)\) with respect to \(S\)
and a vertex \(u\in V(G)\setminus S\) of degree five. Let \(H=G-u\).
Our aim in this subsection is to study the subspace
\[
 U=\{q\in M(H,p):\ell(q|_S)=0\},
\]
where \(\ell\) is a linear form as in Lemma~\ref{lem:linear-condition-on-S}.
We have already used this construction in the proof of Lemma~\ref{lem:one-degree-outside}
and shall now establish further properties.

\begin{lemma}\label{lem:one-f-affine}
Let \((G,p)\) be a minimal counterexample with respect to \(S\).
Let \(u\in V(G)\setminus S\) have degree five, and let \(H=G-u\).
Let \(\ell\) be a linear form as in Lemma~\ref{lem:linear-condition-on-S},
and let 
\[
 U=\{q\in M(H,p):\ell(q|_S)=0\}.
\]
The following hold.
\begin{enumerate}[label=\textup{(\roman*)},ref=\textup{(\roman*)}]
\item\label{item:degree-five-inclusions}
Each inclusion in
\[
 T(H,p)\subsetneq M(G,p)|_H\subsetneq U\subsetneq M(H,p)
\]
has codimension one. 
\item\label{item:degree-five-linear-forms}
Every linear form on \((\R^4)^{V(H)}\) with coefficients in \(\Q(p|_H)\)
that vanishes on \(M(G,p)|_H\) also vanishes on \(U\).
\item\label{item:degree-five-affineness}
If \(M(G,p)\) is affine on \(S\), 
then \(U=\{q\in M(H,p): \text{$q$ is affine on $S$}\}\).
\item\label{item:degree-five-edge-forms}
For every \(e\in K(V(H))\), if \(\sigma_e\) vanishes on \(U\), then
\(\sigma_e\) vanishes on \(M(H,p)\).
\end{enumerate}
\end{lemma}

\begin{proof}
For~\ref{item:degree-five-inclusions},
Lemma~\ref{lem:linear-condition-on-S}
gives \(M(G,p)|_H\subseteq U\) and shows that \(U\) is a codimension-one
subspace of \(M(H,p)\). 
Also, $T(G,p)|_H=T(H,p)$.
Since \(S\subseteq V(H)\),
Lemma~\ref{lem:one-normalize}\ref{item:normalize-motion} gives
\(\dim((M(G,p)|_H)/T(H,p))=1\). By
Lemma~\ref{lem:one-vertex-deletion}\ref{item:vertex-deletion-dimension},
\(\dim(M(H,p)/T(H,p))=3\). These dimensions give the strict inclusions in
\ref{item:degree-five-inclusions} and their codimensions.

For~\ref{item:degree-five-linear-forms}, suppose a linear form \(f\) with
coefficients in \(\Q(p|_H)\) vanishes on \(M(G,p)|_H\) and is nonzero on \(U\).
Then, 
\[
M(G,p)|_H\subseteq \ker(f|_U):=\{q\in U: f(q)=0\}\subsetneq U,
\]
where the first inclusion follows since $f$ vanishes on \(M(G,p)|_H\) 
and the second inclusion is strict since $f$ is nonzero on $U$.
By comparing the dimensions of $M(G,p)|_H$ and $U$, 
we obtain  \(\ker(f|_U)=M(G,p)|_H\).
The kernel has a nontrivial $q$ with entries in \(\Q(p|_H)\) because its defining
equations (including those of $U$) have coefficients in \(\Q(p|_H)\). 
Then, $q\in M(G,p)|_H\setminus T(H,p)$, and the existence of such a $q$ contradicts
Lemma~\ref{lem:one-vertex-deletion}\ref{item:vertex-deletion-field}.

For~\ref{item:degree-five-affineness}, suppose \(M(G,p)\) is affine on \(S\).
By Lemma~\ref{lem:allaff}, \(\alpha_S\) vanishes on
\(M(G,p)|_H\). Each coordinate of this map is a linear form with
coefficients in \(\Q(p|_H)\), so \(\alpha_S\) also vanishes on  \(U\)
by~\ref{item:degree-five-linear-forms}. Thus \(U\) is affine on \(S\).
Conversely, every motion \(q\) of \(H\) affine on \(S\) satisfies
\(\alpha_S(q|_S)=0\) and hence \(\ell(q|_S)=0\) by the definition of $\ell$ in Lemma~\ref{lem:linear-condition-on-S}.

For~\ref{item:degree-five-edge-forms}, suppose that \(\sigma_e\) vanishes
on \(U\) but is nonzero on \(M(H,p)\) for some \(e\in K(V(H))\).
By~\ref{item:degree-five-inclusions}, \(U\) is a codimension-one subspace of
\(M(H,p)\), so \(M(H+e,p)=U\). Since \(M(G,p)|_H\subseteq U\), we have
\(M(G,p)|_S\subseteq M(H+e,p)|_S\). The graph \(H+e\) has fewer vertices than
\(G\) and retains an edge on \(S\) by
Lemma~\ref{lem:one-normalize}\ref{item:normalize-bad-edgesA} and~\ref{item:normalize-bad-edgesB}.

If \(M(G,p)\) is affine on \(S\), then \(M(H+e,p)=U\) is affine on \(S\)
by~\ref{item:degree-five-affineness}, contrary to Lemma~\ref{lem:one-deleted-motions}.

Suppose now that \(M(G,p)\) is nonaffine on \(S\). Let \(S=\Delta\sqcup\{a,b\}\)
be the partition used to define \(\ell\) in Lemma~\ref{lem:linear-condition-on-S}.
By Lemma~\ref{lem:one-normalize}\ref{item:normalize-bad-edgesB},
\(K(\Delta)\subseteq E(H)\). Since \(M(H+e,p)=U\), \eqref{eq:ell-pinned}
gives \(p_b^\top q_a=0\) for every \(q\in M(H+e,p)|_S\) pinned on \(\Delta\).
Also, \(M(H+e,p)|_S\) contains a type B bad tuple with respect to
\((\Delta,a,b)\) since it contains \(M(G,p)|_S\). By Lemma~\ref{lem:one-ratio}
with \(\mathcal Y=\varnothing\), \(M(H+e,p)\) is type B bad on \(S\),
again contradicting Lemma~\ref{lem:one-deleted-motions}.
\end{proof}

\begin{lemma}\label{lem:one-type-b-affine}
Let \((G,p), S, u, H, \ell\), and \(U\) be as in Lemma~\ref{lem:one-f-affine}.
Let \(X\subseteq V(H)\) be a set of five vertices such that
\[
 \dim((U|_X)/T(X,p))=2.
\]
Then, \(U|_X\) cannot be both nonaffine and type B bad on \(X\).
\end{lemma}

\begin{proof}
Suppose, for a contradiction, that 
\(U|_X\) is nonaffine on \(X\) and type B bad on \(X\).
Let  \(X=\Delta'\sqcup\{a',b'\}\) be the corresponding partition  with ratio \(\rho\).
By the definition of type B badness, \(\sigma_e\) vanishes on \(U\) for every
\(e\in K(\Delta')\), and every \(q\in U\) pinned on \(\Delta'\) satisfies
\(q_{b'}=\rho q_{a'}\). Since \(\rho\ne0\), the vertex constraints give
\(\sigma_{a'b'}(q)=0\) for every \(q\in U\) pinned on \(\Delta'\). Each motion
in \(U\) can be pinned on \(\Delta'\) by subtracting a trivial motion, so
\(\sigma_{a'b'}\) also vanishes on \(U\).
Lemma~\ref{lem:one-f-affine}\ref{item:degree-five-edge-forms} then shows
that \(\Delta'\) is a triangle in
\(\cl(E(H))\) and that 
\begin{equation}\label{eq:5111}
      \text{\(\sigma_{a'b'}\) vanishes on \(M(H,p)\).}
\end{equation}

By Lemma~\ref{lem:one-f-affine}\ref{item:degree-five-inclusions},
\(U\) has codimension one in \(M(H,p)\) and \(\dim(U/T(H,p))=2\).
By Lemma~\ref{lem:rotation-on-triangle}, every motion of \(H\) can be
pinned on \(\Delta'\) by subtracting a unique trivial motion. Since
\(T(H,p)\subseteq U\), the spaces of motions in \(M(H,p)\) and \(U\) pinned
on \(\Delta'\) have dimensions \(\dim(M(H,p)/T(H,p))=3\) and
\(\dim(U/T(H,p))=2\), respectively. Define the linear map
\[
 h:\{q\in M(H,p):q|_{\Delta'}=0\}\to\R^4,\qquad
 h(q)=q_{b'}-\rho q_{a'}.
\]
Since \(h\) vanishes on the motions in \(U\) pinned on \(\Delta'\),
\(\dim\ker h\geq 2\) and hence \(\dim\operatorname{image} h\leq 1\).
If $h=0$, then $q_{b'}=\rho q_{a'}$ for every $q\in M(H,p)$ pinned on $\Delta'$,
and $M(H,p)$ would be type B bad, contradicting the minimality of $G$.
Hence, we have
\begin{equation}\label{eq:5112}
\dim {\rm image} h = 1.
\end{equation}

\begin{claim}\label{claim:511}
There exists \(c\in\Delta'\) such that
\(p_c\notin(\operatorname{image} h)^\perp\).
\end{claim}
\begin{claimproof}{claim:511}
Suppose that \(p_c\in(\operatorname{image} h)^\perp\) for every
\(c\in\Delta'\). By \eqref{eq:5112}, \((\operatorname{image} h)^\perp\)
has dimension three. Since the three vectors \(p_c\), \(c\in\Delta'\),
are linearly independent by genericity, we have
\[
 (\operatorname{image} h)^\perp=\langle p_c:c\in\Delta'\rangle.
\]
For every \(q\in M(H,p)\) pinned on \(\Delta'\), the vertex constraints
at \(a',b'\) and \eqref{eq:5111} give
\begin{equation}\label{eq:511-orthogonality}
 (p_{b'}-\rho p_{a'})^\top h(q)
 =(p_{b'}-\rho p_{a'})^\top(q_{b'}-\rho q_{a'})
 =-\rho\,\sigma_{a'b'}(q)=0.
\end{equation}
Thus \(p_{b'}-\rho p_{a'}\in\langle p_c:c\in\Delta'\rangle\).
Let \(\lambda\) be the linear dependence of \(p|_X\). Since every
linear relation among the five position vectors is a scalar multiple
of \(\lambda\), comparing the coefficients of \(p_{a'}\) and \(p_{b'}\)
gives \(\rho=-\lambda_{a'}/\lambda_{b'}\). By \eqref{eq:B2},
\(U|_X\) is affine on \(X\), contrary to our assumption.
\end{claimproof}

Choose \(c\in\Delta'\) as in Claim~\ref{claim:511}.
We show that 
\begin{equation}\label{eq:5113}
 \text{$M(H+ca'+cb',p)$ is type B bad on $X$ with respect to $(\Delta',a',b')$.}
\end{equation}
Let \(q\in M(H+ca'+cb',p)\) be pinned on \(\Delta'\). Since \(q_c=0\),
\[
 0=\sigma_{cb'}(q)-\rho\,\sigma_{ca'}(q)
  =p_c^\top q_{b'}-\rho\,p_c^\top q_{a'}
  =p_c^\top h(q).
\]
By \eqref{eq:5112}, \(\operatorname{image} h\) is one-dimensional.
Since \(p_c\notin(\operatorname{image} h)^\perp\), the only vector
in \(\operatorname{image} h\) orthogonal to \(p_c\) is the zero vector.
Hence \(h(q)=0\), so \(q_{b'}=\rho q_{a'}\) for all \(q\in M(H+ca'+cb',p)\) pinned on \(\Delta'\).

To confirm (\ref{eq:5113}), we also need to show 
$M(H+ca'+cb',p)|_X$ is nontrivial.
We know $U|_X$ is type B bad by assumption.
Hence, for any $q\in U$ pinned on $\Delta'$, 
we have $q_c=0$ and $q_{b'}=\rho q_{a'}$.
Therefore,  $\sigma_{ca'}(q)=0$ implies  
$\sigma_{cb'}(q)=0$ for any $q\in U$.
(In other words, the edge constraints for $ca'$ and $cb'$ are redundant over $U$.)
Since $\dim((U|_X)/T(X,p))=2$ by assumption,
there must be $q\in U$ such that 
$q|_X$ is nontrivial and satisfies $\sigma_{ca'}(q)=\sigma_{cb'}(q)=0$.
Thus,  $M(H+ca'+cb',p)|_X$ is nontrivial,
and (\ref{eq:5113}) follows.

(\ref{eq:5113}) implies that $H+ca'+cb'$ is a counterexample,
contradicting the minimality of $G$.
This completes the proof.
\end{proof}

\begin{lemma}\label{prop:one-deletion}
Let \((G,p)\) be a minimal counterexample with respect to \(S\).
Let \(u\in V(G)\setminus S\) have degree five, and let \(H=G-u\).
If \(M(G,p)\) is affine on \(S\), assume that \(N_G(u)\ne S\).
Let \(\ell\) be a linear form as in Lemma~\ref{lem:linear-condition-on-S},
and let
\[
 U=\{q\in M(H,p):\ell(q|_S)=0\}.
\]
Then
\[
 \begin{aligned}
 U&=\{q\in M(H,p):\text{$q$ is affine on $N_G(u)$}\}\\
  &=\{q\in M(H,p):q|_S\in M(G,p)|_S\}.
 \end{aligned}
\]
\end{lemma}

\begin{proof}
Let \(B=N_G(u)\).
Since the equations defining \(M(H,p)\) and \(U\) have coefficients in \(\Q(p|_H)\),
both spaces have bases with entries in \(\Q(p|_H)\).

The idea of the first part of the proof is to apply Lemma 4.2 to $U|_B$
and show Case (i) of Lemma 4.2 occurs.
For this, we need to check that $U|_B$ satisfies the hypotheses of Lemma 4.2.

By Lemma~\ref{lem:one-vertex-deletion}\ref{item:vertex-deletion-neighbourhood},
a motion of \(H\) that is trivial on \(B\) is trivial on \(H\). 
Hence, by 
Lemma~\ref{lem:one-f-affine}\ref{item:degree-five-inclusions},
\[
 \dim((U|_B)/T(B,p))=\dim(U/T(H,p))=2.
\]

Recall that Lemma~\ref{lem:extend-vertex} characterizes the motions of \(H\)
that extend to \(G\). In particular, for every four-element subset
\(Y\subseteq B\), 
$\phi_Y(p_u,q)=0$ and $g_B(p_u,q)=0$ hold 
for $q\in M(H,p)$ if and only if $q\in M(G,p)|_H$. 
Hence, since $\dim(M(H,p)/(M(G,p)|_H))=2$ and $\dim(U/(M(G,p)|_H))=1$ by Lemma~\ref{lem:one-f-affine}\ref{item:degree-five-inclusions},
this implies that
the two linear forms $\phi_Y(p_u,\cdot)$ and $g_B(p_u,\cdot)$ 
are linearly independent in \((M(H,p))^*\), whereas they are
linearly dependent in \(U^*\).
Since both conditions depend only on \(q|_B\), 
the linear forms \(\phi_Y(p_u,\cdot)\) and \(g_B(p_u,\cdot)\) are linearly independent in \((M(H,p)|_B)^*\) 
and linearly dependent in \((U|_B)^*\).

Now, observe that linear dependence of the two forms 
$\phi_Y(y,\cdot)$ and $g_B(y,\cdot)$ in \((U|_B)^*\)
is given by polynomial equations in \(y\) with coefficients in \(\Q(p|_H)\).
Since $\phi_Y(y,\cdot)$ and $g_B(y,\cdot)$ are linearly dependent for a generic $y=p_u$, 
they are linearly dependent for all $y\in \mathbb{R}^4$.
We may therefore apply Lemma~\ref{lem:five} to \(U|_B\),
and one of the three cases occurs.

Suppose that Case~\ref{item:rank-one-four-trivial} holds. Then there is
a four-element subset \(X\subseteq B\) such that \(q|_X\in T(X,p)\) for
every \(q\in U\). For each \(e\in K(X)\), \(\sigma_e\) vanishes on \(U\)
and hence on \(M(H,p)\) by
Lemma~\ref{lem:one-f-affine}\ref{item:degree-five-edge-forms}.
Thus \(K(X)\subseteq\cl(E(H))\). Fix \(v\in X\). Since \(X\subseteq N_G(u)\),
every edge of the \(K_5\) on \(X\cup\{u\}\) other than \(uv\) belongs to
\(\cl(E(G)\setminus\{uv\})\). By Lemma~\ref{lem:kfive-circuit},
\(K(X\cup\{u\})\) is a circuit, so \(uv\in\cl(E(G)\setminus\{uv\})\).
Hence \(G\) is dependent, contrary to
Lemma~\ref{lem:one-normalize}\ref{item:normalize-edges}.

Suppose that Case~\ref{item:rank-one-type-b} holds. 
Then, Lemma~\ref{lem:one-type-b-affine} with \(X=B\) implies 
Case~\ref{item:rank-one-affine}.
Thus Case~\ref{item:rank-one-affine} always holds 
and \(U|_B\) is affine. 

We now have $U\subseteq \{q\in M(H,p):\text{$q$ is affine on $B$}\}$.
Since $U$ is a codimension-one subspace of $M(H,p)$, 
if the inclusion were strict, then $q$ would be affine on $B$ for all $q\in M(H,p)$.
This, however, would imply 
\(g_B(p_u,q)=p_u^{\top} \alpha_B(q)=0\) for all $q\in M(H,p)$,
contradicting  the fact that $g_B(p_u,\cdot)$ is nonzero in $(M(H,p))^*$.
We conclude $U=\{q\in M(H,p):\text{$q$ is affine on $B$}\}$.

To prove the second equality, we establish the following claim.
\begin{claim}\label{claim:one-restricted-line}
We have \(U|_S=M(G,p)|_S\).
\end{claim}
\begin{claimproof}{claim:one-restricted-line}
By Lemma~\ref{lem:one-normalize}\ref{item:normalize-motion} and 
Lemma~\ref{lem:one-f-affine}\ref{item:degree-five-inclusions}, 
\[
1=\dim((M(G,p)|_S)/T(S,p))\leq \dim((U|_S)/T(S,p))\le\dim(U/T(H,p))=2
\]
and  $M(G,p)|_S\subseteq U|_S$.
It therefore suffices to rule out the case \(\dim((U|_S)/T(S,p))=2\).
Suppose, for a contradiction, that this dimension is two.

Suppose first that \(M(G,p)|_S\) is nonaffine.
Let \(S=\Delta\sqcup\{a,b\}\) be the partition used to define \(\ell\)
in Lemma~\ref{lem:linear-condition-on-S}. By
Lemma~\ref{lem:one-normalize}\ref{item:normalize-bad-edgesB},
\(K(\Delta)\subseteq E(H)\).
Since \(\ell\) vanishes on \(U|_S\), \eqref{eq:ell-pinned} gives
\(p_b^\top q_a=0\) for every \(q\in U|_S\) pinned on \(\Delta\).
Moreover, since \(M(G,p)|_S\subseteq U|_S\), the space \(U|_S\)
is nonaffine on \(S\) and contains a type B bad tuple with respect to
\((\Delta,a,b)\). Thus Lemma~\ref{lem:one-ratio}, applied to \(H\) with
\(\mathcal Y=\{B\}\), implies that \(U|_S\) is type B bad with
respect to \((\Delta,a,b)\), contradicting Lemma~\ref{lem:one-type-b-affine}
with \(X=S\).

Now suppose that \(M(G,p)|_S\) is affine. Let \(G'\) be obtained from \(H\) by
adding \(u\) with neighbourhood \(S\), and place \(u\) at \(p_u\).
We prove that
\begin{equation}\label{eq:5141}
 M(G',p)|_S\text{ is a codimension-one subspace of }U|_S.
\end{equation}
Fix a four-element subset \(Y_S\subseteq S\). By Lemma~\ref{lem:extend-vertex},
\[
 M(G',p)|_S=\{q\in M(H,p)|_S:\phi_{Y_S}(p_u,q)=0,\ g_S(p_u,q)=0\}.
\]
By Lemma~\ref{lem:one-f-affine}\ref{item:degree-five-affineness},
\begin{equation}\label{eq:5142}
 U|_S=\{q\in M(H,p)|_S:\alpha_S(q)=0\}.
\end{equation}

By Lemma~\ref{lem:linear-condition-on-S}, \(\ell=g_S(p_c,\cdot)\) for some
\(c\in S\) and \(\ell\) is nonzero on \(M(H,p)|_S\).
Since \(U|_S=\ker(\ell|_{M(H,p)|_S})\) by definition,
\[
 \dim((M(H,p)|_S)/T(S,p))=\dim((U|_S)/T(S,p))+1=3.
\]
The two linear constraints defining \(M(G',p)|_S\) on \(M(H,p)|_S\)
therefore give
\[
 \dim((M(G',p)|_S)/T(S,p))\ge 3-2=1.
\]

We first show that \(M(G',p)|_S\subseteq U|_S\).
Otherwise, since \(U|_S\) has codimension one in \(M(H,p)|_S\), we would have
$
 M(H,p)|_S=M(G',p)|_S+U|_S.
$
The linear form \(g_S(p_u,\cdot)=p_u\cdot \alpha_S(\cdot)\) vanishes on \(M(G',p)|_S\) by
Lemma~\ref{lem:extend-vertex} and on \(U|_S\) by \eqref{eq:5142}.
Hence \(g_S(p_u,\cdot)\) would vanish on \(M(H,p)|_S\).
By \eqref{eq:5142}, we can choose \(q\in M(H,p)|_S\) with entries in \(\Q(p|_H)\)
such that \(\alpha_S(q)\ne0\). Since \(\alpha_S(q)\in \Q(p|_H)^4\) and \(p_u\)
is generic over \(\Q(p|_H)\), we have
\(g_S(p_u,q)=p_u^\top\alpha_S(q)\ne0\), a contradiction.

We next show that the inclusion is strict.
Choose \(q\in(U|_S)\setminus T(S,p)\) with entries in \(\Q(p|_H)\).
By \eqref{eq:5142} and Lemma~\ref{lem:allaff}, \(q\) is affine on \(S\).
Since \(q\) is nontrivial, \(\phi_{Y_S}(\cdot,q)\) is a nonzero
quadratic form over \(\Q(p|_H)\) by \eqref{eq:phi-zero}. Thus
\(\phi_{Y_S}(p_u,q)\ne0\) by genericity, so \(q\notin M(G',p)|_S\).

Since \(\dim((U|_S)/T(S,p))=2\), the strict inclusion and the lower
bound above give \(\dim((M(G',p)|_S)/T(S,p))=1\), proving \eqref{eq:5141}.
By \eqref{eq:5141} and \eqref{eq:5142}, every motion of \(G'\) is
affine on \(S\).
Moreover, \(G'\) retains an edge of \(G\) on \(S\) by
Lemma~\ref{lem:one-normalize}\ref{item:normalize-bad-edgesA} and~\ref{item:normalize-bad-edgesB}. Hence
\(M(G',p)\) is type A bad on \(S\).

By Lemma~\ref{lem:one-f-affine}\ref{item:degree-five-inclusions},
\[
 \dim(M(H,p)/T(H,p))=3=\dim((M(H,p)|_S)/T(S,p)).
\]
Since \(T(H,p)\) and \(T(S,p)\) have the same dimension, every motion of
\(H\) is uniquely determined by its restriction to \(S\).
By the uniqueness of extension in Lemma~\ref{lem:extend-vertex}, the same
holds for \(G'\). Hence
\[
 \dim(M(G',p)/T(G',p))=\dim((M(G',p)|_S)/T(S,p))=1.
\]

Both \(G\) and \(G'\) are obtained from \(H\) by adding \(u\) with five
incident edges, so they have the same numbers of vertices and edges.
By Lemma~\ref{lem:one-normalize}\ref{item:normalize-motion}, \(G\) also
has one degree of freedom. Since \(B\ne S\),
\[
 D_S(G')-D_S(G)=5-|B\cap S|>0,
\]
contradicting the minimality of \((G,p)\). This proves the claim.
\end{claimproof}

By Claim~\ref{claim:one-restricted-line}, every \(q\in U\) satisfies
\(q|_S\in M(G,p)|_S\). Conversely, if \(q\in M(H,p)\) satisfies
\(q|_S\in M(G,p)|_S\), then \(\ell(q|_S)=0\) by
Lemma~\ref{lem:linear-condition-on-S}, so \(q\in U\).
\end{proof}

The following lemma is a simple consequence of Lemma~\ref{prop:one-deletion}.

\begin{lemma}\label{lem:five-neighbourhood}
Let \((G,p)\) be a minimal counterexample with respect to \(S\).
Let \(u\in V(G)\setminus S\) have degree five, and let \(H=G-u\).
If \(M(G,p)\) is affine on \(S\), assume that \(N_G(u)\ne S\).
Then the following hold.
\begin{enumerate}[label=\textup{(\roman*)},ref=\textup{(\roman*)}]
\item\label{item:neighbourhood-affine}
\(M(G,p)\) is affine on \(N_G(u)\).
\item\label{item:one-deletion-dimension}
\(\dim\bigl(M(H+K(S),p)/T(H,p)\bigr)=1\).
\item\label{item:one-deletion-closure}
\(K(N_G(u))\cap\cl\bigl(E(H)\cup K(S)\bigr)=\varnothing\).
\item\label{item:neighbourhood-closure}
\(K(N_G(u))\cap\cl(E(G))=\varnothing\).
\end{enumerate}
\end{lemma}

\begin{proof}
Let \(B=N_G(u)\), and let \(\ell\) and \(U\) be as in
Lemma~\ref{prop:one-deletion}. By that lemma, \(U\) is affine on \(B\)
and contains \(M(G,p)|_H\). This proves~\ref{item:neighbourhood-affine}.

For~\ref{item:one-deletion-dimension}, Lemma~\ref{prop:one-deletion} and
\eqref{eq:restrkernel} give
\[
 \begin{aligned}
 U&=\{q\in M(H,p):q|_S\in M(G,p)|_S\},\\
 M(H+K(S),p)&=\{q\in M(H,p):q|_S\in T(S,p)\}.
 \end{aligned}
\]
The first equality and \(M(G,p)|_H\subseteq U\) give \(U|_S=M(G,p)|_S\).
By Lemma~\ref{lem:one-normalize}\ref{item:normalize-motion},
\(\dim((M(G,p)|_S)/T(S,p))=1\). Hence the condition \(q|_S\in T(S,p)\) imposes
exactly one independent linear constraint on \(q\in U\).
Thus \(M(H+K(S),p)\) is a codimension-one subspace of \(U\).
By Lemma~\ref{lem:one-f-affine}\ref{item:degree-five-inclusions},
\[
 \dim\bigl(M(H+K(S),p)/T(H,p)\bigr)=\dim(U/T(H,p))-1=2-1=1.
\]

For~\ref{item:one-deletion-closure}, suppose \(e\in K(B)\cap\cl(E(H)\cup K(S))\).
Then \(\sigma_e\) vanishes on \(M(H+K(S),p)\). Since \(M(H+K(S),p)\subseteq U\),
every motion of \(H+K(S)\) is affine on \(B\).
By~\ref{item:one-deletion-dimension}, \(H+K(S)\) has a nontrivial motion,
which is nontrivial on \(B\) by
Lemma~\ref{lem:one-vertex-deletion}\ref{item:vertex-deletion-neighbourhood}.
Thus \(M(H+K(S),p)\) is type A bad on \(B\), contradicting minimality since
\(H+K(S)\) has fewer vertices than \(G\).

For~\ref{item:neighbourhood-closure}, let \(e\in K(B)\).
If \(e\in\cl(E(G))\), then \(\sigma_e\) vanishes on \(M(G,p)|_H\).
Since both endpoints of \(e\) belong to \(V(H)\), the coefficients of
\(\sigma_e\) lie in \(\Q(p|_H)\). By
Lemma~\ref{lem:one-f-affine}\ref{item:degree-five-linear-forms},
\(\sigma_e\) vanishes on \(U\) and hence on \(M(H+K(S),p)\), contrary
to~\ref{item:one-deletion-closure}.
\end{proof}

By the definition of \(Z(G,S)\), Lemmas~\ref{prop:one-deletion} and~\ref{lem:five-neighbourhood}%
\ref{item:neighbourhood-affine}--\ref{item:neighbourhood-closure}
apply to every \(u\in Z(G,S)\).

\subsection{Excluding Case 1}
\label{subsec:exclude-case-one}
In this subsection, we show that, in a minimal counterexample \((G,p)\) with specified
set \(S\), no two vertices of \(Z(G,S)\) are adjacent. This rules out
Case~\ref{case:adjacent-five} of Proposition~\ref{prop:count}.

\begin{lemma}\label{rep:nonadjacent}
Let \((G,p)\) be a minimal counterexample with specified set \(S\).
No two vertices of \(Z(G,S)\) are adjacent in \(G\).
\end{lemma}

\begin{proof}
Suppose \(u,v\in Z(G,S)\) are adjacent. Let
\[
 H=G-\{u,v\},\qquad Y_u=N_G(u)\setminus\{v\},
 \qquad Y_v=N_G(v)\setminus\{u\}.
\]
Both \(Y_u\) and \(Y_v\) are four-element subsets of \(V(H)\).
If there is a vertex \(w\in Y_u\cap Y_v\),
then $G$ has the edge \(vw\) between two neighbours of \(u\), 
contradicting Lemma~\ref{lem:five-neighbourhood}\ref{item:neighbourhood-closure}.
Hence, $Y_u\cap Y_v=\emptyset$.

$H$ is obtained from $G$ by deleting two vertices and nine edges.
Since $G$ is 1-dof and independent by Lemma~\ref{lem:one-normalize}\ref{item:normalize-motion} and~\ref{item:normalize-edges},
we have 
$\dim(M(H,p)/T(H,p))=1+9-3\cdot 2=4$.

Let \(\ell\) be a linear form as in Lemma~\ref{lem:linear-condition-on-S}, and
let \(U=\{q\in M(H,p):\ell(q|_S)=0\}\). 
Since $\ell$ is nonzero on $M(H,p)|_S$, the space \(U\) has codimension one
in \(M(H,p)\), so \(\dim(U/T(H,p))=3\). 

For \(q\in U\), let
\[
 A_{Y_u}(q)=Q_{Y_u}P_{Y_u}^{-1},\qquad
 A_{Y_v}(q)=Q_{Y_v}P_{Y_v}^{-1}.
\]

Then, they satisfy
\(A_{Y_u}(q)p_a=q_a\) for \(a\in Y_u\) and
\(A_{Y_v}(q)p_b=q_b\) for \(b\in Y_v\). Define
\(D:U\to\R^{4\times4}\) by \(D(q)=A_{Y_u}(q)^\top+A_{Y_v}(q)\).
If \(q\) is a trivial motion, \(A_{Y_u}(q)\) and \(A_{Y_v}(q)\) are 
the same skew-symmetric matrix, so \(D\) vanishes on \(T(H,p)\).
Let \(W=D(U)\subseteq \R^{4\times 4}\). Then 
\begin{equation}\label{eq:dimW}
      \dim W\le\dim(U/T(H,p))=3.
\end{equation}

\begin{claim}\label{claim:adjacent-five-matrices}
If \(q\in U\) extends to a motion of \(G\), then
\(A_{Y_v}(q)=-A_{Y_u}(q)^\top\).
\end{claim}
\begin{claimproof}{claim:adjacent-five-matrices}
Let \(q^+\in M(G,p)\) be an extension of \(q\).
Applying
Lemma~\ref{lem:extend-vertex} to \(G-v\) and \(G-u\), respectively, gives
\[
 q_u^+=-A_{Y_u}(q)^\top p_u,\qquad q_v^+=-A_{Y_v}(q)^\top p_v.
\]
By Lemma~\ref{lem:five-neighbourhood}\ref{item:neighbourhood-affine},
\(q^+\) is affine on both
\(N_G(v)=Y_v\sqcup\{u\}\) and \(N_G(u)=Y_u\sqcup\{v\}\), so
\[
 q_u^+=A_{Y_v}(q)p_u,\qquad q_v^+=A_{Y_u}(q)p_v.
\]
Comparing these expressions gives
\[
 D(q)p_u=0,\qquad D(q)^\top p_v=0.
\]

Suppose that \(D(q)\ne0\). Let
\[
 W_u=\{A\in W:Ap_u=0\},\qquad W_v=\{A\in W:A^\top p_v=0\}.
\]
Then \(D(q)\in W_u\cap W_v\).

Since the equations defining \(U\) and the linear map \(D\) have
coefficients in \(\Q(p|_H)\), \(W=D(U)\) has a basis consisting of matrices
with entries in \(\Q(p|_H)\). In this basis the equations \(Ap_u=0\) have
coefficients in \(\Q(p|_{G-v})\), so we can choose a nonzero matrix
\(A\in W_u\) with entries in \(\Q(p|_{G-v})\). Since \(p_v\) is generic
over \(\Q(p|_{G-v})\), we have \(A^\top p_v\ne0\). Thus
\(W_u\not\subseteq W_v\). Similarly, \(W_v\not\subseteq W_u\).

Since \(0\ne D(q)\in W_u\cap W_v\), we have \(W_u\cap W_v\ne\{0\}\).
This and (\ref{eq:dimW}) give
\[
 3\le\dim(W_u+W_v)\le\dim W\le3.
\]
Hence \(W=W_u+W_v\). Since \(p_v^\top A p_u=0\) for every
\(A\in W_u\cup W_v\), we obtain
\[
 p_v^\top A p_u=0\qquad(A\in W).
\]
Taking a nonzero matrix \(A\in W\) with entries in \(\Q(p|_H)\) contradicts
the algebraic independence of the coordinates of \(p_u,p_v\) over \(\Q(p|_H)\).
\end{claimproof}

Choose \(q^+\in M(G,p)\setminus T(G,p)\), and let \(q=q^+|_H\) and
\(A=A_{Y_u}(q)\). By Lemma~\ref{lem:five-neighbourhood}\ref{item:neighbourhood-affine} and
Claim~\ref{claim:adjacent-five-matrices},
\[
 q_a^+=Ap_a\quad(a\in Y_u\sqcup\{v\}),\qquad
 q_b^+=-A^\top p_b\quad(b\in Y_v\sqcup\{u\}).
\]
We substitute these expressions into the vertex constraints at \(w\in Y_u\cup Y_v\cup\{u,v\}\).
Then, by using \(y^\top A^\top y=y^\top Ay\), 
we have
\begin{equation}\label{eq:sec6quadratic}
p_w^{\top} A p_w=0\qquad (w\in Y_u\cup Y_v\cup\{u,v\}).
\end{equation}
Since the ten points \(p_w\), \(w\in Y_u\cup Y_v\cup\{u,v\}\), are generic,
the corresponding evaluations are linearly independent on \(\mathcal Q_4\).
Hence \eqref{eq:sec6quadratic} implies that the quadratic form \(y^\top A y\)
is identically zero.
This means (by  \eqref{eq:phi-zero}) that  \(A\) is skew-symmetric.

Choose \(e\in K(Y_u)\). On \(Y_u\), the motion \(q^+\) agrees with the
trivial motion given by the skew-symmetric matrix \(A\), so \(\sigma_e(q^+)=0\).
Since $q^+$ is a nontrivial motion of $G$ and $M(G,p)/T(G,p)$ is one-dimensional,
$e\in  \cl(E(G))$. 
This contradicts Lemma~\ref{lem:five-neighbourhood}\ref{item:neighbourhood-closure}
since \(e\in K(N_G(u))\).
\end{proof}

\section{Case 2}\label{sec:two}

Our goal is to rule out Case~\ref{case:two-sixes} of Proposition~\ref{prop:count}.
We show that in a minimal counterexample \((G,p)\) with specified set \(S\),
no vertex \(u\in Z(G,S)\) has two neighbours of degree six outside \(S\).

In Subsection~\ref{subsec:restore-one-setup}, we study the effect on the
motion space of deleting a degree-five vertex \(u\) together with one of
its degree-six neighbours outside \(S\). In Subsection~\ref{subsec:restore-two},
we extend this analysis to the deletion of \(u\) and two such neighbours
and rule out Case~\ref{case:two-sixes}.

\subsection{Deleting a degree-five vertex and a degree-six neighbour}
\label{subsec:restore-one-setup}

Let \((G,p)\) be a minimal counterexample with respect to \(S\).
Let \(u\in Z(G,S)\) and suppose that \(u\) has a neighbour \(v\notin S\)
of degree six in \(G\). Let \(H=G-u\) and \(H_v=H-v\), and let
\[
 Y=N_G(u)\setminus\{v\},\qquad B=N_H(v).
\]
Then \(|Y|=4\) and \(|B|=5\).
By Lemma~\ref{lem:five-neighbourhood}\ref{item:neighbourhood-closure},
no edge joins two neighbours of \(u\), so \(Y\cap B=\varnothing\).

The position \(p_v\) is generic over \(\Q(p|_{H_v})\).
By Lemma~\ref{lem:linear-condition-on-S}, we can choose a linear form
\(\ell:(\R^4)^S\to\R\) with coefficients in \(\Q(p|_S)\) such that
\(\ell|_{M(G,p)|_S}=0\) and \(\ell|_{M(H,p)|_S}\ne0\). Let
\[
 U=\{q\in M(H,p):\ell(q|_S)=0\},\qquad
 W_v=\{q\in M(H_v,p):\ell(q|_S)=0\}.
\]
By Lemma~\ref{prop:one-deletion},
\begin{equation}\label{eq:one-degree-dimension-H0}
 U=\{q\in M(H,p):\text{$q$ is affine on $N_G(u)$}\}.
\end{equation}

We prove the inclusions and dimensions in the table below. Each
space in a row is a proper subspace of the next space in that row.
In each row, the dot in \(T(\cdot,p)\) stands for the graph in the
first column.
\[
\begingroup
\setlength{\arraycolsep}{6pt}
\renewcommand{\arraystretch}{1.18}
\begin{array}{@{}c|cccccc@{}}
 \text{Dimension modulo }T(\cdot,p) & 0 & 1 & 2 & 3 & 4 & 5\\
 \hline
 G   & T(G,p)   & M(G,p)               &             &      &     &\\
 H   & T(H,p)   & M(G,p)|_H           & U           & M(H,p) &     &\\
 H_v & T(H_v,p) & M(G,p)|_{H_v}       & U|_{H_v}    &      & W_v & M(H_v,p)
\end{array}
\endgroup
\]
Lemmas~\ref{lem:one-normalize}\ref{item:normalize-motion}
and~\ref{lem:one-f-affine}\ref{item:degree-five-inclusions}
give the first two rows.
Every \(q\in U|_{H_v}\) extends to a motion
in \(U\), and the extension is unique by Lemma~\ref{lem:extend-vertex}.
Hence the restriction map from \(U\) to \(U|_{H_v}\) is an isomorphism.
This gives the dimensions of \(T(H_v,p)\), \(M(G,p)|_{H_v}\) and
\(U|_{H_v}\) modulo \(T(H_v,p)\) in the last row of the table.

Since \(H\) is independent by
Lemma~\ref{lem:one-normalize}\ref{item:normalize-edges}, we have
\(\dim(M(H_v,p)/T(H_v,p))=3+5-3=5\).
As \(\ell\) is nonzero on \(M(H,p)|_S\subseteq M(H_v,p)|_S\),
\(W_v\) is a codimension-one subspace of \(M(H_v,p)\) and
\(\dim(W_v/T(H_v,p))=4\).
Thus, we obtain the table.

We now introduce a linear map \(\beta_{X,w}\) for each four-element
subset \(X\) of \(V(G)\) and each \(w\in V(G)\setminus X\) by
\begin{equation}\label{eq:beta-definition}
 \beta_{X,w}:(\R^4)^{X\cup\{w\}}\to\R^4,\qquad
 \beta_{X,w}(q)=q_w+(Q_XP_X^{-1})^\top p_w.
\end{equation}
If \(q\) is defined on a vertex set containing \(X\cup\{w\}\), we write
\(\beta_{X,w}(q)\) for \(\beta_{X,w}(q|_{X\cup\{w\}})\).

The definition of \(\beta_{X,w}\) resembles
the formula for \(\alpha_{X\cup\{w\}}\) in Lemma~\ref{lem:allaff}.
In \eqref{eq:beta-definition}, the minus sign is replaced by a plus sign
and \(Q_XP_X^{-1}\) is transposed. Since \(Q_XP_X^{-1}p_i=q_i\) for
each \(i\in X\), we have
\begin{equation}\label{eq:beta-edge}
 p_i^\top\beta_{X,w}(q)
 =p_i^\top q_w+p_w^\top Q_XP_X^{-1}p_i
 =\sigma_{iw}(q)\qquad(i\in X).
\end{equation}
Since the vectors \(p_i\), \(i\in X\), form a basis of \(\R^4\),
\eqref{eq:beta-edge} shows that the four values \(\sigma_{iw}(q)\)
determine \(\beta_{X,w}(q)\). In particular,
\begin{equation}\label{eq:beta-trivial}
 \beta_{X,w}\text{ vanishes on }T(X\cup\{w\},p).
\end{equation}\par

The following lemma uses \(\phi_Y\) and the maps \(\beta_{Y,w}\),
\(w\in B\), to characterize the motions in \(W_v\) that extend to motions in \(U\).

\begin{lemma}\label{lem:restore-one-equations}
\begin{equation}\label{eq:one-port-restoration}
 U|_{H_v}=
 \{q\in W_v:\phi_Y(p_v,q)=0,\ 
 p_v^\top\beta_{Y,w}(q)=0\text{ for every }w\in B\}.
\end{equation}
\end{lemma}
\begin{proof}
Let \(q\in W_v\) and let \(q^+\) be the
tuple on \(V(H)\) given by \(q^+|_{H_v}=q\) and \(q_v^+=Q_YP_Y^{-1}p_v\).
By \eqref{eq:one-degree-dimension-H0}, any extension of \(q\) in \(U\)
is affine on \(Y\cup\{v\}\) and hence must equal \(q^+\).
Since \(q^+|_S=q|_S\), we have \(\ell(q^+|_S)=0\).
Thus \(q\in U|_{H_v}\) if and only if \(q^+\) satisfies the vertex
constraint at \(v\) and the edge constraints for \(vw\), \(w\in B\).
By the definition of \(\phi_Y\) and \eqref{eq:beta-definition},
\begin{align*}
 p_v^\top q_v^+&=p_v^\top Q_YP_Y^{-1}p_v=\phi_Y(p_v,q),\\
 \sigma_{vw}(q^+)&=p_v^\top q_w+p_w^\top Q_YP_Y^{-1}p_v
 =p_v^\top\beta_{Y,w}(q)\qquad(w\in B).
\end{align*}
Thus the vertex and edge constraints at \(v\) are equivalent to the
equations in \eqref{eq:one-port-restoration}.
\end{proof}

\begin{lemma}\label{lem:restore-vanishing-bound}
For every \(X\subseteq B\),
\[
 \dim\bigl(\{q\in U:\beta_{Y,w}(q)=0\text{ for every }w\in X\}/T(H,p)\bigr)
 \le 5-|X|.
\]
\end{lemma}
\begin{proof}
Let \(x\) be a vector of four indeterminates and consider the linear map
\[
 h:\{q\in U:\beta_{Y,w}(q)=0\text{ for every }w\in X\}\to\mathcal Q_4,
 \qquad q\mapsto\phi_Y(x,q).
\]
By the rank-nullity theorem, it suffices to show that
\(\ker h=T(H,p)\) and \(\dim\operatorname{image} h\leq 5-|X|\).

By \eqref{eq:beta-trivial}, the domain of
\(h\) contains \(T(H,p)\). For \(q\) in the domain of \(h\),
we have \(q_i=Q_YP_Y^{-1}p_i\) for every \(i\in N_G(u)\)
by \eqref{eq:one-degree-dimension-H0}. By \eqref{eq:phi-zero},
\(h(q)=0\) if and only if \(Q_YP_Y^{-1}\) is skew-symmetric,
that is, if and only if \(q|_{N_G(u)}\in T(N_G(u),p)\).
Hence \(\ker h=T(H,p)\) by
Lemma~\ref{lem:one-vertex-deletion}\ref{item:vertex-deletion-neighbourhood}.

To bound the dimension of the image, let
\(q\) be in the domain of \(h\). By \eqref{eq:vertex-constraint},
\(\phi_Y(p_i,q)=0\) for every \(i\in N_G(u)\).
For each \(w\in X\), we have \(q_w=-(Q_YP_Y^{-1})^\top p_w\)
by \eqref{eq:beta-definition}, so \(\phi_Y(p_w,q)=-p_w^\top q_w=0\).
Thus every quadratic form in the image of \(h\) vanishes at the
\(5+|X|\) positions on \(N_G(u)\cup X\).
A quadratic form is determined by its values at the four standard
basis vectors of \(\R^4\) and their six pairwise sums.
Since \(p\) is generic and \(5+|X|\leq 10\), the evaluations at
\(p_i\), \(i\in N_G(u)\cup X\), are linearly independent on \(\mathcal Q_4\).
Hence \(\dim\operatorname{image} h\leq 10-(5+|X|)=5-|X|\).
\end{proof}

\begin{lemma}\label{lem:two-dimensional-motion-space}
Let \(k\) be a subfield of \(\R\) containing \(\Q(p|_{H_v})\) such that \(p_v\)
is generic over \(k\). Let \(L\) be a subspace of \(W_v\) containing
\(T(H_v,p)\) and admitting a basis with entries in \(k\). Suppose that
\(\sigma_{ij}|_L\ne0\) for every \(ij\in K(Y)\).
If \(L\cap (U|_{H_v})\) contains a nontrivial motion, then
\[
 L+(U|_{H_v})=W_v.
\]
\end{lemma}
\begin{proof}
Suppose for a contradiction that \(L+(U|_{H_v})\) is a proper
subspace of \(W_v\). Since \(U|_{H_v}\) is a codimension-two
subspace of \(W_v\), \(L\cap (U|_{H_v})\) has codimension at most
one in \(L\).

We first show that for any distinct
\(i,j\in Y\) and any \(w\in B\),
\begin{equation}\label{eq:edge-forms-on-L}
 \dim\operatorname{span}\{\sigma_{ij}|_L,\,
 (\sigma_{iw}+\sigma_{jw})|_L,\,(\sigma_{iw}-\sigma_{jw})|_L\}=1,
\end{equation}
where the span is taken in \(L^*\).
By \eqref{eq:one-port-restoration}, the forms \(p_v^\top\beta_{Y,w}\)
and \(\phi_Y(p_v,\cdot)\) both vanish on \(L\cap (U|_{H_v})\)
and hence are linearly dependent on \(L\). Since \(L\) has a basis
with entries in \(k\), linear dependence of \(x^\top\beta_{Y,w}\)
and \(\phi_Y(x,\cdot)\) on \(L\) is given by polynomial equations
in \(x\) over \(k\). These equations hold at \(p_v\), which is generic
over \(k\), so the two forms are linearly dependent on \(L\) for every
\(x\in\R^4\).

We now take \(x=p_i+p_j\) and
\(x=p_i-p_j\). 
For each choice of sign, \((p_i\pm p_j)^\top\beta_{Y,w}\) and
\(\phi_Y(p_i\pm p_j,\cdot)\) are linearly dependent on \(L\).
By \eqref{eq:beta-edge},
\[
 (p_i\pm p_j)^\top\beta_{Y,w}=\sigma_{iw}\pm\sigma_{jw}.
\]
%
We also have \(\phi_Y(p_i\pm p_j,\cdot)|_L=\pm\sigma_{ij}|_L\).
Indeed, for every \(q'\in L\),
\begin{align*}
 &\phi_Y(p_i\pm p_j,q')
 =(p_i\pm p_j)^\top Q'_YP_Y^{-1}(p_i\pm p_j)
 =(p_i\pm p_j)^\top(q'_i\pm q'_j)\\
 &=p_i^\top q'_i+p_j^\top q'_j\pm(p_i^\top q'_j+p_j^\top q'_i)
 =\pm(p_i^\top q'_j+p_j^\top q'_i)
 =\pm\sigma_{ij}(q'),
\end{align*}
where we used \(i,j\in Y\) and the vertex constraints at \(i\) and \(j\).
Thus, for each choice of sign, \((\sigma_{iw}\pm\sigma_{jw})|_L\)
and \(\sigma_{ij}|_L\) are linearly dependent.
Since \(\sigma_{ij}|_L\ne0\) by hypothesis, both
\((\sigma_{iw}+\sigma_{jw})|_L\) and \((\sigma_{iw}-\sigma_{jw})|_L\)
are scalar multiples of \(\sigma_{ij}|_L\). Thus the three forms
span a one-dimensional subspace of \(L^*\).

We now show that for some distinct
\(i,j\in Y\) and some \(w\in B\), the forms
\((\sigma_{iw}+\sigma_{jw})|_L\) and \((\sigma_{iw}-\sigma_{jw})|_L\)
are linearly independent. Choose a nontrivial \(q\in L\cap (U|_{H_v})\).
Any extension of \(q\) in \(U\) is nontrivial, so
Lemma~\ref{lem:restore-vanishing-bound} with \(X=B\) gives a vertex
\(w\in B\) with \(\beta_{Y,w}(q)\ne0\).
By \eqref{eq:one-port-restoration}, \(p_v^\top\beta_{Y,w}(q)=0\).
Since \(\beta_{Y,w}\) has coefficients in \(k\) by \eqref{eq:beta-definition}
and \(L\) has a basis with entries in \(k\), the image \(\beta_{Y,w}(L)\)
contains a nonzero vector in \(k^4\). This vector is not orthogonal to
\(p_v\) by genericity and is therefore linearly independent of
\(\beta_{Y,w}(q)\). Hence \(\dim\beta_{Y,w}(L)\ge2\).

Since the vectors \(p_i\), \(i\in Y\),
form a basis of \(\R^4\), it follows from \eqref{eq:beta-edge} that
we can choose \(i,j\in Y\) such that \(\sigma_{iw}|_L\) and
\(\sigma_{jw}|_L\) are linearly independent. Their sum and difference
are then linearly independent, contradicting \eqref{eq:edge-forms-on-L}.
\end{proof}

\begin{lemma}\label{lem:port-residual}
There are scalars \(t_w\in \Q(p|_{H_v})\) for \(w\in B\), at least two of which
are nonzero, such that
\begin{equation}\label{eq:port-residual-line}
 \beta_{Y,w}(q)=t_w\alpha_B(q)\qquad(w\in B,\ q\in W_v).
\end{equation}
\end{lemma}
\begin{proof}
Fix a four-element subset \(X\) of \(B\). By
Lemma~\ref{lem:extend-vertex} and the definition of \(g_B\),
\begin{equation}\label{eq:one-standard-constraints}
 U|_{H_v}=\{q\in W_v:p_v^\top\alpha_B(q)=\phi_X(p_v,q)=0\}.
\end{equation}
The two forms in \eqref{eq:one-standard-constraints} are independent
on \(W_v\) because \(U|_{H_v}\) has codimension two.
For each \(ij\in K(Y)\), Lemma~\ref{lem:five-neighbourhood}\ref{item:one-deletion-closure}
gives \(\sigma_{ij}|_{M(H+K(S),p)}\ne0\). Since \(M(H+K(S),p)\subseteq U\),
each such \(\sigma_{ij}\) is nonzero on \(U|_{H_v}\).

\begin{claim}\label{claim:second-vertex}
For \(x,y\in\R^4\) jointly generic over \(\Q(p|_{H_v})\), the four linear forms
\begin{equation}\label{eq:two-independent-extensions}
 x^\top\alpha_B(\cdot),\quad\phi_X(x,\cdot),\quad
 y^\top\alpha_B(\cdot),\quad\phi_X(y,\cdot)
\end{equation}
on \(W_v\) have common kernel \(T(H_v,p)\) and are linearly independent.
\end{claim}
\begin{claimproof}{claim:second-vertex}
The four forms vanish on \(T(H_v,p)\) for all \(x,y\). Their coefficients
are polynomials in \(x,y\) over \(\Q(p|_{H_v})\), so it suffices to prove that
they have rank four for \(x=p_v\) and \(y\) generic over \(\Q(p|_H)\).
Let
\[
 L=\{q\in W_v:y^\top\alpha_B(q)=\phi_X(y,q)=0\}.
\]
For each \(ij\in K(Y)\), adjoining \(\sigma_{ij}\) to the two forms
in \eqref{eq:one-standard-constraints} increases their rank from two
to three. Both ranks are unchanged when we replace \(p_v\) by \(y\),
since the forms depend polynomially on the position over \(\Q(p|_{H_v})\) and
both positions are generic over \(\Q(p|_{H_v})\). Thus \(\dim(L/T(H_v,p))=2\)
and \(\sigma_{ij}|_L\ne0\) for every \(ij\in K(Y)\).

By \eqref{eq:one-standard-constraints}, the common kernel of the four
forms is \(L\cap (U|_{H_v})\). The equations defining \(L\) have coefficients
in \(\Q(p|_{H_v},y)\), over which \(p_v\) is generic.
If the kernel contained a nontrivial motion,
Lemma~\ref{lem:two-dimensional-motion-space} would give
\(L+(U|_{H_v})=W_v\). But the nontrivial motion in the intersection would give
\[
 \dim((L+(U|_{H_v}))/T(H_v,p))\le 2+2-1=3<4=\dim(W_v/T(H_v,p)).
\]
Hence the common kernel is \(T(H_v,p)\), so the four forms have rank four.
\end{claimproof}

Fix \(w\in B\). Our goal is to show that there is a scalar \(t_w\)
such that \(\beta_{Y,w}(q)=t_w\alpha_B(q)\) for every \(q\in W_v\).
Multiplying both sides by \(z^\top\), we see that a necessary condition
is that the two linear forms \(z^\top\alpha_B(\cdot)\) and
\(z^\top\beta_{Y,w}(\cdot)\) are linearly dependent on \(W_v\) for
every \(z\in\R^4\).

For \(z\in\R^4\), define the linear map
\(F(z):W_v\to\R^2\) by
\[
 F(z)q=
 \begin{pmatrix}
  z^\top\alpha_B(q)\\
  z^\top\beta_{Y,w}(q)
 \end{pmatrix}.
\]
The main part of the proof is to establish this necessary condition by
showing that \(\rank F(z)\leq\nobreak 1\) for every \(z\in\R^4\)
(Claim~\ref{claim:restore-proportional-linear-forms}).

We first show the following auxiliary claim.

\begin{claim}\label{claim:quadratic-linear-combination}
If \(F(z)\) has rank two for some \(z\in\R^4\), then, for each
\(Z\in\{X,Y\}\), there is a linear map
\(h_Z:\R^4\to\R^{1\times2}\) such that
\[
 \phi_Z(z,\cdot)=h_Z(z)F(z)\qquad(z\in\R^4).
\]
\end{claim}
\begin{claimproof}{claim:quadratic-linear-combination}
Suppose that \(F(z)\) has rank two for some \(z\).
By \eqref{eq:five-defect} and
\eqref{eq:beta-definition}, the rows of \(F(z)\) are linear in \(z\)
over \(\Q(p|_{H_v})\), and \(W_v\) is defined over \(\Q(p|_{H_v})\). Hence \(F(z)\)
has rank two whenever \(z\) is generic over \(\Q(p|_{H_v})\).

By \eqref{eq:one-port-restoration} and \eqref{eq:one-standard-constraints},
the forms
\[
 p_v^\top\alpha_B(\cdot),\quad \phi_X(p_v,\cdot),\quad
 \phi_Y(p_v,\cdot),\quad p_v^\top\beta_{Y,w}
\]
vanish on \(U|_{H_v}\), so they have rank two on \(W_v\).
The minors of order three obtained by replacing \(p_v\) with \(z\)
vanish identically by genericity. Thus, whenever \(F(z)\) has rank two,
its rows span \(\phi_X(z,\cdot)\) and \(\phi_Y(z,\cdot)\).

Choose \(x_1,\ldots,x_4\in\R^4\) jointly generic over \(\Q(p|_{H_v})\).
These vectors form a basis of \(\R^4\). By Claim~\ref{claim:second-vertex},
the four rows of \(F(x_i)\) and \(F(x_j)\) are independent for distinct
\(i,j\). For \(Z\in\{X,Y\}\), let
\(h_Z:\R^4\to\R^{1\times2}\) be the linear map satisfying
\[
 \phi_Z(x_i,\cdot)=h_Z(x_i)F(x_i)\qquad(i=1,\ldots,4).
\]
For distinct \(i,j\), the four rows of \(F(x_i+x_j)\) and
\(F(x_i-x_j)\) are independent, so their row spaces intersect only in zero.
The parallelogram identity gives
\[
\begin{aligned}
 \phi_Z(x_i+x_j,\cdot)+\phi_Z(x_i-x_j,\cdot)
 &=2\phi_Z(x_i,\cdot)+2\phi_Z(x_j,\cdot)\\
 &=h_Z(x_i+x_j)F(x_i+x_j)
   +h_Z(x_i-x_j)F(x_i-x_j).
\end{aligned}
\]
Since each form on the left belongs to the row space of the corresponding
matrix, comparison in the direct sum gives
\[
 \phi_Z(x_i+x_j,\cdot)=h_Z(x_i+x_j)F(x_i+x_j).
\]
For every \(q\in W_v\), the quadratic forms \(\phi_Z(z,q)\) and
\(h_Z(z)F(z)q\) agree at the four basis vectors and their six
pairwise sums. They therefore agree for every \(z\in\R^4\).
\end{claimproof}

\begin{claim}\label{claim:restore-proportional-linear-forms}
For every \(z\in\R^4\), \(\rank F(z)\le1\).
\end{claim}
\begin{claimproof}{claim:restore-proportional-linear-forms}
Suppose that \(F(z)\) has rank two for some \(z\). Let \(h_X\) and
\(h_Y\) be the linear maps given by Claim~\ref{claim:quadratic-linear-combination}.

For \(i\in Y\), the vertex constraint gives
\(h_Y(p_i)F(p_i)=\phi_Y(p_i,\cdot)=0\). Thus
\(h_Y(p_i)=0\) whenever \(\rank F(p_i)=2\). If two distinct
vertices \(i,j\in Y\) had this property, then
\[
 \sigma_{ij}=\phi_Y(p_i+p_j,\cdot)
 =h_Y(p_i+p_j)F(p_i+p_j)=0
\]
on \(W_v\), contrary to \(\sigma_{ij}|_{U|_{H_v}}\ne0\).
Hence at least three vertices of \(Y\) satisfy \(\rank F(p_i)\le1\).

Write \(B=X\sqcup\{b\}\). For \(i\in X\), the vertex constraint gives
\(\phi_X(p_i,\cdot)=0\). At \(b\), Lemma~\ref{lem:allaff} and the vertex
constraint give \(\phi_X(p_b,\cdot)=-p_b^\top\alpha_B(\cdot)/\lambda_b\), where
\(\lambda\) is the linear dependence of \(p|_B\). Since the first row
of \(F(p_i)\) is \(p_i^\top\alpha_B(\cdot)\), it follows that
the second entry \((h_X(p_i))_2\) of \(h_X(p_i)\) is zero for every
\(i\in B\) with \(\rank F(p_i)=2\). The linear form
\(z\mapsto (h_X(z))_2\) is nonzero, since otherwise
\(\phi_X(p_v,\cdot)\) would be a multiple
of \(p_v^\top\alpha_B(\cdot)\), contrary to \eqref{eq:one-standard-constraints}.
Any four positions on \(B\) form a basis of \(\R^4\), so at least two
vertices of \(B\) satisfy \(\rank F(p_i)\le1\).

Thus there are five distinct vertices \(a_1,\ldots,a_5\) in
\(Y\cup B\) with \(\rank F(p_{a_i})\le1\). For generic \(z\), the
rows of \(F(z)\) span \(z^\top\alpha_B(\cdot)\) and \(\phi_X(z,\cdot)\), as
shown in the proof of Claim~\ref{claim:quadratic-linear-combination}.
By Claim~\ref{claim:second-vertex}, the row spaces of \(F(z)\),
\(z\in\R^4\), therefore span a four-dimensional space. Since \(F\) is linear
and \(p_{a_1},\ldots,p_{a_4}\)
form a basis, the sum of the row spaces of \(F(p_{a_i})\),
\(i=1,\ldots,4\), has dimension four. These row spaces therefore form
a direct sum.

By genericity, \(p_{a_5}=\sum_{i=1}^4 t_i p_{a_i}\) with every
\(t_i\ne0\). Since \(\rank F(p_{a_5})\le1\), there is a nonzero row
vector \(a\in\R^{1\times2}\) such that
\[
 0=aF(p_{a_5})=\sum_{i=1}^4t_i aF(p_{a_i}).
\]
The direct sum gives \(aF(p_{a_i})=0\) for every \(i=1,\ldots,4\).
As these positions form a basis, \(aF(z)=0\) for every \(z\in\R^4\),
contrary to the assumption that \(F(z)\) has rank two for some \(z\).
\end{claimproof}

Choose \(x_1,\ldots,x_4\in\R^4\) jointly generic over \(\Q(p|_{H_v})\).
These vectors form a basis of \(\R^4\).
By \eqref{eq:two-independent-extensions}, the forms
\(x_i^\top\alpha_B\) and \(x_j^\top\alpha_B\) are independent on \(W_v\)
for \(i\ne j\). In particular, \(x_i^\top\alpha_B\ne0\) for
every \(i\). Claim~\ref{claim:restore-proportional-linear-forms}
at \(z=x_i\) now gives \(s_i\in\R\) with
\[
 x_i^\top\beta_{Y,w}=s_i x_i^\top\alpha_B\quad\text{on }W_v.
\]
Applying the claim at \(z=x_i+x_j\) shows that
\(s_i x_i^\top\alpha_B+s_j x_j^\top\alpha_B\) is a multiple of
\(x_i^\top\alpha_B+x_j^\top\alpha_B\). Independence of the two
forms gives \(s_i=s_j\).
Let \(t_w\) be the common value. Since \(x_1,\ldots,x_4\) form a
basis, \(\beta_{Y,w}=t_w\alpha_B\) on \(W_v\). The space \(W_v\)
and the two maps are defined over \(\Q(p|_{H_v})\), and \(\alpha_B\) is
nonzero on \(W_v\). Evaluating the identity at a motion with
entries in \(\Q(p|_{H_v})\) and with \(\alpha_B(q)\ne0\) gives \(t_w\in \Q(p|_{H_v})\).

If four coefficients \(t_w\) were zero, then all motions in \(U\)
would satisfy \(\beta_{Y,w}(q)=0\) for the corresponding four
vertices \(w\in B\), since \(U|_{H_v}\subseteq W_v\).
Lemma~\ref{lem:restore-vanishing-bound} would give
\(\dim(U/T(H,p))\le1\), contrary to \(\dim(U/T(H,p))=2\).
\end{proof}

\begin{corollary}\label{cor:fix-four-neighbours}
Let \((G,p)\) be a minimal counterexample with specified set \(S\).
Let \(u\in Z(G,S)\) have a neighbour \(v\notin S\) of degree six
in \(G\). Let \(H_v=G-\{u,v\}\), \(Y=N_G(u)\setminus\{v\}\), and
\(H'=H_v+K(S)+K(Y)\). Then \(H'\) is rigid.
\end{corollary}

\begin{proof}
By \eqref{eq:restrkernel}, every motion of \(H'\) is trivial on \(S\).
Since \(\ell\) vanishes on \(T(S,p)\), we have \(M(H',p)\subseteq W_v\).
By Lemma~\ref{lem:port-residual},
choose \(a,b\in B\) with \(a\ne b\) and \(t_a,t_b\ne0\).

Let \(\Delta\subseteq Y\) be a set of three vertices. Since
\(K(Y)\subseteq E(H')\), every motion of \(H'\) is trivial on \(Y\)
and can be pinned on \(\Delta\) by subtracting a trivial motion.
A trivial motion on \(Y\) that vanishes on \(\Delta\) vanishes
on all of \(Y\) by Lemma~\ref{lem:rotation-on-triangle}.
Thus, for every \(q\in M(H',p)\) pinned on \(\Delta\), we have
\(Q_YP_Y^{-1}=0\), so
\eqref{eq:beta-definition} and \eqref{eq:port-residual-line} give
\[
 q_w=t_w\alpha_B(q)\qquad(w\in B).
\]
In particular, \(q_b=(t_b/t_a)q_a\).
If some motion pinned on \(\Delta\) had \(q_a\ne0\), then
\(M(H',p)\) would be type B bad on \(\Delta\cup\{a,b\}\).
Since \(H'\) has two fewer vertices than \(G\), minimality forces
\(q_a=0\) for every pinned motion. As \(t_a\ne0\), it follows that
\(\alpha_B(q)=0\) and \(q_w=0\) for every \(w\in B\).

For any \(q\in M(H',p)\) pinned on \(\Delta\), the vanishing of
\(q|_B\) allows us to extend \(q\) to a motion \(q^+\) of \(H\)
by assigning zero at \(v\). Then \(q^+\) vanishes on
\(Y\cup\{v\}=N_G(u)\). By
Lemma~\ref{lem:one-vertex-deletion}\ref{item:vertex-deletion-neighbourhood},
\(q^+\in T(H,p)\), so \(q\in T(H',p)\).
Hence all motions pinned on \(\Delta\) are trivial, and \(H'\) is rigid.
\end{proof}

\subsection{Excluding Case 2}
\label{subsec:restore-two}

\begin{lemma}\label{prop:six}
Let \((G,p)\) be a minimal counterexample with specified set \(S\).
For each \(u\in Z(G,S)\), at most one vertex of
\(N_G(u)\setminus S\) has degree six in \(G\).
\end{lemma}

\begin{proof}
Suppose that \(u\in Z(G,S)\) has two distinct neighbours
\(v_1,v_2\notin S\) of degree six in \(G\). Let \(n=|V(G)|\) and let
\[
 H=G-u,\qquad H_i=H-v_i\quad(i=1,2),\qquad H_0=H-\{v_1,v_2\}.
\]
Let \(\Delta=N_G(u)\setminus\{v_1,v_2\}\) and, for \(i=1,2\), let
\[
 Y_i=N_G(u)\setminus\{v_i\},\qquad B_i=N_H(v_i).
\]
Then \(|\Delta|=3\), \(|Y_i|=4\) and \(|B_i|=5\).
By Lemma~\ref{lem:five-neighbourhood}\ref{item:neighbourhood-closure},
no two neighbours of \(u\) are adjacent. In particular,
\(v_1v_2\notin E(H)\) and \(B_1,B_2\subseteq V(H_0)\setminus\Delta\).

By Lemma~\ref{lem:linear-condition-on-S}, we can choose a linear form
\(\ell:(\R^4)^S\to\R\) with coefficients in \(\Q(p|_S)\) such that
\(\ell|_{M(G,p)|_S}=0\) and \(\ell|_{M(H,p)|_S}\ne0\).
Using the same \(\ell\) for all four graphs, let
\[
 U=\{q\in M(H,p):\ell(q|_S)=0\},\qquad
 W_i=\{q\in M(H_i,p):\ell(q|_S)=0\}\quad(i=0,1,2).
\]

We first show that \(W_1|_{H_0}\) and \(W_2|_{H_0}\) span \(W_0\).
For \(i=1,2\), the table gives the dimensions of the nested subspaces
in each row modulo the trivial motions of the corresponding graph.
\[
\begingroup
\setlength{\arraycolsep}{8pt}
\renewcommand{\arraystretch}{1.18}
\begin{array}{@{}c|cccc@{}}
 \text{Dimension modulo }T(\cdot,p) & 0 & 2 & 4 & 6\\
 \hline
 H   & T(H,p)   & U           &              &     \\
 H_i & T(H_i,p) & U|_{H_i}    & W_i          &     \\
 H_0 & T(H_0,p) & U|_{H_0}    & W_i|_{H_0}   & W_0
\end{array}
\endgroup
\]

The first two rows follow from
Subsection~\ref{subsec:restore-one-setup} with \(v=v_i\), where \(W_{v_i}=W_i\).
Since \(B_1,B_2\subseteq V(H_0)\), uniqueness of extension in
Lemma~\ref{lem:extend-vertex} gives injectivity of restriction to
\(H_0\) on \(M(H_1,p)\), \(M(H_2,p)\) and \(M(H,p)\).
Each restriction maps the trivial motions onto \(T(H_0,p)\).
Since \(v_2\) has degree five in the independent graph \(H_1\),
the same count as for \(H_v\) gives
\(\dim(M(H_0,p)/T(H_0,p))=5+5-3=7\).
The form \(\ell\) is nonzero on \(M(H,p)|_S\subseteq M(H_0,p)|_S\),
so \(\dim(W_0/T(H_0,p))=6\).

If \(q_1\in W_1\) and \(q_2\in W_2\) agree on \(H_0\), they define
a motion in \(U\), since \(v_1v_2\notin E(H)\) and
\(S\subseteq V(H_0)\). Conversely, every motion in \(U\) restricts
to a motion in each \(W_i\). Thus
\begin{equation}\label{eq:two-intersection-dimensions}
 W_1|_{H_0}\cap W_2|_{H_0}=U|_{H_0}.
\end{equation}
By \eqref{eq:two-intersection-dimensions} and the table, the sum of
\(W_1|_{H_0}\) and \(W_2|_{H_0}\) has dimension \(4+4-2=6\)
modulo \(T(H_0,p)\). Since both spaces lie in \(W_0\), we obtain
\begin{equation}\label{eq:two-space-dimensions}
 W_1|_{H_0}+W_2|_{H_0}=W_0.
\end{equation}

\begin{claim}\label{claim:two-clique-S}
We have
\[
 U|_S=W_1|_S=W_2|_S=W_0|_S=M(G,p)|_S
\]
and \(\dim(M(H_0+K(S),p)/T(H_0,p))=5\).
\end{claim}
\begin{claimproof}{claim:two-clique-S}
Let \(i\in\{1,2\}\) and let \(L=M(H_i+K(S),p)\).
Since \(\ell\) vanishes on \(T(S,p)\), we have \(L\subseteq W_i\) and
\[
 L\cap (U|_{H_i})=M(H+K(S),p)|_{H_i}.
\]
By Lemma~\ref{lem:five-neighbourhood}\ref{item:one-deletion-dimension}
and~\ref{item:one-deletion-closure}, the intersection has dimension
one modulo \(T(H_i,p)\), and each \(\sigma_e\) with \(e\in K(Y_i)\)
is nonzero on it. The equations for \(L\) have coefficients in
\(\Q(p|_{H_i})\), over which \(p_{v_i}\) is generic. Hence
Lemma~\ref{lem:two-dimensional-motion-space} with \(v=v_i\) gives
\[
 W_i=L+(U|_{H_i}).
\]
Since \(L|_S=T(S,p)\subseteq U|_S\), we obtain
\(W_i|_S=U|_S=M(G,p)|_S\) by Lemma~\ref{prop:one-deletion}.
Restricting \eqref{eq:two-space-dimensions} to \(S\) gives
\(W_0|_S=M(G,p)|_S\).

By \eqref{eq:restrkernel},
\(M(H_0+K(S),p)=\{q\in W_0:q|_S\in T(S,p)\}\).
Since \(\dim((M(G,p)|_S)/T(S,p))=1\) by
Lemma~\ref{lem:one-normalize}\ref{item:normalize-motion}, this subspace
has codimension one in \(W_0\), so its dimension modulo \(T(H_0,p)\) is
\(6-1=5\).
\end{claimproof}

For any five-element set \(B\) and any tuple \(q\) defined on a
vertex set containing \(B\), we write \(g_B(z,q)\) for \(g_B(z,q|_B)\).

Let \(t_w\), \(w\in B_1\), be the scalars given by
Lemma~\ref{lem:port-residual} for \(v=v_1\).
For \(c\in\Delta\subseteq Y_1\) and \(q\in W_1\),
\eqref{eq:beta-edge} and
\eqref{eq:port-residual-line} give
\[
 \sigma_{cw}(q)=p_c^\top\beta_{Y_1,w}(q)=t_w g_{B_1}(p_c,q).
\]
Both \(\sigma_{cw}\) and \(g_{B_1}(p_c,\cdot)\) depend only on \(q|_{H_0}\).
We now extend the equality from \(W_1|_{H_0}\) to \(W_0\).

\begin{claim}\label{claim:two-equations-on-retained-graph}
\begin{equation}\label{eq:two-linear-field}
 \sigma_{cw}(q)=t_w\,p_c^\top\alpha_{B_1}(q)
 \qquad(c\in\Delta,\ w\in B_1,\ q\in W_0).
\end{equation}
\end{claim}
\begin{claimproof}{claim:two-equations-on-retained-graph}
We first show that the three forms \(g_{B_1}(p_c,\cdot)\),
\(c\in\Delta\), have common kernel \(T(H,p)\) on \(U\).
Let \(q\in U\) belong to their common kernel. The restriction of \(q\)
to \(H_1\) extends to \(H\), so \(g_{B_1}(p_{v_1},q)=0\) by
Lemma~\ref{lem:extend-vertex}. The position vectors on
\(\Delta\cup\{v_1\}\) form a basis of \(\R^4\). The four equations
therefore give \(\alpha_{B_1}(q)=0\).
By Lemma~\ref{lem:port-residual}
applied to \(q|_{H_1}\), we have \(\beta_{Y_1,w}(q)=0\)
for every \(w\in B_1\). Lemma~\ref{lem:restore-vanishing-bound}
with \(v=v_1\) and \(X=B_1\) gives \(q\in T(H,p)\).
All three forms vanish on \(T(H,p)\), so the common kernel is \(T(H,p)\).

For \(s=(s_c)_{c\in\Delta}\in\R^\Delta\), define the linear forms
\[
 f=\sum_{c\in\Delta}s_c\,g_{B_1}(p_c,\cdot),\qquad
 f_w=\sum_{c\in\Delta}s_c\,\sigma_{cw}\quad(w\in B_1)
\]
on \(W_0\). We also use \(f\) and \(f_w\) on \(U\) and \(W_i\)
by composing with restriction to \(H_0\). For every \(s\),
\(f_w=t_w f\) on \(W_1|_{H_0}\) and hence on \(U\).

Since \(M(H+K(S),p)\subseteq U\),
Lemma~\ref{lem:five-neighbourhood}\ref{item:one-deletion-closure}
gives \(\sigma_e|_U\ne0\) for every \(e\in K(Y_2)\).
As \(s\) varies, the forms \(f|_U\) span a two-dimensional space,
since the three forms \(g_{B_1}(p_c,\cdot)\) on \(U\) have common
kernel \(T(H,p)\) and \(\dim(U/T(H,p))=2\). For each \(e\in K(Y_2)\),
the vectors \(s\) for which \(f|_U\) is a multiple of \(\sigma_e|_U\)
therefore form a proper subspace of \(\R^\Delta\). We can choose
three linearly independent vectors in \(\Q^\Delta\) outside the union
of these subspaces, since its complement is open and dense.
For each such choice of \(s\), we have \(f|_U\ne0\),
so \(\ker(f|_U)\) has dimension one modulo \(T(H,p)\). Moreover, each
\(\sigma_e\) is nonzero on this kernel by independence of \(f|_U\)
and \(\sigma_e|_U\).

Let
\[
 L=\{q\in W_2:f(q)=0,\ f_w(q)=0\text{ for every }w\in B_1\}.
\]
Since \(f_w=t_w f\) on \(U\), we have
\[
 L\cap (U|_{H_2})=\bigl(\ker(f|_U)\bigr)|_{H_2}.
\]
The intersection has dimension one modulo \(T(H_2,p)\), since
restriction to \(H_2\) is injective on \(U\) and maps \(T(H,p)\)
onto \(T(H_2,p)\). Each \(\sigma_e\) with \(e\in K(Y_2)\) is nonzero
on the intersection because \(Y_2\subseteq V(H_2)\).
Since \(s\in\Q^\Delta\), the equations for \(L\) have coefficients
in \(\Q(p|_{H_2})\), over which \(p_{v_2}\) is generic. Thus
Lemma~\ref{lem:two-dimensional-motion-space} with \(v=v_2\) gives
\[
 W_2=L+(U|_{H_2}).
\]
On \(L\), both \(f_w\) and \(f\) vanish. On \(U|_{H_2}\), we
already have \(f_w=t_w f\). Hence the equality holds on \(W_2\).
By \eqref{eq:two-space-dimensions}, it holds on \(W_0\) as well.
Applying the equality to the three independent choices of \(s\)
gives \eqref{eq:two-linear-field} by linearity in \(s\).
\end{claimproof}

Let \(H'=H_0+K(S)+K(\Delta)\). Adding \(K(\Delta)\) to
\(H_0+K(S)\) imposes at most three independent conditions on its
motion space. By Claim~\ref{claim:two-clique-S}, we have
\begin{equation}\label{eq:two-Hprime-dimension}
 \dim(M(H',p)/T(H',p))\ge 5-3=2.
\end{equation}
Every motion of \(H'\) is trivial on \(S\) by \eqref{eq:restrkernel}
and hence belongs to \(W_0\). Since \(K(\Delta)\subseteq E(H')\),
every motion of \(H'\) can be pinned on \(\Delta\) by subtracting
a trivial motion.

Choose distinct \(a,b\in B_1\) with \(t_a,t_b\ne0\) and let
\(\rho=t_b/t_a\). By \eqref{eq:two-linear-field},
\[
 \sigma_{cb}(q)=\rho\,\sigma_{ca}(q)
 \qquad(q\in M(H',p),\ c\in\Delta).
\]
For \(q\in M(H',p)\) pinned on \(\Delta\), we have
\[
 p_c^\top(q_b-\rho q_a)=\sigma_{cb}(q)-\rho\,\sigma_{ca}(q)=0
 \qquad(c\in\Delta).
\]
Write \(P=\operatorname{span}_{\R}\{p_c:c\in\Delta\}\).
Then \(q_b-\rho q_a\) lies in the one-dimensional space \(P^\perp\)
for every motion pinned on \(\Delta\).

To construct a type B counterexample, we will impose at most one
further linear condition. The following claim lets us retain a
motion with a nonzero component at \(b\) after pinning.

\begin{claim}\label{claim:two-edge-form-kernel}
Let \(q\in M(H',p)\). If \(\sigma_{cb}(q)=0\) for every \(c\in \Delta\),
then \(q\) is trivial.
\end{claim}
\begin{claimproof}{claim:two-edge-form-kernel}
Since the edge forms vanish on trivial motions, we may assume that
\(q\) is pinned on \(\Delta\). Then \eqref{eq:two-linear-field} and
\(t_b\ne0\) give
\[
 p_c^\top q_w=\sigma_{cw}(q)=(t_w/t_b)\sigma_{cb}(q)=0
 \qquad(c\in \Delta,\ w\in B_1).
\]
For each \(w\in B_1\), these three equations and the vertex constraint
\(p_w^\top q_w=0\) give \(q_w=0\), since \(p_w\) and the three
position vectors on \(\Delta\) form a basis of \(\R^4\).

Assigning zero at \(v_1\) extends \(q\) to a motion of
\(H_2+K(S)+K(Y_2)\). The vertex constraint at \(v_1\) holds, and
the edge constraints at \(v_1\) hold because all its neighbours
in the enlarged graph lie in \(B_1\cup\Delta\), where \(q\) vanishes.
Corollary~\ref{cor:fix-four-neighbours} with \(v=v_2\) gives
rigidity of \(H_2+K(S)+K(Y_2)\), so \(q\in T(H',p)\).
\end{claimproof}

For every \(q\in M(H',p)\), the vertex constraints at \(a,b\) give
\begin{equation}\label{eq:two-endpoint-constraint}
 (p_b-\rho p_a)^\top(q_b-\rho q_a)=-\rho\,\sigma_{ab}(q).
\end{equation}

Suppose first that \(p_b-\rho p_a\notin P\).
If \(q\in M(H'+ab,p)\) is pinned on \(\Delta\), then \(q_b-\rho q_a\)
is orthogonal to \(P\) and, by \eqref{eq:two-endpoint-constraint},
to \(p_b-\rho p_a\). Since \(p_b-\rho p_a\) lies outside the
hyperplane \(P\), these orthogonality conditions give \(q_b=\rho q_a\).

Adding the edge \(ab\) to \(H'\) imposes at most one additional
linear condition on \(M(H',p)\), so \eqref{eq:two-Hprime-dimension} gives a nontrivial
motion \(q\) of \(H'+ab\) pinned on \(\Delta\). By
Claim~\ref{claim:two-edge-form-kernel}, \(\sigma_{cb}(q)\ne0\) for
some \(c\in\Delta\). Thus \(p_c^\top q_b=\sigma_{cb}(q)\ne0\), and
\(q_b=\rho q_a\) implies \(q_a\ne0\). Therefore \(M(H'+ab,p)\) is
type B bad with respect to \((\Delta,a,b)\), with ratio \(\rho\).

Now suppose that \(p_b-\rho p_a\in P\). For each motion \(q\) of
\(H'\) pinned on \(\Delta\), the orthogonality of \(q_b-\rho q_a\)
to \(P\) and \eqref{eq:two-endpoint-constraint} give
\(\sigma_{ab}(q)=0\). Since \(\sigma_{ab}\) vanishes on trivial
motions, it vanishes on \(M(H',p)\).

By Claim~\ref{claim:two-edge-form-kernel}, the forms \(\sigma_{cb}\),
\(c\in\Delta\), have common kernel \(T(H',p)\) on \(M(H',p)\). Since
\(\dim(M(H',p)/T(H',p))\ge2\), there are \(c_1,c_2\in\Delta\) for which
\(\sigma_{c_1b}\) and \(\sigma_{c_2b}\) are independent on \(M(H',p)\).
Let \(J\) be obtained from \(H'\) by adding \(v_1\) at \(p_{v_1}\)
with neighbours \(a,b,c_1,c_2\). By Lemma~\ref{lem:extend-vertex},
\(M(J,p)|_{H'}\) has codimension at most one in \(M(H',p)\).
Hence at least one of \(\sigma_{c_1b}\) and \(\sigma_{c_2b}\) is
nonzero on \(M(J,p)|_{H'}\).

Let \(\Delta'=\{c_1,c_2,v_1\}\), which is a triangle in \(J\).
Let \(q^+\in M(J,p)\) be pinned on \(\Delta'\) and let \(q=q^+|_{H'}\).
The proportionality in \eqref{eq:two-linear-field} gives
\(p_{c_i}^\top(q_b-\rho q_a)=0\) for \(i=1,2\). The constraints on
the edges \(v_1a,v_1b\) give \(p_{v_1}^\top(q_b-\rho q_a)=0\).
By \eqref{eq:two-endpoint-constraint} and \(\sigma_{ab}(q)=0\),
we also have \((p_b-\rho p_a)^\top(q_b-\rho q_a)=0\).
The vectors \(p_{c_1},p_{c_2},p_a,p_b\) are independent, so
\(p_{c_1},p_{c_2},p_b-\rho p_a\) form a basis of \(P\).
Since \(p_{v_1}\notin P\), the four orthogonality equations give
\(q_b-\rho q_a=0\), or equivalently \(q^+_b=\rho q^+_a\).

Choose a motion \(q^+\) of \(J\) with \(\sigma_{c_i b}(q^+)\ne0\)
for one of \(i=1,2\). Subtract a trivial motion to pin \(q^+\) on
\(\Delta'\) while preserving \(\sigma_{c_i b}(q^+)\ne0\).
Then \(p_{c_i}^\top q_b^+=\sigma_{c_i b}(q^+)\ne0\), so
\(q_b^+=\rho q_a^+\ne0\). Thus \(M(J,p)\) is type B bad with respect
to \((\Delta',a,b)\), with ratio \(\rho\).

The two constructions give counterexamples on \(n-3\) and \(n-2\)
vertices, respectively, contradicting the minimality of \((G,p)\).
\end{proof}

\section{Case 3}\label{sec:seven}


Suppose a minimal counterexample \((G,p)\) with specified set \(S\)
satisfies Case~\ref{case:common-seven} of Proposition~\ref{prop:count}.
Choose a vertex \(w\in V(G)\setminus S\) of degree seven and five of its
neighbours \(u_1,\ldots,u_5\in Z(G,S)\). Let
\(H=G-\{u_1,\ldots,u_5\}\) and \(H_0=H-w\), and write
\[
 N_G(u_i)=Y_i\sqcup\{w\}\qquad(1\le i\le5).
\]
The vertices \(u_i\) are pairwise nonadjacent by
Lemma~\ref{rep:nonadjacent}, so each \(Y_i\) consists of four
vertices of \(H_0\). The two neighbours of \(w\) in \(H\) lie outside
every \(Y_i\) by Lemma~\ref{lem:five-neighbourhood}\ref{item:neighbourhood-closure} applied to \(u_i\).

By Lemma~\ref{lem:linear-condition-on-S}, 
we can pick a linear form \(\ell:(\R^4)^S\to\R\) with coefficients in
\(\Q(p|_S)\) such that \(\ell|_{M(G,p)|_S}=0\) and \(\ell|_{M(H_0,p)|_S}\ne0\), and
let 
\[
U=\{q\in M(H_0,p):\ell(q|_S)=0\}.
\]
The space \(U\) has codimension one
in \(M(H_0,p)\) because \(\ell\) is nonzero on \(M(H_0,p)|_S\).
Since \(\ell\) vanishes on \(M(G,p)|_S\), we have \(M(G,p)|_{H_0}\subseteq U\).

Deleting \(u_1,\ldots,u_5\) removes 25 edges, and deleting \(w\)
from \(H\) removes two more. The edges of \(G\) are independent, so
each removed edge decreases the spherical rank by one. Each deleted
vertex decreases the dimension of the space of tuples satisfying the
vertex constraints by three. Both \(G\) and \(H_0\) contain \(S\), so
\(\dim T(G,p)=\dim T(H_0,p)=6\). Consequently
\[
 \dim\bigl(M(H_0,p)/T(H_0,p)\bigr)
    =\dim\bigl(M(G,p)/T(G,p)\bigr)+27-18=10,
 \qquad \dim(U/T(H_0,p))=9.
\]

Both \(U\) and \(T(H_0,p)\) have bases with entries in \(\Q(p|_{H_0})\).
For a motion \(q\in U\), let \(B_i(q)=Q_{Y_i}P_{Y_i}^{-1}\) for
\(1\le i\le5\). Since $p$ is generic, 
\(B_i(q)\) is the unique matrix satisfying \(B_i(q)p_a=q_a\) for \(a\in Y_i\)
and depends linearly on \(q\).


Define
\[
 W=\{q\in U:\text{$q$ extends to a motion of $H$ affine on each $N_G(u_i)$}\}.
\]
We solve Case 3 by analyzing \(W\).
We first show that \(\dim(W/T(H_0,p))=6\), so the linear equations defining
\(W\) in \(U\) have rank three. 
We use this rank bound to show that \(B_1(q)=\cdots=B_5(q)\) for every
\(q\in W\).
A dimension count then gives a nontrivial \(q\in W\) for
which the common matrix is skew-symmetric. 

\begin{lemma}\label{lem:seven-extension-conditions}
The space \(W\) is given by
\begin{equation}\label{eq:seven-three}
 W=\left\{q\in U:
 \begin{aligned}
  (B_i(q)-B_1(q))p_w&=0 &&(i=2,\ldots,5),\\
  p_w^\top\beta_{Y_1,b}(q)&=0 &&(b\in N_H(w)),\\
  \phi_{Y_1}(p_w,q)&=0
 \end{aligned}
 \right\}.
\end{equation}
For each \(q\in W\), the extension \(q^+\) in the definition of \(W\)
is unique and satisfies \(q_w^+=B_1(q)p_w\).
\end{lemma}
\begin{proof}
For a motion \(q^+\) of \(H\) extending \(q\in U\), affineness on
\(N_G(u_i)=Y_i\sqcup\{w\}\) is equivalent to \(q_w^+=B_i(q)p_w\).
Indeed, the values of \(q\) on \(Y_i\) determine \(B_i(q)\).
The first line of \eqref{eq:seven-three} is exactly the condition that
these five prescribed values for \(q_w^+\) agree.
With \(q_w^+=B_1(q)p_w\), we can use
\eqref{eq:beta-definition} to write the edge constraint for \(wb\),
\(b\in N_H(w)\), as
\[
 \sigma_{wb}(q^+)=p_w^\top q_b+p_b^\top B_1(q)p_w=p_w^\top\beta_{Y_1,b}(q)=0,
\]
and the vertex constraint at \(w\) is \(p_w^\top B_1(q)p_w=\phi_{Y_1}(p_w,q)=0\).
All other constraints of \(H\) are satisfied by \(q\in M(H_0,p)\).
Thus these equations characterize \(W\) and determine the extension.
\end{proof}

Let \(R=M(G,p)|_{H_0}\). Each trivial motion of \(H_0\) extends to a
trivial motion of \(G\), so \(T(H_0,p)\subseteq R\). By
Lemma~\ref{lem:five-neighbourhood}\ref{item:neighbourhood-affine},
every motion of \(G\) restricts
to a motion of \(H\) affine on each \(N_G(u_i)\), so 
\[
T(H_0,p)\subseteq R\subseteq W \subseteq U\subset M(H_0,p).
\]
By Lemma~\ref{lem:one-normalize}\ref{item:normalize-motion},
\(\dim(M(G,p)/T(G,p))=1\) and some motion of \(G\) has a nontrivial
restriction to \(S\). Since \(S\subseteq V(H_0)\), it follows that
\(\dim(R/T(H_0,p))=1\). 


\begin{lemma}\label{lem:seven-five-conditions}
The following hold.
\begin{enumerate}[label=\textup{(\roman*)},ref=\textup{(\roman*)}]
\item\label{item:seven-extension-kernel}
  \(R=\{q\in W:\phi_{Y_j}(p_{u_j},q)=0\text{ for every }j=1,\ldots,5\}\).
\item\label{item:seven-trivial-motions}
  \(T(H_0,p)=\{q\in W:B_i(q)\text{ is skew-symmetric for every }i=1,\ldots,5\}\).
\end{enumerate}
\end{lemma}
\begin{proof}
For~\ref{item:seven-extension-kernel}, recall that \(R\) consists of
the motions in \(W\) that extend to motions of \(G\). Let \(q\in W\).
By Lemma~\ref{lem:seven-extension-conditions}, \(q\) has a unique
extension \(q^+\) to \(H\) that is affine on each \(N_G(u_i)\).
Every motion of \(G\) is affine on each \(N_G(u_i)\) by
Lemma~\ref{lem:five-neighbourhood}\ref{item:neighbourhood-affine},
so its restriction to \(H\) agrees
with \(q^+\) whenever its restriction to \(H_0\) is \(q\). Thus
\(q\in R\) if and only if \(q^+\) extends to a motion of \(G\).

Let \(q^{++}\) be a tuple on \(V(G)\) extending \(q^+\).
For each \(i\), the four edge constraints for \(u_i a\), \(a\in Y_i\),
are equivalent to \(p_a^\top(q^{++}_{u_i}+B_i(q)^\top p_{u_i})=0\)
for every \(a\in Y_i\). Since the vectors \(p_a\), \(a\in Y_i\), form
a basis of \(\R^4\), these equations hold if and only if
\begin{equation}\label{eq:plusplus}
 q^{++}_{u_i}=-B_i(q)^\top p_{u_i}.
\end{equation}
Choose \(q^{++}\) to satisfy \eqref{eq:plusplus} for every \(i\).
Since \(q^+\) is affine on \(N_G(u_i)=Y_i\cup\{w\}\), we have
\(q_w^{++}=q_w^+=B_i(q)p_w\), and hence
\[
 \sigma_{wu_i}(q^{++})
 =-p_w^\top B_i(q)^\top p_{u_i}
   +p_{u_i}^\top B_i(q)p_w=0.
\]
Thus \(q^{++}\) satisfies every edge constraint of \(G\).

For \(q^{++}\) to be a motion of \(G\), it remains to check the vertex
constraints at \(u_1,\ldots,u_5\). For each \(i\), we have
\[
 \begin{aligned}
  p_{u_i}^\top q^{++}_{u_i}
  &=-p_{u_i}^\top B_i(q)^\top p_{u_i}\\
  &=-p_{u_i}^\top B_i(q)p_{u_i}
   =-\phi_{Y_i}(p_{u_i},q).
 \end{aligned}
\]
Thus \(q^+\) extends to a motion of \(G\) if and only if
\(\phi_{Y_i}(p_{u_i},q)=0\) for every \(i=1,\ldots,5\), proving
\ref{item:seven-extension-kernel}.

For~\ref{item:seven-trivial-motions}, let \(q\in W\) and suppose that
each \(B_i(q)\) is skew-symmetric. We show $q\in T(H_0,p)$. 
Since \(B_i(q)\) is skew-symmetric,
\[
 \phi_{Y_i}(p_{u_i},q)=p_{u_i}^\top B_i(q)p_{u_i}=0
 \qquad(i=1,\ldots,5),
\]
so \(q\in R\) by~\ref{item:seven-extension-kernel}.
Choose distinct \(a,b\in Y_1\). The skew-symmetry of \(B_1(q)\) gives
\[
 \sigma_{ab}(q)=p_a^\top B_1(q)p_b+p_b^\top B_1(q)p_a=0.
\]
Since \(q\in R\), choose \(q^{++}\in M(G,p)\) whose restriction to
\(H_0\) is \(q\). Then \(\sigma_{ab}(q^{++})=0\). As \(ab\in K(N_G(u_1))\),
Lemma~\ref{lem:five-neighbourhood}\ref{item:neighbourhood-closure} gives
\(\sigma_{ab}|_{M(G,p)}\ne0\). Since \(\sigma_{ab}\) vanishes on \(T(G,p)\)
and \(\dim(M(G,p)/T(G,p))=1\), its kernel on \(M(G,p)\) is \(T(G,p)\).
Hence \(q^{++}\in T(G,p)\) and \(q\in T(H_0,p)\).

Conversely, a trivial motion \(q=(\Omega p_a)_{a\in V(H_0)}\) belongs
to \(W\) and satisfies \(B_i(q)=\Omega\) for every \(i\), where
\(\Omega\) is skew-symmetric.
\end{proof}

\begin{lemma}\label{lem:seven-dimension}
\(\dim(W/T(H_0,p))=6\).
\end{lemma}
\begin{proof}
For \(1\le i\le5\) and \(y\in\R^4\), write \(\phi_{Y_i}(y,\cdot):U\to\R\)
for the linear form \(q\mapsto y^\top B_i(q)y\).
We show that 
\begin{equation}\label{eq:linear_form}
\text{the five forms $\phi_{Y_1}(p_{u_1},\cdot),\ldots,\phi_{Y_5}(p_{u_5},\cdot)$ are linearly independent on \(W\).}
\end{equation}
To see this, suppose that the five forms are dependent on \(W\). By
relabeling the vertices \(u_1,\ldots,u_5\), we may assume that
\(\phi_{Y_5}(p_{u_5},\cdot)\) is a linear combination of the first four
forms on \(W\). 
Lemma~\ref{lem:seven-five-conditions}\ref{item:seven-extension-kernel} then gives
\begin{equation}\label{eq:R4}
R=\{q\in W:\phi_{Y_j}(p_{u_j},q)=0\text{ for }j=1,\ldots,4\}.
\end{equation}

Note that the equations \eqref{eq:seven-three} defining \(W\) have coefficients
in \(\Q(p|_H)\), while the four forms
\(\phi_{Y_j}(p_{u_j},\cdot)\), \(j=1,\ldots,4\), have coefficients in
\(\Q(p|_{H_0},p_{u_j})\). All these coefficients lie in \(\Q(p|_{G-u_5})\). 
Thus, by (\ref{eq:R4}) and \(\dim(R/T(H_0,p))=1\), we can choose a nontrivial
\(q\in R\) with entries in \(\Q(p|_{G-u_5})\).

By Lemma~\ref{lem:seven-extension-conditions}, \(q\) extends to a
motion \(q^+\) of \(H\), affine on each \(N_G(u_i)\), with
\(q_w^+=B_1(q)p_w\). Each \(B_i(q)\) has entries in \(\Q(p|_{G-u_5})\), 
since \(q\) has entries in \(\Q(p|_{G-u_5})\) 
and the positions on \(H_0\) have entries
in \(\Q(p|_{G-u_5})\). As \(p_w\in \Q(p|_{G-u_5})^4\), every entry of \(q^+\) lies
in \(\Q(p|_{G-u_5})\).

Since \(q\in R\), \(q^+\) extends to a motion \(q^{++}\) of \(G\).
Its components at \(u_1,\ldots,u_5\) are given by \eqref{eq:plusplus}.
Since \(p_{u_i}\in \Q(p|_{G-u_5})^4\) for \(i=1,\ldots,4\), the entries of
\(q^{++}\) on \(V(G-u_5)\) lie in \(\Q(p|_{G-u_5})\).
The restriction of \(q^{++}\) to \(H_0\) is nontrivial, contradicting
Lemma~\ref{lem:one-vertex-deletion}\ref{item:vertex-deletion-field} applied to \(u_5\).
This completes the proof of (\ref{eq:linear_form}).

By Lemma~\ref{lem:seven-five-conditions}\ref{item:seven-extension-kernel},
the common kernel of the five forms on \(W\) is \(R\).

Since \(\dim(R/T(H_0,p))=1\), we have
\[
 \dim(W/T(H_0,p))=\dim(W/R)+\dim(R/T(H_0,p))=5+1=6.\qedhere
\]
\end{proof}

We are now ready to show that Case~\ref{case:common-seven} of Proposition~\ref{prop:count} cannot occur in a minimal counterexample.
\begin{lemma}\label{lem:seven-exclusion}
Let \((G,p)\) be a minimal counterexample with specified set \(S\).
Every vertex of degree seven in \(V(G)\setminus S\) has at most four
neighbours in \(Z(G,S)\).
\end{lemma}

\begin{proof}
Suppose \(w\in V(G)\setminus S\) has degree seven and five distinct
neighbours \(u_1,\ldots,u_5\in Z(G,S)\). 
For \(y\in\R^4\), the first two lines of \eqref{eq:seven-three} with
\(p_w\) replaced by \(y\) give the linear map \(D(y):U\to\R^{18}\) defined by
\begin{equation}\label{eq:seven-D}
 D(y)q=
 \begin{pmatrix}
   \bigl((B_i(q)-B_1(q))y\bigr)_{i=2}^5\\[2pt]
   \bigl(y^\top \beta_{Y_1,b}(q)\bigr)_{b\in N_H(w)}
 \end{pmatrix}.
\end{equation}
Fix a basis of \(U\) with entries in \(\Q(p|_{H_0})\). We use the coordinates in
this basis when applying a matrix to a motion in \(U\).
In this basis we also write \(D(y)\) for its coefficient matrix and
\(\phi_{Y_i}(y,\cdot)\) for the coefficient row of the linear form.
Their entries are homogeneous polynomials over \(\Q(p|_{H_0})\) in \(y\),
of degrees one and two, respectively.
For a trivial motion \(q=(\Omega p_a)_{a\in V(H_0)}\), each \(B_i(q)\)
equals the skew-symmetric matrix \(\Omega\) and each \(\beta_{Y_1,b}(q)\)
is zero by \eqref{eq:beta-trivial}.
Thus \(T(H_0,p)\subseteq\ker D(y)\), and \(\phi_{Y_i}(y,\cdot)\)
vanishes on \(T(H_0,p)\).

By \eqref{eq:seven-three},
\(W=\{q\in\ker D(p_w):\phi_{Y_1}(p_w,q)=0\}\),
so \(W\) has codimension at most one in
\(\ker D(p_w)\). Since \(\dim(W/T(H_0,p))=6\) by
Lemma~\ref{lem:seven-dimension}, the dimension of
\(\ker D(p_w)/T(H_0,p)\) is six or seven. As \(\dim(U/T(H_0,p))=9\),
\(D(p_w)\) has rank two or three.
The rank at \(p_w\) is maximal among all \(y\in\R^4\), since the minors
of \(D(y)\) are polynomials over \(\Q(p|_{H_0})\) and the coordinates of \(p_w\)
are algebraically independent over \(\Q(p|_{H_0})\).

\begin{claim}\label{claim:seven-rank-two}
If \(D(p_w)\) has rank two, then \(B_i(q)=B_1(q)\) for every
\(q\in U\) and every \(i\).
\end{claim}
\begin{claimproof}{claim:seven-rank-two}
Suppose \(B_i(q)\ne B_1(q)\) for some \(q\) and \(i\). Choose a row
of \(D(y)\) for \((B_i(q)-B_1(q))y\) that is nonzero as a polynomial
row on \(U\). Its entries lie in \(\Q(p|_{H_0})[y]\), so the row is nonzero at
\(p_w\). Take a second row of \(D(y)\) independent of the first at
\(p_w\), and let \(F(y)\) consist of these two rows.

Let \(d=|Y_i\cap Y_1|\) and
\[
              V=\{q\in U:F(y)q=0\text{ for all }y\in\R^4\}.
\]
For \(a\in Y_i\cap Y_1\) the first row of \(F(p_a)\) vanishes on
\(U\), since \(B_i(q)p_a=B_1(q)p_a=q_a\). Complete these \(d\)
placement vectors to a basis of \(\R^4\). As \(F(y)\) is linear in
\(y\), evaluation at this basis defines \(V\) by at most
\(d+2(4-d)\) equations. Since \(T(H_0,p)\subseteq V\) and
\(\dim(U/T(H_0,p))=9\), we have \(\dim(V/T(H_0,p))\ge d+1\).

Take \(q\in V\). On a neighbourhood of
\(p_w\), a minor of order two of \(F(y)\) remains nonzero.
Since \(D(y)\) has rank at most two, the two rows of \(F(y)\)
span the row space of \(D(y)\) on that neighbourhood. Thus \(D(y)q\)
vanishes there. Since its entries are linear in \(y\), \(D(y)q=0\)
for all \(y\in\R^4\).
By \eqref{eq:seven-D}, every \(B_j(q)\) equals \(B_1(q)\), and
\(\beta_{Y_1,b}(q)=0\) for \(b\in N_H(w)\).
By \eqref{eq:beta-definition},
\(q_b=-B_1(q)^\top p_b\) for each \(b\in N_H(w)\).
The quadratic form \(\phi_{Y_1}(y,q)=y^\top B_1(q)y\)
vanishes at the positions on \(Y_1\cup Y_i\) by the vertex
constraints there. It also vanishes at
the two positions on \(N_H(w)\) by the vertex constraints at those
vertices. These are \(10-d\) distinct positions. By
\eqref{eq:generic-evaluations}, the quadratic forms vanishing at them
form a space of dimension \(d\).

Consider the linear map \(q\mapsto\phi_{Y_1}(\cdot,q)\) on \(V\).
If \(\phi_{Y_1}(\cdot,q)=0\), then \(B_1(q)\) is skew-symmetric by
\eqref{eq:phi-zero}, and hence so is every \(B_j(q)\).
Also \(D(p_w)q=0\) and
\(\phi_{Y_1}(p_w,q)=0\), so \(q\in W\).
Lemma~\ref{lem:seven-five-conditions}\ref{item:seven-trivial-motions}
now gives \(q\in T(H_0,p)\).
Since the map also vanishes on \(T(H_0,p)\), its kernel is \(T(H_0,p)\).
Its image has dimension \(\dim(V/T(H_0,p))\ge d+1\), contrary to the
upper bound \(d\) on the dimension of the space of quadratic forms.
\end{claimproof}

Assume now that \(D(p_w)\) has rank three. Let \(F(y)\) consist
of three rows of \(D(y)\) independent at \(p_w\).

\begin{claim}\label{claim:seven-row-span}
For each \(i\), every \(4\times4\) minor of the polynomial matrix
obtained by appending \(\phi_{Y_i}(y,\cdot)\) to \(F(y)\) is the zero
polynomial over \(\Q(p|_{H_0})\). Consequently, at every real \(y\) for which
\(F(y)\) has rank three, \(\phi_{Y_i}(y,\cdot)\) belongs to the row space of \(F(y)\).
\end{claim}
\begin{claimproof}{claim:seven-row-span}
The dimension of \(\ker F(p_w)/T(H_0,p)\) is six because \(F(p_w)\) has
rank three. Since \(W\subseteq\ker F(p_w)\) and \(\dim(W/T(H_0,p))=6\)
by Lemma~\ref{lem:seven-dimension},
we have \(\ker F(p_w)=W\). For \(q\in W\), the
extension \(q^+\) to \(H\) that is affine on each \(N_G(u_i)\) satisfies
\(q_w^+=B_i(q)p_w\). The vertex constraint at \(w\) therefore gives
\(\phi_{Y_i}(p_w,q)=0\). Thus \(\phi_{Y_i}(p_w,\cdot)\) lies in the row space of
\(F(p_w)\). Every minor of order four obtained by appending
\(\phi_{Y_i}(y,\cdot)\) to \(F(y)\) is a polynomial over \(\Q(p|_{H_0})\) vanishing at \(p_w\),
and therefore vanishes identically. At each \(y\) for which
\(F(y)\) has rank three, these identities give the asserted row
containment.
\end{claimproof}

Set \(y_1=p_w\) and choose real vectors \(y_2,y_3\) with coordinates
jointly algebraically independent over \(\Q(p)\).
For each \(a\in\bigcup_i Y_i\), the vectors \(p_a,y_1\) are independent.
Thus \(\det[p_a\ y_1\ y_2\ y_3]\ne0\), since the determinant
as a polynomial in the last two columns is nonzero.
It follows that \(P=\langle y_1,y_2,y_3\rangle\) is a hyperplane with
\(p_a\notin P\) for every \(a\in\bigcup_i Y_i\).

\begin{claim}\label{claim:seven-nine-rows}
The nine rows obtained by stacking \(F(y_1),F(y_2),F(y_3)\) are
linearly independent.
\end{claim}
\begin{claimproof}{claim:seven-nine-rows}
Take \(q\in U\) with \(F(y_j)q=0\) for \(j=1,2,3\).
By linearity, \(F(y)q=0\)
for every \(y\in P\). Some minor of \(F(y)\) of order three is
nonzero at \(y_1\), so it is nonzero on an open subset of \(P\).
By Claim~\ref{claim:seven-row-span}, each polynomial \(\phi_{Y_i}(y,q)\)
vanishes on this open subset and hence on all of \(P\).

Let \(h\) be a linear form with kernel \(P\). Since \(\phi_{Y_i}(y,q)\)
is a homogeneous quadratic form and vanishes on \(P\), it is the product
of \(h\) and a linear form. For \(a\in Y_i\) the vertex constraint
gives \(\phi_{Y_i}(p_a,q)=0\), and \(p_a\notin P\) gives
\(h(p_a)\ne0\). The other factor thus vanishes on the four basis
vectors indexed by \(Y_i\), so \(\phi_{Y_i}(y,q)\) vanishes identically.
By \eqref{eq:phi-zero}, every \(B_i(q)\) is skew-symmetric.
Since \(q\in\ker F(p_w)=W\),
Lemma~\ref{lem:seven-five-conditions}\ref{item:seven-trivial-motions}
gives \(q\in T(H_0,p)\).
Every trivial motion belongs to the common kernel of the nine rows.
Thus this kernel is \(T(H_0,p)\), and its codimension in \(U\) is
\(\dim(U/T(H_0,p))=9\). Hence the nine rows are independent.
\end{claimproof}

\begin{claim}\label{claim:seven-shared-triple}
Exactly three vertices \(a\) of \(\bigcup_i Y_i\) satisfy
\(\rank F(p_a)\le2\), and each belongs to every \(Y_i\).
\end{claim}
\begin{claimproof}{claim:seven-shared-triple}
Let \(i\in\{1,\ldots,5\}\). We show that \(F(p_a)\) has rank three for at most one
\(a\in Y_i\). We use the parallelogram identity as in the proof of
Claim~\ref{claim:quadratic-linear-combination}.
Write \(\phi(z)\) for the coefficient row
of \(\phi_{Y_i}(z,\cdot)\) on \(U\). By Claim~\ref{claim:seven-row-span},
whenever \(F(z)\) has rank three, there is a unique row \(c(z)\)
such that \(\phi(z)=c(z)F(z)\). Inverting a nonsingular three-column
submatrix of \(F(z)\) expresses the entries of \(c(z)\) as rational
functions over \(\Q(p|_{H_0})\).

Let \(x=y_2\) and \(y=y_3\). By Claim~\ref{claim:seven-nine-rows},
the six rows of \(F(x)\) and \(F(y)\) are independent. Taking sums and
differences of corresponding rows gives six independent rows of
\(F(x+y)\) and \(F(x-y)\). Thus both matrices have rank three and
their row spaces intersect only in zero. The quadratic entries of
\(\phi\) satisfy the parallelogram identity, so
\[
 \begin{aligned}
 \phi(x+y)+\phi(x-y)
   &=2\phi(x)+2\phi(y)\\
   &=(c(x)+c(y))F(x+y)+(c(x)-c(y))F(x-y).
 \end{aligned}
\]
By Claim~\ref{claim:seven-row-span}, \(\phi(x+y)\) and \(\phi(x-y)\)
belong to the respective row spaces of \(F(x+y)\) and \(F(x-y)\).
Uniqueness of the decomposition gives
\[
 \phi(x+y)=(c(x)+c(y))F(x+y).
\]
Since \(x,y\) are jointly generic over \(\Q(p|_{H_0})\), this is an identity of
rational functions in \(x,y\).

For \(a\in Y_i\), the vertex constraint gives \(\phi_{Y_i}(p_a,\cdot)=0\) as
a form on \(U\). If \(F(p_a)\) and \(F(p_b)\) both had rank three
for distinct \(a,b\in Y_i\), an invertible three-column
submatrix at each endpoint would give a formula for \(c\) with
a nonzero denominator there. The vertex
constraints would then give \(c(p_a)=c(p_b)=0\), and substituting
\(x=p_a\) and \(y=p_b\) into the rational identity would give
\(\phi(p_a+p_b)=0\). For every \(q\in U\),
\[
   \phi_{Y_i}(p_a+p_b,q)-\phi_{Y_i}(p_a,q)-\phi_{Y_i}(p_b,q)
       =p_a^\top q_b+p_b^\top q_a=\sigma_{ab}(q).
\]
This would make \(\sigma_{ab}\) vanish on \(R\), contrary to
Lemma~\ref{lem:five-neighbourhood}\ref{item:neighbourhood-closure} applied to \(u_i\).
Thus at least three vertices \(a\) in each \(Y_i\) satisfy
\(\rank F(p_a)\le2\).

If four distinct vertices \(a\in\bigcup_i Y_i\) satisfied
\(\rank F(p_a)\le2\), their placement vectors would form a basis
of \(\R^4\). By linearity,
all rows of \(F(y_1),F(y_2),F(y_3)\) would lie in the span of the rows
at those four positions. That span has dimension at most eight,
contrary to Claim~\ref{claim:seven-nine-rows}. Thus the three vertices
are the same for every \(Y_i\).
\end{claimproof}

Take \(q\in W\), and let \(q^+\)
be the extension to \(H\) that is affine on each \(N_G(u_i)\).
In the rank-three case the five matrices \(B_i(q)\) agree on the positions
of the three common vertices from Claim~\ref{claim:seven-shared-triple}.
They also agree at \(p_w\), which each sends to \(q_w^+\). These four
positions form a basis, so the matrices are equal. In the rank-two
case their equality follows from Claim~\ref{claim:seven-rank-two}.

Consider the linear map \(q\mapsto\phi_{Y_1}(\cdot,q)\) on \(W\).
If \(\phi_{Y_1}(\cdot,q)=0\), then \(B_1(q)\) is skew-symmetric by
\eqref{eq:phi-zero}. Since all \(B_i(q)\) are equal,
Lemma~\ref{lem:seven-five-conditions}\ref{item:seven-trivial-motions}
gives \(q\in T(H_0,p)\).
The map also vanishes on \(T(H_0,p)\), so its kernel is \(T(H_0,p)\).
The image therefore has dimension \(\dim(W/T(H_0,p))=6\) by
Lemma~\ref{lem:seven-dimension}.
By the vertex constraints, every quadratic form in the image vanishes at
the five positions on \(N_G(u_1)\). The space of all quadratic forms
vanishing there has dimension five by \eqref{eq:generic-evaluations},
a contradiction.
\end{proof}

\begin{proof}[Proof of Theorem~\ref{thm:local}]
Suppose a counterexample exists and choose a minimal counterexample
\((G,p)\) with specified set \(S\). Proposition~\ref{prop:count} ensures
that at least one of the three configurations occurs.
Lemmas~\ref{rep:nonadjacent}, \ref{prop:six}, and~\ref{lem:seven-exclusion}
exclude Cases~\ref{case:adjacent-five}, \ref{case:two-sixes},
and~\ref{case:common-seven}, respectively. Thus no counterexample exists.
This completes the proof of Theorem~\ref{thm:local}.
\end{proof}

Theorem~\ref{thm:local} gives Theorem~\ref{cor:replacement-conclusion},
which implies Theorem~\ref{thm:greatest}. The deduction in
Section~\ref{sec:setup} then completes the proof of Theorem~\ref{thm:main}.

\section*{AI disclosure}
\addcontentsline{toc}{section}{AI disclosure}
The authors developed the overall proof strategy following the proof of the
corresponding result for cofactor matroids~\cite{CJT1}. In particular, the
authors formulated the notions of bad motions and the statement of
Theorem~\ref{thm:local}, and developed the methods for deriving algebraic
relations from vertex deletions. The technically challenging case analysis in the
last three sections was carried out automatically by ChatGPT-6.2 Astra (OpenAI)
on 27~November. The paper was further revised through collaboration
between the authors and AI, and all arguments were verified by the authors.
The proof was also formally verified in Lean 4 with the assistance of
ChatGPT-6.2.

\section*{Acknowledgements}
\addcontentsline{toc}{section}{Acknowledgements}
Just before submitting this preprint, Yangfan Shen kindly informed us that
his AI system had generated a proof of the same result.

This work was supported by the Japan Science and Technology Agency (JST) as part
of Adopting Sustainable Partnerships for Innovative Research Ecosystem (ASPIRE), Grant
Number JPMJAP2520 and JSPS KAKENHI Grant Number 24K21315.

\phantomsection
\end{document}